\documentclass[hidelinks,onefignum,onetabnum]{siamart251216}

\usepackage{amsfonts}
\usepackage{graphicx}
\usepackage{epstopdf}
\usepackage{algorithmic}
\usepackage{bm}
\usepackage{bbm}
\usepackage{tikz}
\usetikzlibrary{shapes.geometric, intersections}

\ifpdf
  \DeclareGraphicsExtensions{.eps,.pdf,.png,.jpg}
\else
  \DeclareGraphicsExtensions{.eps}
\fi

\newsiamremark{remark}{Remark}
\newsiamremark{hypothesis}{Hypothesis}
\crefname{hypothesis}{Hypothesis}{Hypotheses}
\newsiamthm{claim}{Claim}
\newsiamremark{fact}{Fact}
\crefname{fact}{Fact}{Facts}

\headers{Elastodynamics of Linearized State-Based Model}{M. Abbate and T. Mengesha}

\title{Elastodynamics of Linearized State-Based Peridynamic Media with Fractional Kernels: Well-Posedness and Asymptotics 
\thanks{\funding{This work was funded by NSF DMS--2509059.}}}

\author{Miriam Abbate\thanks{Department of Mathematics, University of Tennessee, Knoxville  
  (\email{mabbate3@vols.utk.edu}).}
\and Tadele Mengesha\thanks{Department of Mathematics, University of Tennessee, Knoxville 
  (\email{mengesha@utk.edu}, \url{https://sites.google.com/utk.edu/tadelemengesha/home}).}}

\usepackage{amsopn}

\begin{document}

\maketitle

\begin{abstract}
This work studies the Cauchy problem on $\mathbb{R}^d$ ($d \ge 1$) for linearized isotropic state-based peridynamic elastodynamics with truncated fractional singular kernels of order $s \in (0, 1)$ and finite horizon $\delta > 0$. The state-based operator couples direct central-force bond interactions on $B_\delta(\bm{0})$ with collective interactions supported on the doubled horizon ball $B_{2\delta}(\bm{0})$.  We establish the exact tensor decomposition and spatial singularity structure of the matrix micromodulus kernel. We also prove sharp stability conditions ensuring Legendre--Hadamard ellipticity, smoothness, and the coercivity of the associated matrix Fourier multiplier. Using spectral decoupling, we prove global existence, uniqueness, and stability of distributional solutions for rough Cauchy data in Sobolev spaces $H^r(\mathbb{R}^d; \mathbb{R}^d)$ of arbitrary real order $r \in \mathbb{R}$. Finally, we establish strong convergence of the nonlocal state-based solutions in the vanishing-horizon limit $\delta \to 0$ to the classical Navier--Lam\'e system of linear elastodynamics with explicitly characterized effective Lam\'e moduli.
\end{abstract}



\section{Introduction}
Classical linear elasticity models deformation and wave propagation in solids via the Cauchy stress tensor and local balance laws~\cite{gurtin1973linear}. For a homogeneous, isotropic material, the displacement field is governed by the Navier--Lam\'e system
\begin{equation}\label{eq:navier-lame}
\rho\, \partial_{tt}\bm{u}(t, \bm{x}) - \mu \Delta \bm{u}(t, \bm{x}) - (\lambda + \mu) \nabla (\operatorname{div} \bm{u}(t, \bm{x})) = \bm{b}(t, \bm{x}), \qquad \bm{x}\in \mathbb{R}^d, \,t>0,
\end{equation}
where $\bm{u}: (0,\infty)\times \mathbb{R}^d \to \mathbb{R}^d$ is the displacement vector field, $\rho>0$ is the mass density, $\lambda$ and $\mu$ are the Lam\'e constants, and $\bm{b}$ is an applied body-force density. While successful in many engineering and mathematical applications, the model requires sufficient spatial regularity of displacements. When cracks initiate and propagate, or other discontinuities emerge, this smoothness assumption fails, limiting the applicability of the classical theory. One way to resolve this difficulty is to introduce extra kinematic descriptions that track evolving discontinuities, as in models of phase changes or elastic fracture mechanics \cite{marsden1994mathematical, hellan1984introduction, knowles1978failure, gurtin1973linear}. Alternatively, nonlocal continuum models have been proposed to unify continuous deformation and spontaneous crack formation within a single framework \cite{Rogula, Kroner, Kunin1,Kunin2, Eringen,bazant1988nonlocal,silling2000reformulation,silling2007peridynamic}. 

This work is motivated by nonlocal approaches, specifically, the peridynamics model proposed by Silling et al. \cite{silling2000reformulation,silling2007peridynamic}. To be precise, we study the elastodynamics of the linearized peridynamic model for isotropic materials given by 
\begin{equation}\label{eq:sbpd-system}
\begin{cases}
    \rho\, \partial_{tt} \bm{u}(t, \bm{x}) - \mathbb{L}_\delta [\bm{u} (t,\cdot) ] (\bm{x}) = \bm{b}( t, \bm{x}), &\qquad (t,\bm{x}) \in (0,\infty) \times \mathbb{R}^d, \\
    \bm{u}(0,\bm{x}) = \bm{u}_0(\bm{x}), &\qquad \bm{x} \in \mathbb{R}^d,\\
    \partial_t\bm{u}(0,\bm{x}) = \bm{v}_0(\bm{x}), &\qquad \bm{x} \in \mathbb{R}^d,
\end{cases}
\end{equation}
where $\mathbb{L}_\delta$ is the coupled vector-valued nonlocal operator
\begin{equation}\label{eq:leading-operator-def}
\mathbb{L}_{\delta}[\bm{u}](\bm{x}) := \text{p.v.} \int_{\mathbb{R}^d} \mathbb{K}_{\delta}(\bm{y}) \left( \bm{u}(\bm{x} + \bm{y}) - \bm{u}(\bm{x})\right)\ d\bm{y}, 
\end{equation}
with the matrix-valued micromodulus kernel $\mathbb{K}_\delta(\bm{y})\in\mathbb{R}^{d\times d}$ depending on the \textit{horizon} $\delta>0$, which represents the extent of material point interaction.  

The simplest linearized model comes from the linearization of the \emph{bond-based} model~\cite{silling2000reformulation}, where the force between material points $\bm{x}$ and $\bm{x}'$ is a central pairwise force along the bond $\bm{y} = \bm{x}' - \bm{x}$ and depends only on the relative displacement of the two points. In this case, the micromodulus kernel has the form $\mathbb{K}_\delta (\bm{y}) = \mathfrak{w}_\delta(\bm{y}) \frac{\bm{y}\otimes\bm{y}}{|\bm{y}|^2}$ and the influence function $\mathfrak{w}_\delta$ has the property that $\mathfrak{w}_\delta(\bm{y})=0$ if $|\bm{y}|>\delta$ ~ \cite{silling2010linearized}.   Bond-based models are mathematically tractable and have been studied extensively in static and dynamic settings~\cite{weckner2005effect, zimmermann2005continuum, weckner2009green, wang2017static, mikata2012analytical}. Their pairwise structure also imposes a serious constitutive restriction: for isotropic materials, Poisson's ratio is fixed at $\nu=1/4$ in three dimensions (and at $\nu=1/3$ in two dimensions). This restriction, which follows from Cauchy’s relations for central interatomic forces, limits the applicability of bond-based models to many engineering materials, including composites and materials with negative Poisson’s ratios~\cite{silling2007peridynamic, silling2010linearized}.

The \emph{state-based} peridynamic model, proposed by Silling and collaborators~\cite{silling2007peridynamic, silling2010linearized}, remedies this difficulty. In this model, the force on a bond depends not only on the stretch of that bond, but also on the collective deformation and volumetric dilatation of the surrounding material points. The corresponding micromodulus kernel is thus the sum of the direct bond-based interaction kernel $\mathfrak{w}_\delta(\bm{y}) \frac{\bm{y}\otimes\bm{y}}{\vert{}\bm{y}\vert{}^2}$ and a kernel $\mathbb{K}_{a, \delta}(\bm{y})$ that captures the indirect state-based contribution. As a result, the linearized model independently accounts for volumetric changes and shape-changing deformations, allowing it to represent the full range of Poisson’s ratios, $\nu \in (-1, 1/2)$, for isotropic materials~\cite{silling2010linearized, sarego2016linearized, le2017objectivity}.

The elastodynamics of bond-based peridynamic media has received considerable attention~\cite{silling2000reformulation,weckner2005effect, zimmermann2005continuum,weckner2009green,wang2017static,mikata2012analytical}, where dispersion relations, form of general solutions, dynamic Green’s functions, and
the jump conditions and evolutions of discontinuities were investigated. Recently, Wang, Xu, and Wang~\cite{wang2019elastodynamics} studied dispersion, dynamic Green's functions, and wave propagation for linearized isotropic state-based peridynamics in two and three dimensions; see also Ba\v{z}ant et al.~\cite{bazant2016wave} and Butt et al.~\cite{butt2017wave}. They derived an explicit Fourier multiplier matrix, showed that the indirect state-based interaction affects only the longitudinal mode, and obtained closed-form dynamic Green's functions for smooth data. That work, like much of the engineering literature on peridynamics, uses \emph{integrable} influence functions. With such a kernel, the spatial peridynamic operator is bounded on $L^2(\mathbb{R}^d)$, and the wave frequencies approach a fixed limit as the wave number increases.

A complementary mathematical literature considers nonlocal models with \emph{singular fractional kernels}~\cite{mengesha2015variational, du2012analysis, du2013analysis, bellido2015hyperelasticity, bellido2020bond}. An algebraic singularity of order $2s$, with $s\in(0,1)$, produces an unbounded operator of the same differential order as $(-\Delta)^s$. Such kernels naturally lead to fractional Sobolev energy spaces $H^s(\mathbb{R}^d)$, capture multiscale stress concentrations, and provide a useful link between nonlocal integro-differential models and classical differential equations~\cite{mengesha2015variational, du2013analysis}. 
Du and Zhou~\cite{du2011mathematical, zhou2010mathematical} developed foundational results on well-posedness, Fourier analysis, and nonlocal-to-local limits for linear peridynamic models. Their analysis concerns bond-based models on periodic domains or with nonlocal Dirichlet conditions and assumes data in $L^2$ or $H^s$. It therefore retains the bond-based restriction on Poisson's ratio and does not include the state-based volumetric-dilatation interaction. 

More recently, Dang, Alali, and Albin~\cite{dang2024regularity} studied solvability and regularity for linear state-based peridynamic equilibrium and evolution problems on the torus $\mathbb{T}^n$, using hypergeometric formulas for the multiplier eigenvalues. Their results give important information about periodic state-based operators. At the same time, periodicity restricts the frequency space to the lattice $\mathbb{Z}^n$, rather than the continuous spectrum relevant to wave dispersion, dynamic Green's tensors, and Cauchy problems on $\mathbb{R}^d$. 

In a related but different setting, Coclite, Dipierro, Maddalena, Orlando, and Valdinoci~\cite{coclite2026comparison}; see also~\cite{coclite2018wellposedness, coclite2021qualitative, coclite2022dispersive, coclite2023dispersive}; established a rigorous theory for a nonlocal wave equation on $\mathbb{R}^d$ in the Sobolev scale $H^r(\mathbb{R}^d)$, $r\in\mathbb{R}$, driven by a truncated fractional kernel:
\begin{equation}\label{eq:valdinoci-operator}
\begin{aligned}
\partial_{tt}\bm{u}(t, \bm{x}) - \mathcal{K}_\delta [\bm{u}(t, \cdot)](\bm{x}) = \bm{0}
\end{aligned}
\end{equation}
with 
\[\mathcal{K}_\delta [\bm{u}](\bm{x}) := -\frac{\kappa}{\delta^{2(1-s)}} \text{p.v.} \int_{B_\delta(\bm{0})} \frac{\bm{u}(\bm{x}) - \bm{u}(\bm{x}-\bm{y})}{|\bm{y}|^{d+2s}}\, d\bm{y}.
\]

They proved the existence and uniqueness of distributional solutions for rough initial data, and they studied both the limit $\delta\to0$ and the low-frequency asymptotics.

In this work, we follow the approach of~\cite{coclite2026comparison} to investigate the elastodynamics of the linearized isotropic state-based peridynamic system~\eqref{eq:leading-operator-def} with fractional singular kernels on $\mathbb{R}^d$. Specifically, for $s \in (0,1)$, we consider a vector-valued nonlocal operator $\mathbb{L}^{s}_{\delta}$ associated with a matrix-valued micromodulus kernel $\mathbb{K}^s_\delta(\bm{y}) \in \mathbb{R}^{d\times d}$ of the form
\begin{equation}\label{eq:kernel-decomp}
\mathbb{K}^s_\delta(\bm{y}) = \mathbb{K}^s_{b,\delta}(\bm{y}) + \mathbb{K}^s_{a,\delta}(\bm{y}) := 2k_0\, \mathfrak{w}^s_\delta(|\bm{y}|)\, \frac{\bm{y}\otimes \bm{y}}{|\bm{y}|^{2}} + \mathbb{K}^s_{a,\delta}(\bm{y}),
\end{equation}
where $\mathbb{K}^s_{b,\delta}(\bm{y})$ describes the direct bond-based interaction, and $\mathbb{K}^s_{a,\delta}(\bm{y})$ denotes the indirect state-based contribution generated by the nonlocal dilatation, given by
\begin{equation}\label{eq:indirect-kernel}
\mathbb{K}^s_{a,\delta}(\bm{y}) = -\operatorname{p.v.} \,\lambda_0 \int_{\mathbb{R}^d} \mathfrak{w}^s_\delta(|\bm{z}|)\, \mathfrak{w}^s_\delta(|\bm{z}+\bm{y}|)\, \bm{z}\otimes (\bm{z}+\bm{y})\, d\bm{z}.
\end{equation}
Here, the material constants $k_0$ and $\lambda_0$ depend on the shear modulus $\mu$ and Poisson's ratio $\nu$, while
\begin{equation}\label{eq:influence-fn}
\mathfrak{w}^s_\delta(|\bm{z}|) = C_{d,s}\, \delta^{2s-2} |\bm{z}|^{-d-2s} \chi_{B_\delta}(\bm{z}),\qquad C_{d,s} = \frac{2(1-s)}{d|B_1|}
\end{equation}
is the truncated fractional influence function supported in $B_\delta(\bm{0})$. Silling~\cite{silling2010linearized} first derived the decomposition~\eqref{eq:kernel-decomp} from kinematic considerations, and {\v{S}}ilhav{\'y}~\cite{silhavy2017higher} later established it via general representation theorems for isotropic functions.  We briefly demonstrate the derivation of~\eqref{eq:kernel-decomp} in the next section.

The results of this paper extend several features known for the scalar fractional wave equation in~\cite{coclite2026comparison} to the setting of strongly coupled, vector-valued elastodynamics \eqref{eq:sbpd-system}. Whereas existing analyses of linear peridynamics typically focus on bond-based models, periodic geometries, or smooth data, the  framework used in this work, following~\cite{coclite2026comparison}, accommodates arbitrary Sobolev regularity $H^r(\mathbb{R}^d; \mathbb{R}^d)$ for any $r\in\mathbb{R}$. Specifically, for every fixed $\delta>0$, we establish the global well-posedness of~\eqref{eq:sbpd-system} for data in vector-valued Sobolev spaces of arbitrary order: given $\bm{u}_0\in H^r(\mathbb{R}^d; \mathbb{R}^d)$, $\bm{v}_0\in H^{r-s}(\mathbb{R}^d; \mathbb{R}^d)$, and $\bm{b}\in L^1_{\mathrm{loc}}([0,\infty);H^{r-s}(\mathbb{R}^d; \mathbb{R}^d))$, there exists a unique distributional solution
\[
\bm{u}_\delta\in C([0,\infty);H^r(\mathbb{R}^d; \mathbb{R}^d))\cap C^1([0,\infty);H^{r-s}(\mathbb{R}^d; \mathbb{R}^d)).
\]
In Fourier variables, this solution admits the explicit representation in terms of the matrix multiplier $\mathbb{M}^s_\delta(\bm{\xi})$:
\begin{align}\label{eq:exact-fourier-sol}
\widehat{\bm{u}}_\delta(t, \bm{\xi}) &= \cos\left(t \sqrt{\frac{\mathbb{M}^s_\delta(\bm{\xi})}{\rho}}\right) \widehat{\bm{u}}_0(\bm{\xi}) + \left(\sqrt{\frac{\mathbb{M}^s_\delta(\bm{\xi})}{\rho}}\right)^{-1} \sin\left(t \sqrt{\frac{\mathbb{M}^s_\delta(\bm{\xi})}{\rho}}\right) \widehat{\bm{v}}_0(\bm{\xi}) \nonumber \\
&\quad + \frac{1}{\rho}\int_0^t \left(\sqrt{\frac{\mathbb{M}^s_\delta(\bm{\xi})}{\rho}}\right)^{-1} \sin\left((t-\tau)\sqrt{\frac{\mathbb{M}^s_\delta(\bm{\xi})}{\rho}}\right) \widehat{\bm{b}}(\tau, \bm{\xi})\, d\tau,
\end{align}
where the matrix square root is defined via the calculus of symmetric positive-definite matrices.

We next investigate the vanishing-horizon limit. We prove that, as $\delta\to 0$, $\bm{u}_\delta$ converges strongly in $C([0,T];H^r(\mathbb{R}^d; \mathbb{R}^d))\cap C^1([0,T];H^{r-1}(\mathbb{R}^d; \mathbb{R}^d))$ for every $T>0$ to the unique solution $\bm{u}$ of the classical Navier--Lam\'e system~\eqref{eq:navier-lame}, with the Lam\'e parameters $\lambda$ and $\mu$ identified explicitly in terms of the fractional micromodulus coefficients.

The remainder of the paper is organized as follows. In Section~\ref{sec:notations-functional-settings}, we fix the notation, introduce the spaces of vector-valued test functions and distributions, review the Fourier transform framework, detail the fractional Sobolev spaces $H^r(\mathbb{R}^d; \mathbb{R}^d)$, and formulate the precise notion of distributional solutions to the Cauchy problem~\eqref{eq:sbpd-system}. In Section~\ref{sec:acoustic-tensor}, we present the variational derivation and kernel structure of the fractional state-based peridynamic operator $\mathbb{L}^s_\delta$, compute its matrix Fourier multiplier $\mathbb{M}^s_\delta(\bm{\xi})$, and establish its orthogonal spectral decomposition into longitudinal and transverse modes. In Subsection \ref{subsec:fourier-multiplier} and Subsection \ref{sec:properties-multiplier},  we study the analytical properties of $\mathbb{M}^s_\delta(\bm{\xi})$, establish sharp convexity criteria ensuring Legendre--Hadamard ellipticity, and characterize its coercivity and asymptotic scaling. In subsequent sections, we establish global well-posedness for rough Cauchy data and asymptotic convergence to the classical Navier--Lam\'e system as $\delta \to 0$.

\section{Notations, Definitions, and Functional Settings}\label{sec:notations-functional-settings}
\subsection{Notation, Test Functions, and Distributions} \label{subsec:notation-distributions}
Throughout this paper, the dimension of the physical space is denoted by $d \in \mathbb{N}$ and we write $\mathbb{N}_0 := \mathbb{N} \cup \{0\}$. We present the analysis for $d\geq 2$ where both longitudinal and transverse wave modes co-exist. The results and proofs hold analogously for $d=1$ with standard scalar simplifications;  see Remark \ref{rem:d=1}. Points in $\mathbb{R}^d$ are represented as bold vectors $\bm{x} = (x_1, \dots, x_d)^\top$, and the Euclidean inner product and norm are assumed.  The open ball centered at $\bm{x} \in \mathbb{R}^d$ of radius $R > 0$ is denoted by $B_R(\bm{x}) := \{ \bm{y} \in \mathbb{R}^d : |\bm{y} - \bm{x}| < R \}$, with the abbreviation $B_R := B_R(\bm{0})$. The unit sphere in $\mathbb{R}^d$ is denoted by $\mathbb{S}^{d-1}$, and for any non-zero vector $\bm{x} \in \mathbb{R}^d \setminus \{\bm{0}\}$, we write $\hat{\bm{x}} := \bm{x}/|\bm{x}| \in \mathbb{S}^{d-1}$.

$\mathcal{D}(\mathbb{R}^d; \mathbb{R}^d) := C_c^\infty(\mathbb{R}^d; \mathbb{R}^d)$ denotes compactly supported smooth vector fields on $\mathbb{R}^d$. Its topological dual, $\mathcal{D}'(\mathbb{R}^d; \mathbb{R}^d)$, is the space of  vector-valued distributions.

$\mathcal{D}(\mathbb{R} \times \mathbb{R}^d; \mathbb{R}^d) := C_c^\infty(\mathbb{R} \times \mathbb{R}^d; \mathbb{R}^d)$ denotes the space of compactly supported smooth space-time vector fields on $\mathbb{R} \times \mathbb{R}^d$. Its topological dual is $\mathcal{D}'(\mathbb{R} \times \mathbb{R}^d; \mathbb{R}^d)$, the space of space-time vector-valued distributions.

For $\bm{u} = (u_1, \dots, u_d)^\top \in \mathcal{D}'(\mathbb{R}^d; \mathbb{R}^d)$ and $\bm{\phi} = (\phi_1, \dots, \phi_d)^\top \in \mathcal{D}(\mathbb{R}^d; \mathbb{R}^d)$, the duality pairing is defined component-wise by
\begin{equation}\label{eq:duality-pairing-spatial}
\langle \bm{u}, \bm{\phi} \rangle := \sum_{j=1}^d \langle u_j, \phi_j \rangle,
\end{equation}
where $\langle u_j, \phi_j \rangle$ is the standard duality pairing between the scalar distribution space $\mathcal{D}'(\mathbb{R}^d)$ and test space $\mathcal{D}(\mathbb{R}^d)$. Similar notation is used for duality pairing between space-time distributions and test functions.

For a vector field $\bm{v} \in \mathcal{S}(\mathbb{R}^d; \mathbb{R}^d)$, the Schwartz space of rapidly decreasing smooth functions,  its Fourier transform $\mathcal{F}[\bm{v}]$, also denoted by $\widehat{\bm{v}}$, is defined component-wise for all wavevectors $\bm{\xi} \in \mathbb{R}^d$ by
\begin{equation}\label{eq:fourier-def}
\widehat{\bm{v}}(\bm{\xi}) = \mathcal{F}[\bm{v}](\bm{\xi}) := \frac{1}{(2\pi)^{d/2}} \int_{\mathbb{R}^d} \bm{v}(\bm{x})\, e^{-\imath \bm{x} \cdot \bm{\xi}} \, d\bm{x}.
\end{equation}
The inverse Fourier transform of a field $\bm{\psi} \in \mathcal{S}(\mathbb{R}^d; \mathbb{C}^d)$ is given by
\begin{equation}\label{eq:inv-fourier-def}
\mathcal{F}^{-1}[\bm{\psi}](\bm{x}) := \frac{1}{(2\pi)^{d/2}} \int_{\mathbb{R}^d} \bm{\psi}(\bm{\xi})\, e^{\imath \bm{x} \cdot \bm{\xi}} \, d\bm{\xi} = \mathcal{F}[\bm{\psi}](-\bm{x}), \qquad \bm{x} \in \mathbb{R}^d.
\end{equation}
The Fourier transform is extended to the topological dual $\mathcal{S}'(\mathbb{R}^d; \mathbb{R}^d)$ of $\mathcal{S}(\mathbb{R}^d; \mathbb{R}^d)$, the space of tempered distributions, by standard duality: for every $\bm{u} \in \mathcal{S}'(\mathbb{R}^d; \mathbb{R}^d)$, its Fourier transform $\widehat{\bm{u}} \in \mathcal{S}'(\mathbb{R}^d; \mathbb{C}^d)$ is uniquely defined by
\begin{equation}\label{eq:fourier-distr}
\langle \widehat{\bm{u}}, \bm{\psi} \rangle = \langle \bm{u}, \widehat{\bm{\psi}} \rangle \qquad \text{for all } \bm{\psi} \in \mathcal{S}(\mathbb{R}^d; \mathbb{C}^d), 
\end{equation}
where the complex duality pairing $\langle \cdot, \cdot \rangle$ is assumed in the above.

A tempered distribution $\bm{u} \in \mathcal{S}'(\mathbb{R}^d; \mathbb{C}^d)$ is real-valued, i.e., $\bm{u} \in \mathcal{S}'(\mathbb{R}^d; \mathbb{R}^d)$, if and only if $\langle \bm{u}, \overline{\bm{\psi}} \rangle = \overline{\langle \bm{u}, \bm{\psi} \rangle}$ for all $\bm{\psi} \in \mathcal{S}(\mathbb{R}^d; \mathbb{C}^d)$. In the Fourier domain, this is equivalent to the Hermitian symmetry condition
\begin{equation}\label{eq:hermitian-symmetry}
\langle \widehat{\bm{u}}, \bm{\psi}(-\cdot) \rangle = \overline{\langle \widehat{\bm{u}}, \overline{\bm{\psi}} \rangle} \qquad \text{for all } \bm{\psi} \in \mathcal{S}(\mathbb{R}^d; \mathbb{C}^d),
\end{equation}
which means $\widehat{\bm{u}}(-\bm{\xi}) = \overline{\widehat{\bm{u}}(\bm{\xi})}$ for almost every $\bm{\xi} \in \mathbb{R}^d$.

For space-time vector fields or distributions $\bm{u}(t, \bm{x})$, the notation $\widehat{\bm{u}}(t, \bm{\xi})$ or \allowbreak $\mathcal{F}[\bm{u}(t, \cdot)](\bm{\xi})$ refers strictly to the Fourier transform taken with respect to the spatial variable $\bm{x} \in \mathbb{R}^d$, with the time variable $t \ge 0$ treated as a parameter.

\subsection{Sobolev Spaces of Arbitrary Order and Fractional Settings}
\label{subsec:sobolev-spaces}
We now introduce the family of vector-valued Sobolev spaces: the  
Bessel potential spaces $H^r(\mathbb{R}^d; \mathbb{R}^d)$ defined for a real regularity order $r \in \mathbb{R}$, and the fractional Sobolev--Slobodeckij spaces $W^{r,2}(\mathbb{R}^d; \mathbb{R}^d)$ defined via the Gagliardo seminorm, for $r\in (0,1)$. To maintain clarity and prevent notational conflict, we consistently use $r \in \mathbb{R}$ for the Sobolev regularity index, while reserving $s \in (0, 1)$ for the fractional singularity order of the peridynamic operator $\mathbb{L}^s_\delta$.

Given $r \in \mathbb{R}$, the Sobolev space $H^r(\mathbb{R}^d; \mathbb{R}^d)$ is defined as 
\begin{equation}\label{eq:sobolev-fourier-def}
H^r(\mathbb{R}^d; \mathbb{R}^d) := \left\{ \bm{u} \in \mathcal{S}'(\mathbb{R}^d; \mathbb{R}^d) : (1 + |\bm{\xi}|^2)^{\frac{r}{2}} \widehat{\bm{u}}(\bm{\xi}) \in L^2(\mathbb{R}^d; \mathbb{C}^d) \right\}.
\end{equation}
The space $H^r(\mathbb{R}^d; \mathbb{R}^d)$ is a Hilbert space when equipped with the inner product
\begin{equation}\label{eq:sobolev-inner-product}
(\bm{u}, \bm{v})_{H^r(\mathbb{R}^d; \mathbb{R}^d)} := \int_{\mathbb{R}^d} (1 + |\bm{\xi}|^2)^r \widehat{\bm{u}}(\bm{\xi}) \cdot \overline{\widehat{\bm{v}}(\bm{\xi})}\, d\bm{\xi},
\end{equation}
and the corresponding induced norm
\begin{equation}\label{eq:sobolev-norm}
\|\bm{u}\|_{H^r(\mathbb{R}^d; \mathbb{R}^d)} := \left( \int_{\mathbb{R}^d} (1 + |\bm{\xi}|^2)^r |\widehat{\bm{u}}(\bm{\xi})|^2 \, d\bm{\xi} \right)^{1/2}.
\end{equation}
When no ambiguity arises, we abbreviate $\|\bm{u}\|_{H^r(\mathbb{R}^d; \mathbb{R}^d)}$ as $\|\bm{u}\|_{H^r(\mathbb{R}^d)}$ or $\|\bm{u}\|_{H^r}$ (and similarly for $L^2(\mathbb{R}^d; \mathbb{R}^d)$).

For any $r > 0$, the negative-order space $H^{-r}(\mathbb{R}^d; \mathbb{R}^d)$ is isometrically isomorphic to the topological dual space $(H^r(\mathbb{R}^d; \mathbb{R}^d))'$ with respect to the continuous extension of the $L^2$-inner product~\cite{adams2003sobolev, mclean2000strongly}.  

When the regularity exponent $r \in (0, 1)$,  $H^r(\mathbb{R}^d; \mathbb{R}^d)$ is isomorphic to the fractional Sobolev--Slobodeckij space $W^{r,2}(\mathbb{R}^d; \mathbb{R}^d)$ (see~\cite{adams2003sobolev, dinezzo2012hitchhikers,mclean2000strongly}):
{\small \begin{equation}\label{eq:slobodeckij-space}
W^{r,2}(\mathbb{R}^d; \mathbb{R}^d) := \left\{ \bm{u} \in L^2(\mathbb{R}^d; \mathbb{R}^d) : [\bm{u}]_{H^r(\mathbb{R}^d; \mathbb{R}^d)}^2 := \int_{\mathbb{R}^d} \int_{\mathbb{R}^d} \frac{|\bm{u}(\bm{x}) - \bm{u}(\bm{y})|^2}{|\bm{x} - \bm{y}|^{d + 2r}} \, d\bm{x} \, d\bm{y} < \infty
\right\},
\end{equation}}
endowed with the equivalent norm
\begin{equation}\label{eq:gagliardo-norm}
\|\bm{u}\|_{W^{r,2}(\mathbb{R}^d; \mathbb{R}^d)} := \left( \|\bm{u}\|_{L^2(\mathbb{R}^d; \mathbb{R}^d)}^2 + [\bm{u}]_{H^r(\mathbb{R}^d; \mathbb{R}^d)}^2 \right)^{1/2},
\end{equation}
where $[\,\cdot\,]_{H^r}$ is the Gagliardo (or Aronszajn--Slobodeckij) seminorm. 
In particular, there exists a constant $C = C(d, r) \ge 1$ such that
\begin{equation}\label{eq:sobolev-equivalence}
\frac{1}{C} \|(1 + |\bm{\xi}|^2)^{\frac{r}{2}} \widehat{\bm{u}}\|_{L^2} \le \|\bm{u}\|_{W^{r,2}} \le C \|(1 + |\bm{\xi}|^2)^{\frac{r}{2}} \widehat{\bm{u}}\|_{L^2}.
\end{equation}
In our peridynamic setting, when $r = s \in (0, 1)$, the fractional Sobolev space \allowbreak $H^s(\mathbb{R}^d; \mathbb{R}^d)$ serves as the natural energy space associated with the nonlocal operator $\mathbb{L}^s_\delta$.

For non-integer exponents $r > 1$, decomposed uniquely as $r = m + \sigma$ with $m = \lfloor r \rfloor \in \mathbb{N}$ and $\sigma = r - m \in (0, 1)$, the space $H^r(\mathbb{R}^d; \mathbb{R}^d)$ coincides with
{\small \begin{equation}\label{eq:higher-order-sobolev}
H^r(\mathbb{R}^d; \mathbb{R}^d) = \left\{ \bm{u} \in H^m(\mathbb{R}^d; \mathbb{R}^d) : D^{\bm{k}} \bm{u} \in H^\sigma(\mathbb{R}^d; \mathbb{R}^d) \text{ for all $\bm{k}\in \mathbb{N}_0^{d}$, } |\bm{k}| = m \right\},
\end{equation}}
equipped with the equivalent natural norm
\begin{equation}\label{eq:higher-sobolev-norm}
\|\bm{u}\|_{H^r(\mathbb{R}^d; \mathbb{R}^d)}^2 \simeq \|\bm{u}\|_{H^m(\mathbb{R}^d; \mathbb{R}^d)}^2 + \sum_{|\bm{k}| = m} \left[ D^{\bm{k}} \bm{u} \right]_{H^\sigma(\mathbb{R}^d; \mathbb{R}^d)}^2.
\end{equation}
\subsection{Notion of Distributional Solution and Weak Formulation}
\label{subsec:distributional-solution}
We are now ready to state the precise concept of a distributional solution to the Cauchy problem for the state-based peridynamic system~\eqref{eq:sbpd-system}.
\begin{definition}
\label{distrsol}
Let $d \ge 1$, $s \in (0, 1)$, $\delta > 0$, $\rho > 0$, and $r \in \mathbb{R}$. Given $\bm{u}_0 \in H^r(\mathbb{R}^d; \mathbb{R}^d)$, $\bm{v}_0 \in H^{r-s}(\mathbb{R}^d; \mathbb{R}^d)$, and $\bm{b} \in L^1_{\text{loc}}([0, \infty); H^{r-s}(\mathbb{R}^d; \mathbb{R}^d))$, a mapping
\begin{equation}\label{eq:sbpd-sol-space}
\bm{u}_\delta \in C\big([0, \infty); H^r(\mathbb{R}^d; \mathbb{R}^d)\big) \cap C^1\big([0, \infty); H^{r-s}(\mathbb{R}^d; \mathbb{R}^d)\big)
\end{equation}
is a \emph{distributional solution} to the state-based peridynamic Cauchy problem~\eqref{eq:sbpd-system} if:
\begin{enumerate}
    \item[\rm(i)] For every test vector field $\bm{\phi} \in C_c^\infty((0, \infty) \times \mathbb{R}^d; \mathbb{R}^d)$,
    {\small \begin{equation}\label{eq:distrib-sbpd-pde}
    \int_0^\infty \Big\langle \bm{u}_\delta(t, \cdot), \, \rho\, \partial_{tt}\bm{\phi}(t, \cdot) - \mathbb{L}^s_\delta[\bm{\phi}(t, \cdot)] \Big\rangle \, dt = \int_0^\infty \big\langle \bm{b}(t, \cdot), \, \bm{\phi}(t, \cdot) \big\rangle \, dt,
    \end{equation}}
    {\emergencystretch=3em
    where $\langle \cdot, \cdot \rangle$ denotes the continuous Sobolev duality pairing between $H^m(\mathbb{R}^d; \mathbb{R}^d)$ and its dual $H^{-m}(\mathbb{R}^d; \mathbb{R}^d)$, 
    extending the standard $L^2(\mathbb{R}^d; \mathbb{R}^d)$ inner product.\par}
    \item[\rm(ii)] The initial conditions are attained in the strong Sobolev topology:
    \begin{equation}\label{eq:sbpd-initial-limits}
    \lim_{t \to 0^+} \|\bm{u}_\delta(t, \cdot) - \bm{u}_0\|_{H^r(\mathbb{R}^d)} = 0, \qquad \lim_{t \to 0^+} \|\partial_t \bm{u}_\delta(t, \cdot) - \bm{v}_0\|_{H^{r-s}(\mathbb{R}^d)} = 0.
    \end{equation}
\end{enumerate}
\end{definition}
We remark that~\eqref{eq:distrib-sbpd-pde} is well-defined for arbitrary $r \in \mathbb{R}$ because, as shown below in Corollary~\ref{cor:operator-schwartz} and Remark~\ref{rem:fractional-laplacian-contrast}, $\mathbb{L}^s_\delta$ maps $C_c^\infty(\mathbb{R}^d; \mathbb{R}^d)$ (and $\mathcal{S}(\mathbb{R}^d; \mathbb{R}^d)$) continuously into itself, and hence into $H^{-r}(\mathbb{R}^d; \mathbb{R}^d)$ for every $r \in \mathbb{R}$. Moreover, in~\eqref{eq:distrib-sbpd-pde} we utilized the formal self-adjointness of $\mathbb{L}^s_\delta$. Recall from~\eqref{eq:kernel-decomp}--\eqref{eq:influence-fn} that the micromodulus kernel is symmetric and even: $\mathbb{K}^s_\delta(-\bm{y}) = \mathbb{K}^s_\delta(\bm{y}) = [\mathbb{K}^s_\delta(\bm{y})]^\top$ for all $\bm{y} \in \mathbb{R}^d \setminus \{\bm{0}\}$. Consequently, $\mathbb{L}^s_\delta$ is formally self-adjoint on test functions:
\begin{equation}\label{eq:formal-self-adjoint}
(\mathbb{L}^s_\delta)^* = \mathbb{L}^s_\delta, \qquad \text{and} \qquad \int_{\mathbb{R}^d} \mathbb{L}^s_\delta[\bm{\psi}](\bm{x}) \cdot \bm{\varphi}(\bm{x})\, d\bm{x} = \int_{\mathbb{R}^d} \bm{\psi}(\bm{x}) \cdot \mathbb{L}^s_\delta[\bm{\varphi}](\bm{x})\, d\bm{x},
\end{equation}
for all $\bm{\psi}, \bm{\varphi} \in \mathcal{D}(\mathbb{R}^d; \mathbb{R}^d)$.

Furthermore, as discussed in \cite{coclite2026comparison},  if one considers space-time test vector fields $\bm{\phi} \in C_c^\infty([0, \infty) \times \mathbb{R}^d; \mathbb{R}^d)$ that do not necessarily vanish at $t = 0$, a standard time-cutoff and integration-by-parts argument combined with~\eqref{eq:sbpd-sol-space} and~\eqref{eq:sbpd-initial-limits} transfers the initial data into boundary trace pairings at $t = 0$, yielding the equivalent identity:
{\small \begin{equation}\label{eq:weak-form-sbpd}
 \begin{aligned}
&\int_0^\infty \Big\langle \bm{u}_\delta(t, \cdot), \, \rho\, \partial_{tt} \bm{\phi}(t, \cdot) - \mathbb{L}^s_\delta[\bm{\phi}(t, \cdot)] \Big\rangle \, dt\\
& = \rho \Big( \big\langle \bm{v}_0, \, \bm{\phi}(0, \cdot) \big\rangle - \big\langle \bm{u}_0, \, \partial_t \bm{\phi}(0, \cdot) \big\rangle \Big) + \int_0^\infty \big\langle \bm{b}(t, \cdot), \, \bm{\phi}(t, \cdot) \big\rangle \, dt.
\end{aligned}
\end{equation}}
In the unforced case $\bm{b} \equiv \bm{0}$ with normalized density $\rho = 1$, identity~\eqref{eq:weak-form-sbpd} simplifies to
\begin{equation}\label{eq:weak-form-sbpd-homog}
\begin{aligned}
\int_0^\infty &\Big\langle \bm{u}_\delta(t, \cdot), \, \partial_{tt} \bm{\phi}(t, \cdot) - \mathbb{L}^s_\delta[\bm{\phi}(t, \cdot)] \Big\rangle \, dt = \big\langle \bm{v}_0, \, \bm{\phi}(0, \cdot) \big\rangle - \big\langle \bm{u}_0, \, \partial_t \bm{\phi}(0, \cdot) \big\rangle.
\end{aligned}
\end{equation}

\subsection{Tensor Symmetries and Kernel Representations}
\label{subsec:tensor-symmetries}
For any unit direction vector $\bm{v} \in \mathbb{S}^{d-1}$, the orthogonal longitudinal and transverse projections onto $\bm{v}$ are given by \begin{equation} \label{eq:helmholtz-projectors-def}
  \mathbb{P}_\parallel(\bm{v}) := \bm{v} \otimes \bm{v} \qquad \text{and}\qquad\mathbb{P}_\perp(\bm{v}) := \mathbb{I} - \bm{v} \otimes \bm{v}, 
\end{equation}
respectively, where $\mathbb{I}$ denotes the $d \times d$ identity matrix. For any matrix $\mathbb{A} \in \mathbb{R}^{d\times d}$, we denote by $|\mathbb{A}| := (\operatorname{Tr}(\mathbb{A}^\top\mathbb{A}))^{1/2}$ its Frobenius norm and by $\|\mathbb{A}\| := \sup_{|\bm{w}|=1}|\mathbb{A}\bm{w}|$ its spectral operator $2$-norm.
For any non-zero vector $\bm{x} \in \mathbb{R}^d \setminus \{\bm{0}\}$, we adopt the shorthand notation $\mathbb{P}_\parallel(\hat{\bm{x}}) := \mathbb{P}_\parallel(\bm{x}/|\bm{x}|)$ and $\mathbb{P}_\perp(\hat{\bm{x}}) := \mathbb{P}_\perp(\bm{x}/|\bm{x}|)$.
Applying these operators decomposes any vector $\bm{u}$ into its longitudinal and transverse components $\bm{u} = \bm{u}_{\parallel} + \bm{u}_{\perp}$
\[
\bm{u}_{\parallel} =   \mathbb{P}_\parallel(\bm{v})\bm{u} = \left(\bm{u}\cdot\bm{v}\right) \bm{v}\qquad\text{and}\qquad \bm{u}_\perp = \mathbb{P}_\perp(\bm{v})\bm{u} = \bm{u}-\left(\bm{u}\cdot\bm{v}\right) \bm{v}.  
\]
The projection operators satisfy the standard orthogonal decomposition identities: 
\begin{equation*}
\begin{aligned}
    &\mathbb{P}_\parallel(\bm{v}) + \mathbb{P}_\perp(\bm{v}) = \mathbb{I},\quad
    \mathbb{P}_\parallel(\bm{v})^2 = \mathbb{P}_\parallel(\bm{v}),\quad
    \mathbb{P}_\perp(\bm{v})^2 = \mathbb{P}_\perp(\bm{v}),\quad\\
   & \|\mathbb{P}_\parallel(\bm{v})\| = \|\mathbb{P}_\perp(\bm{v})\| = 1, \quad \text{and}\quad 
    \mathbb{P}_\parallel(\bm{v})\mathbb{P}_\perp(\bm{v}) = \mathbb{P}_\perp(\bm{v})\mathbb{P}_\parallel(\bm{v}) = \mathbb{O}.
    \end{aligned}
\end{equation*}

We recall the notion of isotropy  which dictates the matrix structure of both spatial micromodulus kernels and their matrix Fourier symbols. We denote by $\text{O}(d)$ the full orthogonal
group on $\mathbb{R}^d$. 

We say a matrix-valued function $\mathbb{G} : \mathbb{R}^d \to \mathbb{R}^{d \times d}$  is \emph{isotropic} if 
    \begin{equation} \label{eq:isotropic-function-def}
        \mathbb{G}(\mathbb{Q}\bm{y}) = \mathbb{Q} \mathbb{G}(\bm{y}) \mathbb{Q}^\top \qquad \text{for all } \mathbb{Q} \in \text{O}(d) \text{ and all } \bm{y} \in \mathbb{R}^d.
    \end{equation}
    If $\mathbb{G}$ is isotropic and takes values in the space of symmetric matrices, standard representation theorems (see, e.g.,~\cite[Chapter~13]{antman2005nonlinear} or~\cite{silhavy2017higher}) yield
\[
\mathbb{G}(\bm{y}) = a(|\bm{y}|)\mathbb{I} + b(|\bm{y}|)\,\bm{y}\otimes \bm{y},
\]
where $a$ and $b$ are scalar radial functions determined by taking the trace and contracting with $\bm{y}\otimes\bm{y}$:
\[
d\, a(|\bm{y}|) + |\bm{y}|^2 b(|\bm{y}|) = \operatorname{Tr}\mathbb{G}(\bm{y}), \qquad |\bm{y}|^2 a(|\bm{y}|) + |\bm{y}|^4 b(|\bm{y}|) = \mathbb{G}(\bm{y}) : (\bm{y}\otimes\bm{y}).
\]
This representation allows us to write $\mathbb{G}$ in its canonical spectral decomposition as
\[
\mathbb{G}(\bm{y}) = \big(a(|\bm{y}|) + |\bm{y}|^2 b(|\bm{y}|)\big)\mathbb{P}_\parallel(\hat{\bm{y}}) + a(|\bm{y}|)\mathbb{P}_{\perp}(\hat{\bm{y}}),
\]
where $\hat{\bm{y}} = \bm{y}/|\bm{y}|$ for $\bm{y} \neq \bm{0}$.
    
    As an application of this representation formula, {\v{S}}ilhav{\'y}~\cite{silhavy2017higher} established the following result.

\begin{proposition}\label{prop:silhavy-rep}
Let $d \geq 2$ and let $\gamma : (0, \infty) \to \mathbb{R}$ be a measurable function satisfying $\int_{\mathbb{R}^d} |\bm{z}|^2 |\gamma(|\bm{z}|)|^2 \, d\bm{z} < \infty$. Define the matrix-valued map
\begin{equation}\label{eq:app-K-general}
\mathbb{G}_\gamma(\bm{y}) := \int_{\mathbb{R}^d} \gamma(|\bm{z}|) \gamma(|\bm{z}+\bm{y}|) \, \bm{z} \otimes (\bm{z}+\bm{y}) \, d\bm{z} \qquad (\bm{y} \in \mathbb{R}^d).
\end{equation}
Then $\mathbb{G}_\gamma$ is isotropic and takes values in the space of symmetric matrices. Consequently, for every $\bm{y} \in \mathbb{R}^d \setminus \{\bm{0}\}$, $\mathbb{G}_\gamma(\bm{y})$ admits the unique representation
\begin{equation}\label{eq:app-canonical-form}
\mathbb{G}_\gamma(\bm{y}) = a_\gamma(|\bm{y}|) \mathbb{I} + b_\gamma(|\bm{y}|) ({\bm{y}} \otimes {\bm{y}})
\end{equation}
in terms of two scalar radial functions $a_\gamma, b_\gamma : (0, \infty) \to \mathbb{R}$. 
\end{proposition}
    
   \section{The State-Based Peridynamic Operator and Its Fourier Multiplier}
\label{sec:acoustic-tensor}

\subsection{Derivation and Decomposition of the State-Based Peridynamic Kernel}

In the linearized state-based framework of Silling~\cite{silling2010linearized,silling2007peridynamic,silling2000reformulation} (see also~\cite{du2013analysis, mengesha2014constrained}), the isotropic peridynamic force density $\mathbb{L}^s_\delta[\bm{u}](\bm{x})$ associated with a displacement field $\bm{u}$ is defined via the principle of virtual work as the negative Fr\'echet derivative of the total stored elastic energy $E^s_\delta[\bm{u}]$. Specifically, its first variation in the direction of any test field $\bm{v} \in \mathcal{D}(\mathbb{R}^d; \mathbb{R}^d)$ satisfies
\begin{equation}\label{eq:first-variation}
\delta E^s_\delta[\bm{u}][\bm{v}] = - \int_{\mathbb{R}^d} \mathbb{L}^s_\delta[\bm{u}](\bm{x}) \cdot \bm{v}(\bm{x}) \, d\bm{x}.
\end{equation}
The total stored elastic energy splits into a direct bond-based (deviatoric/shear) contribution $E^s_{b,\delta}[\bm{u}]$ and an indirect state-based (dilatational) contribution $E^s_{a,\delta}[\bm{u}]$,
\begin{equation}\label{eq:total-stored-energy}
E^s_\delta[\bm{u}] = E^s_{b,\delta}[\bm{u}] + E^s_{a,\delta}[\bm{u}],
\end{equation}
which induces a corresponding additive decomposition of the force density operator:
\begin{equation}\label{eq:operator-additive-split}
\mathbb{L}^s_\delta = \mathbb{L}^s_{b, \delta} + \mathbb{L}^s_{a, \delta}.
\end{equation}
We follow \cite{silling2007peridynamic, silling2010linearized} to give a quick derivation of the explicit representations for each contribution in~\eqref{eq:total-stored-energy}--\eqref{eq:operator-additive-split}. Using the linearized scalar extension state (bond stretch) along the bond vector $\bm{x}' - \bm{x}$,
\begin{equation}\label{eq:scalar-stretch-state}
\tilde{e}_{\bm{u}}\langle \bm{x}', \bm{x} \rangle := (\bm{u}(\bm{x}') - \bm{u}(\bm{x})) \cdot \frac{\bm{x}' - \bm{x}}{|\bm{x}' - \bm{x}|},
\end{equation}
together with the fractional influence function $\mathfrak{w}^s_\delta(|\bm{x}'-\bm{x}|)$ defined in~\eqref{eq:influence-fn}, the direct bond-based stored elastic energy takes the form
\begin{equation}\label{eq:energy-bond}
E^s_{b, \delta}[\bm{u}] = \frac{k_0}{2} \int_{\mathbb{R}^d} \int_{B_\delta(\bm{x})} \mathfrak{w}^s_\delta(|\bm{x}'-\bm{x}|) \big(\tilde{e}_{\bm{u}}\langle \bm{x}', \bm{x} \rangle\big)^2 \, d\bm{x}' \, d\bm{x},
\end{equation}
where $k_0 > 0$ denotes the direct micromodulus shear parameter, and the indices $s \in (0, 1)$ and $\delta > 0$ indicate the fractional order and horizon, respectively.

Taking the first variation of $E^s_{b,\delta}[\bm{u}]$ in the direction of $\bm{v} \in \mathcal{D}(\mathbb{R}^d; \mathbb{R}^d)$ and exploiting the symmetry of the integrand under interchanging $\bm{x}$ and $\bm{x}'$ yields
\begin{align*}
\delta E^s_{b,\delta}[\bm{u}][\bm{v}]
&= k_0 \int_{\mathbb{R}^d} \int_{B_\delta(\bm{x})} \mathfrak{w}^s_\delta(|\bm{x}'-\bm{x}|) \, \tilde{e}_{\bm{u}}\langle \bm{x}', \bm{x} \rangle \, \tilde{e}_{\bm{v}}\langle \bm{x}', \bm{x} \rangle \, d\bm{x}' \, d\bm{x} \\
&= -\int_{\mathbb{R}^d} \Bigl( \operatorname{p.v.} \int_{B_\delta(\bm{x})} 2k_0 \, \mathfrak{w}^s_\delta(|\bm{x}'-\bm{x}|) \frac{(\bm{x}'-\bm{x})\otimes(\bm{x}'-\bm{x})}{|\bm{x}'-\bm{x}|^2} \\
&\qquad\qquad\qquad\qquad\qquad\qquad\qquad\qquad \times (\bm{u}(\bm{x}') - \bm{u}(\bm{x})) \, d\bm{x}' \Bigr) \cdot \bm{v}(\bm{x})\, d\bm{x}.
\end{align*}
Matching this identity with~\eqref{eq:first-variation} isolates the direct bond-based force density acting at $\bm{x}$:
\begin{equation}\label{eq:bond-operator-derivation}
\begin{aligned}
\mathbb{L}^s_{b, \delta} [\bm{u}](\bm{x}) &= \operatorname{p.v.} \int_{B_\delta(\bm{x})} \mathbb{K}^s_{b, \delta} (\bm{x}' - \bm{x}) (\bm{u}(\bm{x}') - \bm{u}(\bm{x})) \, d\bm{x}'\\
&= \operatorname{p.v.} \int_{B_\delta(\bm{0})} \mathbb{K}^s_{b, \delta} (\bm{y}) (\bm{u}(\bm{x}+\bm{y}) - \bm{u}(\bm{x})) \, d\bm{y},
\end{aligned}
\end{equation}
where the direct bond micromodulus tensor is given by
\begin{equation}\label{eq:bond-kernel-matrix}
\mathbb{K}^s_{b, \delta} (\bm{y}) = 2k_0 \, \mathfrak{w}^s_\delta(|\bm{y}|) (\hat{\bm{y}} \otimes \hat{\bm{y}}). 
\end{equation}
It is clear from the above formula that $\mathbb{K}^s_{b, \delta}$ is isotropic: $\mathbb{K}^s_{b, \delta} (\mathbb{Q} \bm{y}) = \mathbb{Q} \mathbb{K}^s_{b, \delta} (\bm{y})\mathbb{Q}^\top$, for $\mathbb{Q}\in  \operatorname{O}(d)$ and all $\bm{y} \in \mathbb{R}^d$.

To capture volumetric deformation, we define the nonlocal dilatation $\theta^s_\delta[\bm{u}](\bm{x})$ by weighting the bond stretch~\eqref{eq:scalar-stretch-state}:
\begin{equation}\label{eq:vol-dilatation}
\theta^s_\delta[\bm{u}](\bm{x}) := \int_{B_\delta(\bm{x})} \mathfrak{w}^s_\delta(|\bm{x}'-\bm{x}|) |\bm{x}'-\bm{x}| \, \tilde{e}_{\bm{u}}\langle \bm{x}', \bm{x} \rangle \, d\bm{x}'.
\end{equation}
Setting $\bm{z} = \bm{x}' - \bm{x}$ and defining the odd vector-valued kernel $\bm{q}^s_\delta(\bm{z}) := \mathfrak{w}^s_\delta(|\bm{z}|)\bm{z}$, we have $\int_{B_\delta(\bm{0})} \bm{q}^s_\delta(\bm{z}) \, d\bm{z} = \bm{0}$, in the p.v. sense, so the $\bm{u}(\bm{x})$ term drops out and~\eqref{eq:vol-dilatation} reduces to
\begin{equation}\label{eq:dilatation-correlation}
\theta^s_\delta[\bm{u}](\bm{x}) = \int_{\mathbb{R}^d} \bm{q}^s_\delta(\bm{z}) \cdot (\bm{u}(\bm{x}+\bm{z}) - \bm{u}(\bm{x})) \, d\bm{z} = \operatorname{p.v.}  \int_{\mathbb{R}^d} \bm{q}^s_\delta(\bm{z}) \cdot \bm{u}(\bm{x}+\bm{z}) \, d\bm{z}.
\end{equation}
The indirect state-based stored elastic energy is then given by
\begin{equation}\label{eq:energy-state}
E^s_{a, \delta}[\bm{u}] = \frac{\lambda_0}{2} \int_{\mathbb{R}^d} \big(\theta^s_\delta[\bm{u}](\bm{x})\big)^2 \, d\bm{x},
\end{equation}
where $\lambda_0 \in \mathbb{R}$ may take either sign depending on Poisson's ratio, subject to the convexity and Legendre--Hadamard ellipticity conditions established in Subsection~\ref{subsec:fourier-multiplier}.

Taking the first variation of $E^s_{a,\delta}[\bm{u}]$ and comparing with~\eqref{eq:first-variation} yields the indirect state-based force density
\begin{equation}\label{eq:state-operator-convolution}
\begin{aligned}
\mathbb{L}^s_{a,\delta}[\bm{u}](\bm{x}) &=  \operatorname{p.v.}~ \lambda_0 \int_{\mathbb{R}^d} \theta^s_\delta[\bm{u}](\bm{x}+\bm{y}) \bm{q}^s_\delta(\bm{y}) \, d\bm{y}\\
&= \operatorname{p.v.} \int_{\mathbb{R}^d} \mathbb{K}^s_{a,\delta}(\bm{y}) (\bm{u}(\bm{x}+\bm{y}) - \bm{u}(\bm{x})) \, d\bm{y},
\end{aligned}
\end{equation}
with the auto-correlation micromodulus kernel, understood in the p.v. sense, 
\begin{equation}\label{eq:indirect-kernel-autocorr}
\begin{aligned}
\mathbb{K}^s_{a,\delta}(\bm{y}) &:= -  \operatorname{p.v.}~\lambda_0  \int_{\mathbb{R}^d} \bm{q}^s_\delta(\bm{z}) \otimes \bm{q}^s_\delta(\bm{z}+\bm{y}) \, d\bm{z}\\
&= -  \operatorname{p.v.}~\lambda_0 \int_{\mathbb{R}^d} \mathfrak{w}^s_\delta(|\bm{z}|) \, \mathfrak{w}^s_\delta(|\bm{z}+\bm{y}|) \, \bm{z} \otimes (\bm{z}+\bm{y}) \, d\bm{z}.
\end{aligned}
\end{equation}
We note that since $\operatorname{supp}(\mathfrak{w}^s_\delta) \subset B_\delta(\bm{0})$, the integrand in~\eqref{eq:indirect-kernel-autocorr} is supported on the lens-shaped intersection $\Omega_\delta(\bm{y}) := B_\delta(\bm{0}) \cap B_\delta(-\bm{y})$, which is nonempty if and only if $|\bm{y}| < 2\delta$. Hence $\operatorname{supp}(\mathbb{K}^s_{a,\delta}) \subset B_{2\delta}(\bm{0})$, reflecting the two-scale interaction structure of state-based peridynamics: direct bond forces act within radius $\delta$, whereas indirect dilatational interactions extend to radius $2\delta$. Notice also that the kernel for $\mathbb{K}^s_{a,\delta}(\bm{y})$ has two singularities at $\bm{0}$ and $-\bm{y}$. 

We next obtain a semi-explicit representation for $\mathbb{K}^s_{a,\delta}$. From \eqref{eq:indirect-kernel-autocorr}, we define the truncated radial function $\psi_\varepsilon(|\bm{z}|) := \mathfrak{w}^s_\delta(|\bm{z}|)\chi_{\{|\bm{z}| > \varepsilon\}}$ for $\varepsilon > 0$. Then for every $\varepsilon > 0,$ $|\bm{z}|^2 |\psi_\varepsilon(|\bm{z}|)|^2 \in L^{1}(\mathbb{R}^d)$ holds, so Proposition~\ref{prop:silhavy-rep} applies directly to $\mathbb{G}_{\psi_\varepsilon}(\bm{y})$. Passing to the limit $\varepsilon \to 0^+$ for $\bm{y} \in \mathbb{R}^d \setminus (\{\bm{0}\} \cup \partial B_\delta(\bm{0}))$, 
$\mathbb{K}^s_{a,\delta}(\bm{y})$ decomposes canonically as
\begin{equation}\label{eq:state-kernel-decomp}
\mathbb{K}^s_{a,\delta}(\bm{y}) = -\lambda_0 \Big( A^s_\delta(|\bm{y}|) \mathbb{I} + B^s_\delta(|\bm{y}|) (\hat{\bm{y}} \otimes \hat{\bm{y}}) \Big)
\end{equation}
for two scalar radial functions $A^s_\delta$ and $B^s_\delta$ that are defined in the p.v.\ sense.  We find them as follows.  Taking the trace and the longitudinal projection of $\mathbb{K}^s_{a,\delta}(\bm{y})$ in ~\eqref{eq:indirect-kernel-autocorr} and~\eqref{eq:state-kernel-decomp} yields
\begin{align}
-\lambda_0 \big( d A^s_\delta(|\bm{y}|) + B^s_\delta(|\bm{y}|) \big)
&= - \operatorname{p.v.} \, \lambda_0 \int_{\Omega_\delta(\bm{y})} \mathfrak{w}^s_\delta(|\bm{z}|) \mathfrak{w}^s_\delta(|\bm{z}+\bm{y}|) \big( |\bm{z}|^2 + \bm{z} \cdot \bm{y} \big) \, d\bm{z}, \label{eq:trace-K} \\
-\lambda_0 \big( A^s_\delta(|\bm{y}|) + B^s_\delta(|\bm{y}|) \big)
&= - \operatorname{p.v.} \, \lambda_0 \int_{\Omega_\delta(\bm{y})} \mathfrak{w}^s_\delta(|\bm{z}|) \mathfrak{w}^s_\delta(|\bm{z}+\bm{y}|) \notag \\
&\qquad\qquad\qquad\qquad\qquad\qquad \times \Big( (\bm{z} \cdot \hat{\bm{y}})^2 + |\bm{y}|(\bm{z} \cdot \hat{\bm{y}}) \Big) \, d\bm{z}, \label{eq:long-K}
\end{align}
where $\Omega_\delta(\bm{y}) = B_\delta(\bm{0}) \cap B_\delta(-\bm{y})$. For $d \ge 2$, subtracting~\eqref{eq:long-K} from~\eqref{eq:trace-K} cancels the cross term $\bm{z} \cdot \bm{y} = |\bm{y}|(\bm{z} \cdot \hat{\bm{y}})$ and isolates $A^s_\delta$:
\begin{equation}\label{eq:A-radial-def}
A^s_\delta(|\bm{y}|) = \frac{1}{d-1} \int_{\Omega_\delta(\bm{y})} \mathfrak{w}^s_\delta(|\bm{z}|) \mathfrak{w}^s_\delta(|\bm{z}+\bm{y}|) |\bm{z}_\perp|^2 \, d\bm{z}.
\end{equation}
where after writing $\bm{z}_\perp := \mathbb{P}_\perp(\hat{\bm{y}}) \bm{z} $ and $z_\parallel :=\bm{z}\cdot \hat{\bm{y}}$, we used the relation  $|\bm{z}|^2 - |z_\parallel |^2 = |\bm{z}_\perp|^2$. 
Substituting~\eqref{eq:A-radial-def} back into~\eqref{eq:long-K} then gives
\begin{equation}\label{eq:B-radial-def}
B^s_\delta(|\bm{y}|) = \operatorname{p.v.} \,\int_{\Omega_\delta(\bm{y})} \mathfrak{w}^s_\delta(|\bm{z}|) \mathfrak{w}^s_\delta(|\bm{z}+\bm{y}|) \left[ |{z}_\parallel|^2 + |\bm{y}|z_\parallel - \frac{|\bm{z}_\perp|^2}{d-1} \right] \, d\bm{z}.
\end{equation}

Next, substituting $\mathfrak{w}^s_\delta(|\bm{z}|) = C_{d,s} \delta^{2s-2} |\bm{z}|^{-d-2s} \chi_{B_\delta}(\bm{z})$ into~\eqref{eq:A-radial-def}--\eqref{eq:B-radial-def}, we perform a dimensionless rescaling to isolate the fractional singularity. Introducing the normalized variable $\bm{v} := \bm{z}/|\bm{y}|$ and the dimensionless ratio $\eta := |\bm{y}|/\delta \in (0, 2)$, we have $d\bm{z} = |\bm{y}|^d \, d\bm{v}$, and $\Omega_\delta(\bm{y})$ maps onto the rescaled lens $\tilde{\Omega}_\eta(\hat{\bm{y}}) := B_{1/\eta}(\bm{0}) \cap B_{1/\eta}(-\hat{\bm{y}})$.

Decomposing $\bm{v}$ via $v_\parallel := \bm{v} \cdot \hat{\bm{y}}$ and $|\bm{v}_\perp|^2 := |\bm{v}|^2 - v_\parallel^2$ yields the factorizations
\begin{align}
A^s_\delta(|\bm{y}|) &= \frac{C_{d,s}^2}{\delta^{d+2}} \Big( \frac{|\bm{y}|}{\delta} \Big)^{2-d-4s} \mathcal{I}_A\Big( \frac{|\bm{y}|}{\delta} \Big) = C_{d,s}^2 \delta^{4s-4} |\bm{y}|^{2-d-4s} \mathcal{I}_A\Big( \frac{|\bm{y}|}{\delta} \Big), \label{eq:A-scaled} \\
B^s_\delta(|\bm{y}|) &= \frac{C_{d,s}^2}{\delta^{d+2}} \Big( \frac{|\bm{y}|}{\delta} \Big)^{2-d-4s} \mathcal{I}_B\Big( \frac{|\bm{y}|}{\delta} \Big) = C_{d,s}^2 \delta^{4s-4} |\bm{y}|^{2-d-4s} \mathcal{I}_B\Big( \frac{|\bm{y}|}{\delta} \Big), \label{eq:B-scaled}
\end{align}
where the dimensionless shape functions $\mathcal{I}_A, \mathcal{I}_B : (0, 2) \to \mathbb{R}$, depending on $\eta$ alone by rotational invariance, are given by
\begin{align}
\mathcal{I}_A(\eta) &:= \frac{1}{d-1} \int_{\tilde{\Omega}_\eta(\hat{\bm{y}})} \frac{|\bm{v}_\perp|^2}{|\bm{v}|^{d+2s} |\bm{v}+\hat{\bm{y}}|^{d+2s}} \, d\bm{v}, \label{eq:IA-def} \\
\mathcal{I}_B(\eta) &:=  \operatorname{p.v.} ~\int_{\tilde{\Omega}_\eta(\hat{\bm{y}})} \frac{v_\parallel^2 + v_\parallel - \frac{|\bm{v}_\perp|^2}{d-1}}{|\bm{v}|^{d+2s} |\bm{v}+\hat{\bm{y}}|^{d+2s}} \, d\bm{v}. \label{eq:IB-def}
\end{align}
We note that the integrands of $\mathcal{I}_A(\eta)$ and $\mathcal{I}_B(\eta)$ exhibit singularities at the poles $\bm{v} = \bm{0}$ and $\bm{v} = -\hat{\bm{y}}$ (which lie in the interior of $\tilde{\Omega}_\eta(\hat{\bm{y}})$ whenever $\eta \in (0, 1)$). Nevertheless, both integrals are well-defined for all $\eta \in (0, 2)$: in the pointwise sense for $s \in (0, 1/2)$, and in the principal value sense for $s \in [1/2, 1)$. Their regularity and asymptotic behavior as $\eta \to 0^+$ and $\eta \to 2^-$ are established in Appendix~\ref{sec:appendix-shape-functions}.

Combining the direct bond kernel $\mathbb{K}^s_{b,\delta}$ from~\eqref{eq:bond-kernel-matrix} and the indirect state-based kernel $\mathbb{K}^s_{a,\delta}$ from~\eqref{eq:state-kernel-decomp}, the total micromodulus kernel $\mathbb{K}^s_\delta(\bm{y}) = \mathbb{K}^s_{b,\delta}(\bm{y}) + \mathbb{K}^s_{a,\delta}(\bm{y})$ takes the canonical form
\begin{equation}\label{eq:total-kernel-decomposed}
\mathbb{K}^s_\delta(\bm{y}) = \phi^s_\delta(|\bm{y}|) \mathbb{P}_\parallel(\hat{\bm{y}}) + \psi^s_\delta(|\bm{y}|) \mathbb{P}_\perp(\hat{\bm{y}}),
\end{equation}
where the transverse and longitudinal kernel coefficients are given, respectively, by
\begin{equation}\label{eq:psi-def}
    \psi^s_\delta(|\bm{y}|) := -\lambda_0 A^s_\delta(|\bm{y}|) = -\frac{\lambda_0 C_{d,s}^2}{\delta^{d+2}} \left( \frac{|\bm{y}|}{\delta} \right)^{2-d-4s} \mathcal{I}_A\left( \frac{|\bm{y}|}{\delta} \right)
\end{equation}
and $\phi^s_\delta(|\bm{y}|) := 2k_0 \mathfrak{w}^s_\delta(|\bm{y}|) - \lambda_0 ( A^s_\delta(|\bm{y}|) + B^s_\delta(|\bm{y}|))$ and in terms of the shape functions 
{\small \begin{equation}\label{eq:phi-def}
\begin{aligned}
 \phi^s_\delta(|\bm{y}|)
    = \frac{C_{d,s}}{\delta^{d+2}}\Big(\frac{|\bm{y}|}{\delta}\Big)^{-d-2s}
    \left[ 2k_0 \chi_{B_\delta}(\bm{y}) - \lambda_0 C_{d,s}\Big(\frac{|\bm{y}|}{\delta}\Big)^{2-2s}
    \left(\mathcal{I}_A\Big(\frac{|\bm{y}|}{\delta}\Big) + \mathcal{I}_B\Big(\frac{|\bm{y}|}{\delta}\Big)\right) \right].
\end{aligned}
\end{equation}}

\begin{remark}[The one-dimensional case]\label{rem:d=1}
When $d=1$, the system reduces to a scalar model in which the displacement $u(t,x)$ and micromodulus kernel $\mathbb{K}_{\delta}^{s}(y)$ are scalar-valued. Because transverse modes are absent, $\mathcal{I}_{A}(\eta) \equiv 0$, and the remaining shape function simplifies to
\begin{equation}\label{eq:I_B_1D}
\mathcal{I}_{B}(\eta) =  \operatorname{p.v.} ~\int_{\tilde{\Omega}_{\eta}(\hat{y})} \frac{v_{\parallel}^2 + v_{\parallel}}{|v|^{1+2s}|v+\hat{y}|^{1+2s}} \, dv,
\end{equation}
where $\hat{y} := y/|y| \in \{\pm 1\}$ and $v_\parallel := v\hat{y}$. Accordingly, although the main theorems in this paper are stated for $d\geq 2$ to encompass full vector-tensor coupling, all well-posedness, energy, and vanishing-horizon convergence results carry over directly to $d=1$ under these scalar reductions.
\end{remark}

\subsection{The Singularity Structure of the Kernel \texorpdfstring{$\mathbb{K}_\delta^s$}{K_delta^s}}

In this subsection, we analyze the singularity structure of the micromodulus kernel $\mathbb{K}_\delta^s$, which is governed by the regularity and asymptotic behavior of the shape functions $\mathcal{I}_A$ and $\mathcal{I}_B$. We begin with the following lemma.

\begin{lemma}\label{lem:shape-function-properties}
Let $d \ge 2$. The shape functions $\mathcal{I}_A$ and $\mathcal{I}_B$ satisfy the following properties:
\begin{enumerate}
    \item[\rm(i)] For each $s \in (0, 1)$, there exists a constant $C_A = C_A(d,s) > 0$ such that
    \[
    \sup_{\eta \in (0, 2)} |\mathcal{I}_A(\eta)| \le C_A < \infty.
    \]
    \item[\rm(ii)] For each $s \in (0, 1/2)$, there exists a constant $C_B = C_B(d,s) > 0$ such that
    \[
    \sup_{\eta \in (0, 2)} |\mathcal{I}_B(\eta)| \le C_B < \infty.
    \]
    \item[\rm(iii)] For each $s \in [1/2, 1)$ and $\eta \in (0, 2) \setminus \{1\}$, $\mathcal{I}_B(\eta)$ is well-defined—in {\it p.v.} for $\eta \in (0,1)$, and as an $L^1$-integral for $\eta \in (1,2)$. Moreover, $\mathcal{I}_B(\eta) \to -\infty$ as $\eta \to 1$, with the two-sided asymptotic expansion
    \begin{equation}\label{eq:lem-IB-asymp-unified}
    \mathcal{I}_B(\eta) = 
    \begin{cases}
    -C(d,s) \, |1-\eta|^{1-2s} + r_B(\eta) & \text{if } s \in (1/2, 1), \\[4pt]
    C(d,s) \, \ln(|1-\eta|) + r_B(\eta) & \text{if } s = 1/2,
    \end{cases}
    \end{equation}
    for a constant $C(d,s) > 0$ and a remainder satisfying $\displaystyle \sup_{\eta \in (2/3, 4/3)\setminus\{1\}} |r_B(\eta)| < \infty$.
\end{enumerate}
\end{lemma}
\begin{proof}
We only give the proof of items $\text{(i)}$ and $\text{(ii)}$ here. The proof of item $\text{(iii)}$ will be given in Appendix \ref{sec:appendix-shape-functions}.

Recall from~\eqref{eq:IA-def}--\eqref{eq:IB-def} that for a dimensionless bond ratio $\eta = |\bm{y}|/\delta \in (0, 2)$, the shape functions $\mathcal{I}_A(\eta)$ and $\mathcal{I}_B(\eta)$ are defined over the scaled lens-shaped domain $\tilde{\Omega}_\eta(\hat{\bm{y}}) := B_{1/\eta}(\bm{0}) \cap B_{1/\eta}(-\hat{\bm{y}})$. To see geometric symmetries, we translate the coordinate origin to the midpoint between the singular poles $\bm{v} = \bm{0}$ and $\bm{v} = -\hat{\bm{y}}$ via the affine shift:
\begin{equation}\label{eq:lem-app-affine-shift}
\bm{z} = \bm{v} + \frac{1}{2}\hat{\bm{y}}.
\end{equation}
Under this transformation, the longitudinal coordinate becomes $z_\parallel := \bm{z} \cdot \hat{\bm{y}} = v_\parallel + 1/2$, while the transverse coordinate field remains unchanged: $\bm{z}_\perp = \bm{v}_\perp$. Then it follows that $|\bm{v}|^2 |\bm{v} + \hat{\bm{y}}|^2 = (|\bm{z}|^2 + 1/4)^2 - z_\parallel^2$. The integration domain $\tilde{\Omega}_\eta(\hat{\bm{y}})$ transforms into a lens $D_\eta$ strictly symmetric about the origin:
\begin{equation}\label{eq:lem-app-lens-domain-def}
D_\eta := B_{1/\eta}\left(\tfrac{1}{2}\hat{\bm{y}}\right) \cap B_{1/\eta}\left(-\tfrac{1}{2}\hat{\bm{y}}\right) = \left\{ \bm{z} \in \mathbb{R}^d : \left| \bm{z} \pm \frac{1}{2}\hat{\bm{y}} \right| < \frac{1}{\eta} \right\}.
\end{equation}
Note that the lens $D_\eta$ is non-empty if and only if $2/\eta > 1 \iff \eta < 2$; for $\eta \ge 2$, $D_\eta = \emptyset$, establishing the compact support of $\mathcal{I}_A$ and $\mathcal{I}_B$ on $[0, 2]$.
Now after introducing the notations 
 \begin{equation}\label{eq:lem-app-H-kernel-def}
H(\bm{z}) := \Big( \Big( |\bm{z}|^2 + \frac{1}{4} \Big)^2 - z_\parallel^2 \Big)^{-\frac{d+2s}{2}},\quad g_A(\bm{z}) := \frac{|\bm{z}_\perp|^2}{d-1}, \quad g_B(\bm{z}) := z_\parallel^2 - \frac{1}{4} - \frac{|\bm{z}_\perp|^2}{d-1}
\end{equation}
the shape functions simplify as an integral over the symmetric domain 
\begin{equation}\label{eq:lem-app-IA-IB-centered}
\mathcal{I}_A(\eta) = \int_{D_\eta} g_A(\bm{z}) H(\bm{z}) \, d\bm{z}, \qquad \mathcal{I}_B(\eta) = \int_{D_\eta} g_B(\bm{z}) H(\bm{z}) \, d\bm{z}.
\end{equation}
Since $D_\eta \subset \mathbb{R}^d$ for all $\eta \in (0, 2)$, we have the uniform bounds 
\begin{equation}
\mathcal{I}_A(\eta) 
\le \int_{\mathbb{R}^d} g_A(\bm{z}) H(\bm{z}) \, d\bm{z}\quad \text{and} \quad |\mathcal{I}_B(\eta)|\leq \int_{\mathbb{R}^d} |g_B(\bm{z})| H(\bm{z}) \, d\bm{z}.
\end{equation}
Note $\mathcal{I}_A(\eta) > 0$ for all $\eta \in (0, 2)$, since $g_A(\bm{z})>0$ almost everywhere. 
Thus, it suffices to prove that $g_A H \in L^1(\mathbb{R}^d)$ for all $s \in (0, 1)$, and $g_B H \in L^1(\mathbb{R}^d)$ for all $s \in (0, 1/2)$.  To that end, fix $\tau \in (0, 1/4)$, set $B_1 = B_\tau((1/2)\hat{\bm{y}})$ and $B_2=B_\tau\big((-1/2)\hat{\bm{y}}\big)$ and $R > 1$. Partition $\mathbb{R}^d = B_1\cup B_2 \cup E_R \cup F_R$ where 
$E_R = B_R(\bm{0}) \setminus (B_1 \cup B_2)$ is the intermediate domain  and $F_R = \mathbb{R}^d \setminus B_R(\bm{0})$ is the far field domain.

In the neighborhood of singularities  ($B_1 \cup B_2$), we may use the change of variables $\bm{z} \mapsto -\bm{z}$ to see that the integrals over $B_1$ and $B_2$ are identical. On $B_1$, set local coordinates $\bm{\rho} = \bm{z} - (1/2)\hat{\bm{y}}$ with $\rho = |\bm{\rho}| < \tau$. Then since $|\bm{z} + (1/2)\hat{\bm{y}}| \ge 1 - \tau \ge 3/4$, we have, for some $M_1>0,$
\[H(\bm{z}) = H(\bm{\rho} + (1/2)\hat{\bm{y}}) \le M_1 \rho^{-(d+2s)}, \quad \text{and}\quad g_A(\bm{z}) = \frac{|\bm{\rho}_\perp|^2}{d-1} \le \frac{\rho^2}{d-1}. \]
Thus switching to polar coordinates, we see that for $s\in (0, 1)$
\[
\int_{B_1} |g_A H| \, d\bm{z} \le C \int_0^\tau \rho^2 \cdot \rho^{-(d+2s)} \cdot \rho^{d-1} \, d\rho = C \int_0^\tau \rho^{1-2s} \, d\rho < \infty.
\]
For $g_B$, we first see that $g_B(\bm{z}) = g_{B}(\bm{\rho} + (1/2)\hat{\bm{y}})= \rho_\parallel + \frac{d}{d-1}\rho_\parallel^2 - \frac{\rho^2}{d-1}$, and therefore, there exists a constant $K_1>0$ such that $|g_B(\bm{z})| \le K_1 \rho$. Thus, for $s\in (0, 1/2)$, 
\[
\int_{B_1} |g_B H| \, d\bm{z} \le C \int_0^\tau \rho \cdot \rho^{-(d+2s)} \cdot \rho^{d-1} \, d\rho = C \int_0^\tau \rho^{-2s} \, d\rho < \infty. 
\]
The integrability of both $g_A H $ and $g_B H$ in the bounded intermediate domain $E_R$, follows from the observation that the singularities are outside of $\bar{E}_R.$

In the far field $F_R$,  $|\bm{z}| \ge R > 1$, and so $H(\bm{z}) \le 2^{2(d+2s)} |\bm{z}|^{-2d-4s}$, and both  $|g_{A}(\bm{z})|$ and $|g_B(\bm{z})|$ are bounded by $C |\bm{z}|^2$ for some positive constant $C$. In polar coordinates,
\[
\int_{F_R} |g_{A} H| \, d\bm{z} \le C \int_R^\infty z^2 \cdot z^{-2d-4s} \cdot z^{d-1} \, dz = C \int_R^\infty z^{1-d-4s} \, dz < \infty 
\]
provided $d + 4s > 2$, which holds unconditionally for all $d \ge 2$ and $s > 0$. Similar estimates hold for $|g_{B} H|$. Summing across $B_1, B_2, E_R,$ and $F_R$ completes the proof.
\end{proof}

\begin{remark}\label{rem:sing-prof}
    Some remarks are in order.  We begin by noting that from the above proof, as $\eta \to 0^{+}$, $
\chi_{D_{\eta}}(\bm{z})\to 1$  for all $\bm{z}\in \mathbb{R}^d$. As a consequence,  by the Dominated Convergence Theorem, using the integrability of $g_A H$ for $s\in (0, 1)$, 
   \begin{equation}\label{eq:IA-zero-lim}
    \lim_{\eta \to 0^+} \mathcal{I}_A(\eta) = \int_{\mathbb{R}^d} g_A(\bm{z}) H(\bm{z}) \, d\bm{z} \in (0, \infty).
    \end{equation}
    Similarly, using again the integrability of $g_B H$ for $s\in (0, 1/2)$, we have 
    \begin{equation}\label{eq:IB-zero-lim}
    \lim_{\eta \to 0^+} \mathcal{I}_B(\eta) = \int_{\mathbb{R}^d} g_B(\bm{z}) H(\bm{z}) \, d\bm{z} \in (-\infty, \infty).
    \end{equation}
    Next, as $\eta \to 2^-$, the domain $D_\eta$ contracts to the origin $\bm{z} = \bm{0}$, and so $|D_\eta| \to 0$. As a consequence, we have 
    \begin{equation}\label{eq:cutoff-zero-lim}
    \lim_{\eta \to 2^-} \mathcal{I}_A(\eta) = 0, \qquad \lim_{\eta \to 2^-} \mathcal{I}_B(\eta) = 0.
    \end{equation}
The proof of $|D_\eta| \to 0$ as $\eta \to 2^{-}$ and asymptotic properties will be given in the appendix. 

Finally, from item \text{(iii)}, and the above observations, we see that for $s\in [1/2, 1)$, 
 there exists a constant $C>0$ such that 
\[
|\mathcal{I}_B(\eta)| \leq C(1 + \mathcal{S}_s(\eta))
\]
for all $\eta\in (0, 2)\setminus\{1\}$, where  the singularity  profile of $\mathcal{S}_s(\eta)$ is defined for $\eta \in (0, 2) \setminus \{1\}$ by:
    \begin{equation}\label{eq:Ss-def}
    \mathcal{S}_s(\eta) := 
    \begin{cases}
    |1 - \eta|^{1-2s} & \text{if } s \in (1/2, 1), \\[4pt]
    -\ln\left(|1 - \eta|\right) & \text{if } s = 1/2.
    \end{cases}
    \end{equation}

\end{remark}
Next, we utilize the singularity structure of the shape functions to determine the order of singularities of the kernel $\mathbb{K}^{s}_{\delta}$.
\begin{proposition}
\label{prop:kernel-bound}\label{bound}
For all $s \in (0, 1)$, near the origin $\bm{y} \to \bm{0}$, $|\mathbb{K}^{s}_{\delta}(\bm{y})|$ behaves like $|\bm{y}|^{-d-2s}$, and as a consequence the kernel has a finite second moment 
    \begin{equation}\label{eq:kernel-second-moment}
    \int_{B_{2\delta}(\bm{0})} |\bm{y}|^2 \left| \mathbb{K}^s_\delta(\bm{y}) \right| \, d\bm{y} < \infty.
    \end{equation}
    To be precise, for $s\in (0, 1/2)$ \begin{equation}\label{eq:kernel-two-term-bound}
    \left| \mathbb{K}^s_{\delta}(\bm{y}) \right| \leq C \left( |\bm{y}|^{-d-2s} + |\bm{y}|^{2-d-4s} \right) \chi_{B_{2\delta}}(\bm{y}) \leq C' |\bm{y}|^{-d-2s} \chi_{B_{2\delta}}(\bm{y}),
    \end{equation}
    for every $\bm{y} \in B_{2\delta}(\bm{0}) \setminus \{\bm{0}\}$ and for some constants $C$ and $C'$ that depend only on $d, s, \delta, k_0, \lambda_0$. 

For $s \in [1/2, 1)$ and every $\bm{y} \in B_{2\delta}(\bm{0}) \setminus \big( \{\bm{0}\} \cup \partial B_\delta(\bm{0}) \big)$, we have 
    \begin{equation}\label{eq:kernel-crit-bound}
    \left| \mathbb{K}^s_{\delta}(\bm{y}) \right| \leq C \left( |\bm{y}|^{-d-2s} + |\bm{y}|^{2-d-4s} \left( 1 + \mathcal{S}_s\left( \frac{|\bm{y}|}{\delta} \right) \right) \right) \chi_{B_{2\delta}}(\bm{y}),
    \end{equation}
  for a constant $C > 0$ that depends only on $d, s, \delta, k_0, \lambda_0$ where $\mathcal{S}_s$ is as given by \eqref{eq:Ss-def}. 

\end{proposition}
\begin{proof}
The proof follows from the canonical decomposition~\eqref{eq:total-kernel-decomposed} and the formulas for $\psi_{\delta}^{s}(|\bm{y}|)$ and $\phi_{\delta}^{s}(|\bm{y}|)$ in terms of the shape functions $\mathcal{I}_A$ and $\mathcal{I}_B$ given  in~\eqref{eq:psi-def}--\eqref{eq:phi-def}. Indeed, from \eqref{eq:total-kernel-decomposed}  
\begin{equation}\label{eq:norm-decomp-bound}
\left| \mathbb{K}^s_{\delta}(\bm{y}) \right| \leq C_d \left( \left| \psi_{\delta}^{s}(|\bm{y}|) \right| + \left| \phi_\delta^{s}(|\bm{y}|) \right| \right).
\end{equation}
First, the coefficient   $\psi^s_\delta(|\bm{y}|)$, given by the formula in \eqref{eq:psi-def}, can be estimated using Lemma~\ref{lem:shape-function-properties} as 
\begin{equation}
\begin{aligned}
\left| \psi^s_\delta(|\bm{y}|) \right| &= |\lambda_0| \frac{C_{d,s}^2}{\delta^{d+2}} \left( \frac{|\bm{y}|}{\delta} \right)^{2-d-4s} \mathcal{I}_A\left( \frac{|\bm{y}|}{\delta} \right) \chi_{B_{2\delta}}(\bm{y})\\
&\leq C_1 |\bm{y}|^{2-d-4s} \chi_{B_{2\delta}}(\bm{y}),
\end{aligned}
\end{equation}
where $C_1 = |\lambda_0| C_{d,s}^2 \delta^{4s-4} C_A$.

Second, the coefficient $\phi^s_\delta(|\bm{y}|)$, given in formula~\eqref{eq:phi-def} can be estimated using Lemma~\ref{lem:shape-function-properties}. The estimate will depend on the range of $s$. If $s\in (0, 1/2)$, then by  Lemma~\ref{lem:shape-function-properties}
\begin{align}
\left| \phi^s_\delta(|\bm{y}|) \right| &\leq 2k_0 \mathfrak{w}^s_\delta(|\bm{y}|) + |\lambda_0| \frac{C_{d,s}^2}{\delta^{d+2}} \Big( \frac{|\bm{y}|}{\delta} \Big)^{2-d-4s} \Big( \mathcal{I}_A\Big( \frac{|\bm{y}|}{\delta} \Big) + \Big| \mathcal{I}_B\Big( \frac{|\bm{y}|}{\delta} \Big) \Big| \Big) \chi_{B_{2\delta}}(\bm{y})\nonumber\\
&\leq 2k_0 \mathfrak{w}^s_\delta(|\bm{y}|) +  C|\bm{y}|^{2-d-4s} \chi_{B_{2\delta}}(\bm{y})\label{eq:phi-split-bound}\\
&=C (|\bm{y}|^{-d-2s} +|\bm{y}|^{2-d-4s}) \chi_{B_{2\delta}}(\bm{y}),\nonumber 
\end{align}
 since  $2k_0 \mathfrak{w}^s_\delta(|\bm{y}|) = C_2 |\bm{y}|^{-d-2s} \chi_{B_\delta}(\bm{y})$ with $C_2 = 2k_0 C_{d,s} \delta^{2s-2}$, establishing \eqref{eq:kernel-two-term-bound}.
If  $s\in [1/2, 1)$, then by Lemma \ref{lem:shape-function-properties} item \text{(iii)} and Remark \ref{rem:sing-prof}
\[
 \mathcal{I}_A\Big( \frac{|\bm{y}|}{\delta} \Big) + \Big| \mathcal{I}_B\Big( \frac{|\bm{y}|}{\delta} \Big)\Big| \leq C\left(1  + \mathcal{S}_s\Big( \frac{|\bm{y}|}{\delta} \Big)\right).
\]
Thus, following the same procedure used for the estimate in \eqref{eq:phi-split-bound}, we obtain \eqref{eq:kernel-crit-bound}.

The finiteness of the second moment of $\mathbb{K}_\delta^s$ now follows from the above estimates since 
for $s \in (0, 1/2)$, the integrand $|\bm{y}|^2 |\mathbb{K}^s_\delta(\bm{y})|$ over $B_{2\delta}(\bm{0})$ is bounded by $C' |\bm{y}|^{2-d-2s}$, which is integrable near the origin because $2 - d - 2s > -d$, and for $s \in [1/2, 1)$, using~\eqref{eq:kernel-crit-bound}, we can estimate as 
\begin{align}
\int_{B_{2\delta}(\bm{0})} |\bm{y}|^2 \left| \mathbb{K}^s_\delta(\bm{y}) \right| \, d\bm{y} &\le C \int_{B_{2\delta}(\bm{0})} \left( |\bm{y}|^{2-d-2s} + |\bm{y}|^{4-d-4s} \left( 1 + \mathcal{S}_s\left(\frac{|\bm{y}|}{\delta}\right) \right) \right) d\bm{y} \nonumber \\
&= C \omega_{d-1} \int_0^{2\delta} \left( r^{1-2s} + r^{3-4s} \left( 1 + \mathcal{S}_s\left(\frac{r}{\delta}\right) \right) \right) dr.
\end{align}
Near $r = 0$, $r^{1-2s}$ is integrable since $1-2s > -1$ in this range, and $r^{3-4s}$ is integrable since $3-4s > -1$. Near the horizon sphere $r = \delta$, the radial weight $r^{3-4s}$ is smooth and positive, while $\mathcal{S}_s(r/\delta)$ behaves as $|1 - r/\delta|^{1-2s}$ for $s > 1/2$ (and $\ln\frac{1}{|1-r/\delta|}$ for $s = 1/2$). Because $s < 1$, the exponent satisfies $1 - 2s > -1$, which ensures that $\int_{\delta/2}^{3\delta/2} |1 - r/\delta|^{1-2s} dr < \infty$. This establishes \eqref{eq:kernel-second-moment}. 
\end{proof}

Proposition~\ref{prop:kernel-bound} establishes the singularity hierarchy of the isotropic state-based peridynamic kernel: the direct bond-based interaction governs the principal singularity of order $\mathcal{O}(\vert{}\bm{y}\vert{}^{-d-2s})$ at the origin, while the collective state-based interaction yields a strictly milder singularity of order $\mathcal{O}(\vert{}\bm{y}\vert{}^{2-d-4s})$ there. For $s \in [1/2, 1)$, the state-based term also exhibits a localized, integrable singularity on $\partial B_\delta(\bm{0})$.

As a consequence of the singularity structure of the matrix micromodulus kernel and the finiteness of its second moment given in Proposition~\ref{prop:kernel-bound}, we obtain the following regularity and duality properties of the state-based peridynamic operator on the Schwartz space.

\begin{corollary}
\label{cor:operator-schwartz}
Let $d \ge 2$, $s \in (0, 1)$, and $\delta > 0$. The state-based peridynamic operator $\mathbb{L}^s_\delta$ satisfies the following properties:
\begin{enumerate}
    \item[\rm(i)] For every $\bm{u} \in \mathcal{S}(\mathbb{R}^d; \mathbb{R}^d)$, the principal value $\mathbb{L}^s_\delta \bm{u}(\bm{x})$ is well-defined pointwise for all $\bm{x} \in \mathbb{R}^d$, and $\mathbb{L}^s_\delta \bm{u} \in \mathcal{S}(\mathbb{R}^d; \mathbb{R}^d)$.
    \item[\rm(ii)] For every $\bm{u}, \bm{v} \in \mathcal{S}(\mathbb{R}^d; \mathbb{R}^d)$, the action of $\mathbb{L}^s_\delta$ is given by the symmetric bilinear energy form
    \begin{equation}\label{eq:action-bilinear-form}
    \langle \mathbb{L}^s_\delta \bm{u}, \bm{v} \rangle = - \frac{1}{2}\int_{\mathbb{R}^d}\int_{\mathbb{R}^d} (\bm{u}(\bm{y}) - \bm{u}(\bm{x})) \cdot \mathbb{K}^s_\delta(\bm{y} - \bm{x}) (\bm{v}(\bm{y}) - \bm{v}(\bm{x})) \, d\bm{y} d\bm{x}.
    \end{equation}
    In particular, $\mathbb{L}^s_\delta$ is formally self-adjoint on $L^2(\mathbb{R}^d; \mathbb{R}^d)$, that is, $(\mathbb{L}^s_\delta)^* = \mathbb{L}^s_\delta$, satisfying
    \begin{equation}\label{eq:L2-self-adjoint-action}
    \langle \mathbb{L}^s_\delta \bm{u}, \bm{v} \rangle = \langle \bm{u}, \mathbb{L}^s_\delta \bm{v} \rangle \qquad \text{for all } \bm{u}, \bm{v} \in \mathcal{S}(\mathbb{R}^d; \mathbb{R}^d).
    \end{equation}
\end{enumerate}
\end{corollary}
\begin{proof}
We first prove part~(i). Let $\bm{u} \in \mathcal{S}(\mathbb{R}^d; \mathbb{R}^d)$ and fix $\bm{x} \in \mathbb{R}^d$. By definition of the principal value integral,
\begin{equation}\label{eq:pv-trunc}
\mathbb{L}^s_\delta \bm{u}(\bm{x}) = \lim_{\varepsilon \to 0^+} \int_{B_{2\delta}(\bm{0}) \setminus B_\varepsilon(\bm{0})} \mathbb{K}^s_\delta(\bm{z}) (\bm{u}(\bm{x}+\bm{z}) - \bm{u}(\bm{x})) \, d\bm{z}.
\end{equation}
Since $\mathbb{K}^s_\delta(-\bm{z}) = \mathbb{K}^s_\delta(\bm{z})$ is even, the odd component $\frac{1}{2}(\bm{u}(\bm{x}+\bm{z}) - \bm{u}(\bm{x}-\bm{z}))$ under $\bm{z} \mapsto -\bm{z}$ integrates to zero on the symmetric punctured ball $B_{2\delta}(\bm{0}) \setminus B_\varepsilon(\bm{0})$. Therefore, for each $\varepsilon > 0$,
\begin{equation}\label{eq:centered-diff-int}
\int_{B_{2\delta}(\bm{0}) \setminus B_\varepsilon(\bm{0})} \mathbb{K}^s_\delta(\bm{z}) (\bm{u}(\bm{x}+\bm{z}) - \bm{u}(\bm{x})) \, d\bm{z} = \frac{1}{2} \int_{B_{2\delta}(\bm{0}) \setminus B_\varepsilon(\bm{0})} \mathbb{K}^s_\delta(\bm{z}) \mathfrak{D}^2_{\bm{z}} \bm{u}(\bm{x}) \, d\bm{z},
\end{equation}
where $\mathfrak{D}^2_{\bm{z}} \bm{u}(\bm{x}) := \bm{u}(\bm{x}+\bm{z}) - 2\bm{u}(\bm{x}) + \bm{u}(\bm{x}-\bm{z})$ is the second-order centered difference. By Taylor's formula with integral remainder,
\[
|\mathfrak{D}^2_{\bm{z}} \bm{u}(\bm{x})| =\left| \int_0^1 (1-t) \Big( D^2 \bm{u}(\bm{x}+t\bm{z}) + D^2 \bm{u}(\bm{x}-t\bm{z}) \Big)(\bm{z}, \bm{z}) \, dt\right| \leq |\bm{z}|^2 \|D^2\bm{u}\|_{L^{\infty}(\mathbb{R}^d)}. 
\]
Thus, the integrand in \eqref{eq:centered-diff-int} is dominated on $B_{2\delta}(\bm{0})$ by $\frac{1}{2} \|D^2 \bm{u}\|_{L^\infty} |\bm{z}|^2 |\mathbb{K}^s_\delta(\bm{z})|.$ 
Since $\int_{B_{2\delta}(\bm{0})} |\bm{z}|^2 |\mathbb{K}^s_\delta(\bm{z})| \, d\bm{z} < \infty$ for all $s \in (0, 1)$, by Proposition~\ref{prop:kernel-bound}, we may apply the Lebesgue Dominated Convergence Theorem to conclude that the limit $\varepsilon \to 0^+$ exists, converges absolutely, and yields the representation
\begin{equation}\label{eq:L-centered-diff-rep}
\mathbb{L}^s_\delta \bm{u}(\bm{x}) = \frac{1}{2} \int_{B_{2\delta}(\bm{0})} \mathbb{K}^s_\delta(\bm{z}) \big( \bm{u}(\bm{x}+\bm{z}) - 2\bm{u}(\bm{x}) + \bm{u}(\bm{x}-\bm{z}) \big) \, d\bm{z}.
\end{equation}

To prove that $\mathbb{L}^s_\delta \bm{u} \in \mathcal{S}(\mathbb{R}^d; \mathbb{R}^d)$, let $\bm{\alpha} \in \mathbb{N}_0^d$ be an arbitrary multi-index and let $N \in \mathbb{N}_0$. Differentiating under the integral sign in~\eqref{eq:L-centered-diff-rep}, which is justified by dominated convergence because $D^{\bm{\alpha}}\bm{u} \in \mathcal{S}(\mathbb{R}^d; \mathbb{R}^d)$, we obtain
\[
D^{\bm{\alpha}} \mathbb{L}^s_\delta \bm{u}(\bm{x}) = \frac{1}{2} \int_{B_{2\delta}(\bm{0})} \mathbb{K}^s_\delta(\bm{z}) \mathfrak{D}^2_{\bm{z}} (D^{\bm{\alpha}}\bm{u})(\bm{x}) \, d\bm{z}.
\]
For any $\bm{z}\in B_{2\delta}(\bm{0})$, $\bm{x} \in \mathbb{R}^d$ and $t \in [0, 1]$, the triangle inequality gives $|\bm{x}| \le |\bm{x} \pm t\bm{z}| + 2\delta$, and hence Peetre's inequality yields $(1+|\bm{x}|)^N \le (1+2\delta)^N (1+|\bm{x} \pm t\bm{z}|)^N$. Therefore, applying Taylor's formula once again, 
\[
(1+|\bm{x}|)^N |\mathfrak{D}^2_{\bm{z}} (D^{\bm{\alpha}}\bm{u})(\bm{x})| \le (1+2\delta)^N |\bm{z}|^2 \sup_{\bm{y} \in \mathbb{R}^d} \Big( (1+|\bm{y}|)^N |D^2 D^{\bm{\alpha}} \bm{u}(\bm{y})| \Big).
\]
Since $\bm{u} \in \mathcal{S}(\mathbb{R}^d; \mathbb{R}^d)$, the quantity $C_{N, \bm{\alpha}}(\bm{u}) := \sup_{\bm{y} \in \mathbb{R}^d} (1+|\bm{y}|)^N |D^2 D^{\bm{\alpha}} \bm{u}(\bm{y})|$ is finite for every $N \in \mathbb{N}_0$ and every multi-index $\bm{\alpha}$. Multiplying by $(1+|\bm{x}|)^N$ and taking the supremum over $\bm{x} \in \mathbb{R}^d$, we obtain
\[
\sup_{\bm{x} \in \mathbb{R}^d} (1+|\bm{x}|)^N |D^{\bm{\alpha}} \mathbb{L}^s_\delta \bm{u}(\bm{x})| \le \frac{(1+2\delta)^N C_{N, \bm{\alpha}}(\bm{u})}{2} \int_{B_{2\delta}(\bm{0})} |\bm{z}|^2 |\mathbb{K}^s_\delta(\bm{z})| \, d\bm{z} < \infty.
\]
This proves that every Schwartz semi-norm of $\mathbb{L}^s_\delta \bm{u}$ is finite, hence $\mathbb{L}^s_\delta \bm{u} \in \mathcal{S}(\mathbb{R}^d; \mathbb{R}^d)$.

Next, we establish the action identity~\eqref{eq:action-bilinear-form} in part~(ii). For any $\bm{u}, \bm{v} \in \mathcal{S}(\mathbb{R}^d; \mathbb{R}^d)$, the $L^2$-inner product is given by
\begin{align*}
\langle \mathbb{L}^s_\delta \bm{u}, \bm{v} \rangle &= \int_{\mathbb{R}^d} \mathbb{L}^s_\delta \bm{u}(\bm{x}) \cdot \bm{v}(\bm{x}) \, d\bm{x}\\
&= \lim_{\varepsilon \to 0^+} \int_{\mathbb{R}^d} \left( \int_{|\bm{y}-\bm{x}| > \varepsilon} \mathbb{K}^s_\delta(\bm{y}-\bm{x}) (\bm{u}(\bm{y}) - \bm{u}(\bm{x})) \, d\bm{y} \right) \cdot \bm{v}(\bm{x}) \, d\bm{x}\\
&=- \frac{1}{2} \int_{\mathbb{R}^d}\int_{\mathbb{R}^d} (\bm{u}(\bm{y}) - \bm{u}(\bm{x})) \cdot \mathbb{K}^s_\delta(\bm{y}-\bm{x}) (\bm{v}(\bm{y}) - \bm{v}(\bm{x})) \, d\bm{y} d\bm{x}, 
\end{align*}
where the last equality follows from 
interchanging the integration variables $\bm{x} \leftrightarrow \bm{y}$ on the truncated symmetric region $\Omega_\varepsilon := \{(\bm{x}, \bm{y}) \in \mathbb{R}^d \times \mathbb{R}^d : |\bm{y}-\bm{x}| > \varepsilon\}$, the symmetry of the matrix  $\mathbb{K}^s_\delta(\bm{x}-\bm{y}) = [\mathbb{K}^s_\delta(\bm{y}-\bm{x})]^\top = \mathbb{K}^s_\delta(\bm{y}-\bm{x})$ and letting $\varepsilon \to 0^+$. Note that since $\bm{u}, \bm{v}\in \mathcal{S}(\mathbb{R}^d; \mathbb{R}^{d})$, $\operatorname{supp}(\mathbb{K}^s_\delta) \subset \overline{B_{2\delta}(\bm{0})}$, and $\mathbb{K}^s_\delta$ has finite second moment,  the integrand is integrable in $\mathbb{R}^d\times \mathbb{R}^d$, which justifies the application of the  Dominated Convergence Theorem to pass to the limit. 

Finally, since $\mathbb{K}^s_\delta(\bm{y}-\bm{x})$ is symmetric, the right-hand side of~\eqref{eq:action-bilinear-form} is invariant under swapping $\bm{u}$ and $\bm{v}$. 
Thus, the formal $L^2$-adjoint satisfies $(\mathbb{L}^s_\delta)^* = \mathbb{L}^s_\delta$, completing the proof.
\end{proof}

\begin{remark}
\label{rem:fractional-laplacian-contrast}
It is instructive to contrast the Schwartz regularity $\mathbb{L}^s_\delta : \mathcal{S}(\mathbb{R}^d; \mathbb{R}^d) \to \mathcal{S}(\mathbb{R}^d; \mathbb{R}^d)$ with the behavior of the classical fractional Laplacian $(-\Delta)^s$ on $\mathbb{R}^d$ (see, e.g., Silvestre~\cite{silvestre2007regularity}). For $(-\Delta)^s$, the singular kernel $c_{d,s}|\bm{z}|^{-d-2s}$ extends across all of $\mathbb{R}^d$ (infinite horizon, $\delta = \infty$). Consequently, for a non-trivial smooth test function $\bm{u} \in C_c^\infty(\mathbb{R}^d)$, $(-\Delta)^s \bm{u}(\bm{x})$ exhibits algebraic decay at infinity:
$$(-\Delta)^s \bm{u}(\bm{x}) = - c_{d,s} \vert{}\bm{x}\vert{}^{-d-2s} \int_{\mathbb{R}^d} \bm{u}(\bm{y}) \, d\bm{y} + \mathcal{O}\!\left(\vert{}\bm{x}\vert{}^{-d-2s-1}\right) \quad \text{as } \vert{}\bm{x}\vert{} \to \infty.$$
Since the tail decays only as $|\bm{x}|^{-d-2s}$, $(-\Delta)^s \bm{u} \in L^1(\mathbb{R}^d) \cap L^\infty(\mathbb{R}^d) \subset \mathcal{S}'(\mathbb{R}^d)$, the space of  tempered distributions. This algebraic decay also implies that $(-\Delta)^s \bm{u}$ cannot be in $ \mathcal{S}(\mathbb{R}^d)$. 
In sharp contrast, for the state-based peridynamic operator $\mathbb{L}^s_\delta$, the kernel $\mathbb{K}^s_\delta(\bm{z})$ is strictly compactly supported in $\overline{B_{2\delta}(\bm{0})}$. As a consequence, if $\bm{u} \in C_c^\infty(\mathbb{R}^d; \mathbb{R}^d)$, then $\mathbb{L}^s_\delta \bm{u} \in C_c^\infty(\mathbb{R}^d; \mathbb{R}^d)$ as well, with compact support satisfying $\operatorname{supp}(\mathbb{L}^s_\delta \bm{u}) \subset \operatorname{supp}(\bm{u}) + \overline{B_{2\delta}(\bm{0})}$.
 Moreover, as established in Corollary~\ref{cor:operator-schwartz}, for $\bm{u} \in \mathcal{S}(\mathbb{R}^d; \mathbb{R}^d)$, 
 $\mathbb{L}^s_\delta \bm{u}$ retains rapid polynomial decay for all derivatives and belongs to $\mathcal{S}(\mathbb{R}^d; \mathbb{R}^d)$. 
\end{remark}

\subsection{The Fourier Multiplier Matrix}
\label{subsec:fourier-multiplier}
Applying the Fourier transform to the state-based peridynamic operator $\mathbb{L}^s_\delta$, 
which is of convolution type, we obtain the matrix-valued Fourier multiplier $\mathbb{M}^s_\delta(\bm{\xi})$ (the spatial Fourier symbol of $\mathbb{L}^s_\delta$) defined by
\begin{equation}\label{eq:fourier-multiplier-rel}
\widehat{\mathbb{L}^s_\delta \bm{u}}(\bm{\xi}) = - \mathbb{M}^s_\delta(\bm{\xi}) \widehat{\bm{u}}(\bm{\xi}), \quad \text{where} \quad \mathbb{M}^s_\delta(\bm{\xi}) = \int_{\mathbb{R}^d} \mathbb{K}^s_{\delta}(\bm{y}) \big( 1 - \cos(\bm{\xi} \cdot \bm{y}) \big) \, d\bm{y},
\end{equation}
where, since $\mathbb{K}^s_\delta$ is even,  $\mathbb{K}^s_\delta(-\bm{y}) = \mathbb{K}^s_\delta(\bm{y})$, the odd imaginary part $\sin(\bm{\xi} \cdot \bm{y})$ integrates to zero.  

Since $\mathbb{K}^s_{\delta}$ is isotropic and symmetric for each $\bm{y}\in \mathbb{R}^d$,   
the Fourier multiplier $\mathbb{M}^s_\delta(\bm{\xi})$ inherits the same properties in frequency space. That is $\mathbb{M}^{s}_\delta(\bm{\xi}) = \mathbb{M}^{s}_\delta(\bm{\xi})^\top$ and 
\begin{equation}\label{eq:multiplier-isotropy}
\mathbb{M}^s_\delta(\mathbb{Q}\bm{\xi}) = \mathbb{Q} \mathbb{M}^s_\delta(\bm{\xi}) \mathbb{Q}^\top \qquad \text{for all } \mathbb{Q} \in \operatorname{O}(d) \text{ and all } \bm{\xi} \in \mathbb{R}^d.
\end{equation}
To demonstrate the latter, making the change of  variables $\bm{y} = \mathbb{Q}^\top\bm{z}$ in definition~\eqref{eq:fourier-multiplier-rel} yields
\begin{align}
\mathbb{M}^s_\delta(\mathbb{Q}\bm{\xi}) &= \int_{\mathbb{R}^d} \mathbb{K}^s_\delta(\mathbb{Q}\bm{z}) \big( 1 - \cos(\mathbb{Q}\bm{\xi} \cdot \bm{z}) \big) \, d\bm{z} \nonumber\\
&= \mathbb{Q} \left( \int_{\mathbb{R}^d} \mathbb{K}^s_\delta(\bm{z}) \big( 1 - \cos(\bm{\xi} \cdot \bm{z}) \big) \, d\bm{z} \right) \mathbb{Q}^\top = \mathbb{Q} \mathbb{M}^s_\delta(\bm{\xi}) \mathbb{Q}^\top.
\end{align}
Consequently, for any $\bm{\xi}\neq \bm{0}$, $\mathbb{M}^s_\delta(\bm{\xi})$ admits the orthogonal spectral representation~\cite{gurtin1973linear, silhavy2017higher}:
\begin{equation}\label{eq:acoustic-spectral-rep}
\mathbb{M}^s_\delta(\bm{\xi}) = \mathcal{M}^s_{\parallel,\delta}(|\bm{\xi}|)\, \mathbb{P}_\parallel(\hat{\bm{\xi}}) + \mathcal{M}^s_{\perp,\delta}(|\bm{\xi}|)\, \mathbb{P}_\perp(\hat{\bm{\xi}}), \qquad \bm{\xi} \in \mathbb{R}^d \setminus \{\bm{0}\},
\end{equation}
where the scalar radial functions $\mathcal{M}^s_{\parallel,\delta}(|\bm{\xi}|)$ and $\mathcal{M}^s_{\perp,\delta}(|\bm{\xi}|)$ represent the eigenvalues of $\mathbb{M}^s_\delta(\bm{\xi})$ corresponding to the eigenvector $\bm{\xi}$ and any vector in the $(d-1)$-dimensional subspace $\bm{\xi}^\perp$.   The eigenvalues can be obtained by taking the inner product of $\mathbb{M}^s_\delta(\bm{\xi})$ with $\hat{\bm{\xi}}$ and taking the trace:
\begin{equation}\label{eq:eigenvalues-proj}
\mathcal{M}^s_{\parallel,\delta}(|\bm{\xi}|) = \hat{\bm{\xi}} \cdot \left( \mathbb{M}^s_{\delta}(\bm{\xi}) \hat{\bm{\xi}} \right), \qquad \mathcal{M}^s_{\perp,\delta}(|\bm{\xi}|) = \frac{1}{d-1} \Big( \operatorname{Tr}\big(\mathbb{M}^s_\delta(\bm{\xi})\big) - \mathcal{M}^s_{\parallel,\delta}(|\bm{\xi}|) \Big).
\end{equation}
Substituting the canonical kernel decomposition~\eqref{eq:total-kernel-decomposed}, $\mathbb{K}^s_\delta(\bm{y}) = \psi^s_\delta(|\bm{y}|)(\mathbb{I} - \hat{\bm{y}}\otimes\hat{\bm{y}}) + \phi^s_\delta(|\bm{y}|)(\hat{\bm{y}}\otimes\hat{\bm{y}})$, into~\eqref{eq:fourier-multiplier-rel} and~\eqref{eq:eigenvalues-proj}, the eigenvalues are expressed directly in terms of the radial coefficients $\psi^s_\delta$ and $\phi^s_\delta$ as
\begin{align}\label{eq:M-parallel-psi-phi}
\mathcal{M}^s_{\parallel,\delta}(|\bm{\xi}|)
&= \int_{B_{2\delta}(\bm{0})} \Big[ \psi^s_\delta(|\bm{y}|) + \big(\phi^s_\delta(|\bm{y}|) - \psi^s_\delta(|\bm{y}|)\big) (\hat{\bm{y}}\cdot\hat{\bm{\xi}})^2 \Big] \big(1 - \cos(\bm{\xi}\cdot\bm{y})\big) \, d\bm{y},
\end{align}
and
\begin{align}\label{eq:M-perp-psi-phi} 
\mathcal{M}^s_{\perp,\delta}(|\bm{\xi}|)&= \int_{B_{2\delta}(\bm{0})} \left[ \psi^s_\delta(|\bm{y}|) + \frac{1 - (\hat{\bm{y}}\cdot\hat{\bm{\xi}})^2}{d-1} \big(\phi^s_\delta(|\bm{y}|) - \psi^s_\delta(|\bm{y}|)\big) \right] \big(1 - \cos(\bm{\xi}\cdot\bm{y})\big) \, d\bm{y}.
\end{align}
From the scaling of $\psi^s_\delta$ and $\phi^s_\delta$ and a simple change of variables, we see that for $m\in \{\perp, \parallel\}$, 
\begin{equation}\label{scaling-eigenvalues}
\mathcal{M}^s_{m,\delta}(|\bm{\xi}|) = \delta^{-2} \mathcal{M}^s_{m,1}(\delta |\bm{\xi}|).
\end{equation}
Substituting the definitions of $\psi^s_\delta$ and $\phi^s_\delta$ from~\eqref{eq:psi-def} and \eqref{eq:phi-def} and rescaling to the dimensionless coordinate $\bm{z} = \bm{y}/\delta$ (with $\zeta := \delta |\bm{\xi}|$) yields the explicit eigenvalue representations:
 \begin{align}\label{eq:M-parallel-explicit}
\mathcal{M}^s_{\parallel,\delta}(|\bm{\xi}|) &= \frac{2k_0 C_{d,s}}{\delta^2} \int_{B_1(\bm{0})} |\bm{z}|^{-d-2s} (\hat{\bm{z}} \cdot \hat{\bm{\xi}})^2 \big( 1 - \cos(\zeta \hat{\bm{\xi}} \cdot \bm{z}) \big) \, d\bm{z} \nonumber \\
&\quad - \frac{\lambda_0 C_{d,s}^2}{\delta^2} \int_{B_2(\bm{0})} |\bm{z}|^{2-d-4s} \Big( \mathcal{I}_A(|\bm{z}|) + \mathcal{I}_B(|\bm{z}|) (\hat{\bm{z}} \cdot \hat{\bm{\xi}})^2 \Big) \big( 1 - \cos(\zeta \hat{\bm{\xi}} \cdot \bm{z}) \big) \, d\bm{z},
\end{align}
and
{\small \begin{align}\label{eq:M-perp-explicit}
\mathcal{M}^s_{\perp,\delta}(|\bm{\xi}|) &= \frac{2k_0 C_{d,s}}{(d-1)\delta^2} \int_{B_1(\bm{0})} |\bm{z}|^{-d-2s} \big[1 - (\hat{\bm{z}} \cdot \hat{\bm{\xi}})^2 \big] \big( 1 - \cos(\zeta \hat{\bm{\xi}} \cdot \bm{z}) \big) \, d\bm{z} \nonumber \\
&-\frac{\lambda_0 C_{d,s}^2}{\delta^2} \int_{B_2(\bm{0})} |\bm{z}|^{2-d-4s} \Big( \mathcal{I}_A(|\bm{z}|) + \frac{1 - (\hat{\bm{z}} \cdot \hat{\bm{\xi}})^2}{d-1} \mathcal{I}_B(|\bm{z}|) \Big) \big( 1 - \cos(\zeta \hat{\bm{\xi}} \cdot \bm{z}) \big) \, d\bm{z}.
\end{align}}
For $m \in \{\parallel, \perp\}$, we introduce the notations \begin{equation}\label{eq:forAandB}
\mathcal{B}_m(\zeta) := \int_{B_1(\bm{0})} b_m(\bm{z}) \big(1 - \cos(\zeta z_1)\big) \, d\bm{z}, \quad \mathcal{A}_m(\zeta) := \int_{B_2(\bm{0})} a_m(\bm{z}) \big(1 - \cos(\zeta z_1)\big) \, d\bm{z},
\end{equation}
with kernel weights
$
b_\parallel(\bm{z}) := |\bm{z}|^{-d-2s}\hat{z}_1^2$, $b_\perp(\bm{z}) := \frac{1-\hat{z}_1^2}{d-1}|\bm{z}|^{-d-2s},
$ and 
\begin{align*}
a_\parallel(\bm{z}) &:= \frac{1}{2}|\bm{z}|^{2-d-4s}\big(\mathcal{I}_A(|\bm{z}|) + \mathcal{I}_B(|\bm{z}|)\hat{z}_1^2\big),\\
  a_\perp(\bm{z}) &:= \frac{1}{2}|\bm{z}|^{2-d-4s}\Big(\mathcal{I}_A(|\bm{z}|) + \frac{1-\hat{z}_1^2}{d-1}\mathcal{I}_B(|\bm{z}|)\Big). 
\end{align*}
Then a routine computation using the property of the shape functions shows that (see Lemma \ref{lem:A-perp-zero})  for all $\zeta\geq 0$, 
\[
 \mathcal{A}_\perp(\zeta) = 0 \quad \text{and} \quad \mathcal{A}_\parallel(\zeta) = -\frac{1}{2} \left( \int_{B_1(\bm{0})} |\bm{w}|^{-d-2s} w_1 \sin(\zeta w_1) \, d\bm{w} \right)^2 \le 0. 
\]
We will use the above to simplify ~\eqref{eq:M-parallel-explicit} and \eqref{eq:M-perp-explicit}. By rotational change of variables, we may fix $\hat{\bm{\xi}} = \bm{e}_1$, so that $\hat{\bm{\xi}}\cdot\bm{z} = z_1$ and $\hat{\bm{z}}\cdot\hat{\bm{\xi}} = \hat{z}_1$. The eigenvalues in ~\eqref{eq:M-parallel-explicit} and \eqref{eq:M-perp-explicit} can now be written as 
\begin{equation}\label{eq:simp-eigenvalues}
        \mathcal{M}^s_{\perp,\delta}(|\bm{\xi}|) = \frac{2k_0 C_{d,s}}{\delta^2}\mathcal{B}_\perp(\zeta), \quad 
        \mathcal{M}^s_{\parallel,\delta}(|\bm{\xi}|) = \frac{2C_{d,s}}{\delta^2}\mathcal{B}_\parallel(\zeta)\Big(k_0 + \lambda_0 C_{d,s}|\mathcal{R}_\parallel(\zeta)|\Big).
  \end{equation}
where $\mathcal{R}_\parallel(\zeta) := \frac{\mathcal{A}_\parallel(\zeta)}{\mathcal{B}_\parallel(\zeta)}$. 

We note that by Proposition~\ref{prop:kernel-bound}, both weights have finite second moments: $|\bm{z}|^2 b_m \in L^1(B_1(\bm{0}))$ and $|\bm{z}|^2 a_m \in L^1(B_2(\bm{0}))$.

\begin{proposition}
\label{positivedef}\label{prop:positive-definiteness}
Let $d \ge 2$, $s \in (0, 1)$, $\delta > 0$, and $k_0, \lambda_0 \in \mathbb{R}$. There exists a constant $\gamma_{\text{crit}}(d, s) > 0$, defined by
\begin{equation}\label{eq:gamma-crit-single-def}
\gamma_{\text{crit}}(d, s) := C_{d,s} \sup_{\zeta > 0} \big|\mathcal{R}_\parallel(\zeta)\big|,
\end{equation}
such that if
\begin{equation}\label{eq:stability-condition}
k_0 > 0 \quad \text{and} \quad k_0 + \lambda_0 \gamma_{\text{crit}}(d, s) > 0,
\end{equation}
then, for every $\bm{\xi} \in \mathbb{R}^d \setminus \{\bm{0}\}$, the Fourier multiplier matrix $\mathbb{M}^s_\delta(\bm{\xi})$ is strictly positive definite. In particular, both eigenvalues satisfy
\begin{equation}\label{eq:eigenvalues-positive}
\mathcal{M}^s_{\parallel,\delta}(|\bm{\xi}|) > 0 \quad \text{and} \quad \mathcal{M}^s_{\perp,\delta}(|\bm{\xi}|) > 0 \qquad \text{for all } \bm{\xi} \neq \bm{0},
\end{equation}
and the quadratic form satisfies
\begin{equation}\label{eq:quadratic-form-pos}
\bm{w} \cdot \left( \mathbb{M}^s_\delta(\bm{\xi}) \bm{w} \right) \ge \min\big(\mathcal{M}^s_{\parallel,\delta}(|\bm{\xi}|), \, \mathcal{M}^s_{\perp,\delta}(|\bm{\xi}|)\big) |\bm{w}|^2 > 0 \qquad \text{for all } \bm{w} \in \mathbb{R}^d \setminus \{\bm{0}\}.
\end{equation}
\end{proposition}

\begin{proof}
By the orthogonal spectral decomposition~\eqref{eq:acoustic-spectral-rep}, for every $\bm{\xi} \in \mathbb{R}^d \setminus \{\bm{0}\}$ and $\bm{w} \in \mathbb{R}^d \setminus \{\bm{0}\}$,
\begin{align*}
\bm{w} \cdot \big(\mathbb{M}^s_\delta(\bm{\xi})\bm{w}\big) &= \mathcal{M}^s_{\parallel,\delta}(|\bm{\xi}|)|\mathbb{P}_\parallel(\hat{\bm{\xi}})\bm{w}|^2 + \mathcal{M}^s_{\perp,\delta}(|\bm{\xi}|)|\mathbb{P}_\perp(\hat{\bm{\xi}})\bm{w}|^2\\
&\ge \min\big(\mathcal{M}^s_{\parallel,\delta}(|\bm{\xi}|), \mathcal{M}^s_{\perp,\delta}(|\bm{\xi}|)\big)|\bm{w}|^2,
\end{align*}
so~\eqref{eq:quadratic-form-pos} follows immediately once we prove~\eqref{eq:eigenvalues-positive}.

Recall from~\eqref{eq:simp-eigenvalues} (with $\zeta = \delta |\bm{\xi}| > 0$) that
\[
\mathcal{M}^s_{\perp,\delta}(|\bm{\xi}|) = \frac{2k_0 C_{d,s}}{\delta^2}\mathcal{B}_\perp(\zeta), \qquad
\mathcal{M}^s_{\parallel,\delta}(|\bm{\xi}|) = \frac{2C_{d,s}}{\delta^2}\mathcal{B}_\parallel(\zeta)\Big(k_0 + \lambda_0 C_{d,s}|\mathcal{R}_\parallel(\zeta)|\Big),
\]
where $|\mathcal{R}_\parallel(\zeta)| = -\mathcal{R}_\parallel(\zeta) = \frac{|\mathcal{A}_\parallel(\zeta)|}{\mathcal{B}_\parallel(\zeta)} = \frac{\big(\mathcal{Q}_s(\zeta)\big)^2}{2\,\mathcal{B}_\parallel(\zeta)}$ and
\[
\mathcal{Q}_s(\zeta) := \int_{B_1(\bm{0})} \frac{ w_1 \sin(\zeta w_1)}{|\bm{w}|^{d+2s}} \, d\bm{w}.
\]
Since $b_m(\bm{z}) > 0$ and $1 - \cos(\zeta z_1) > 0$ a.e.\ on $B_1(\bm{0})$ for every $\zeta > 0$, we have $\mathcal{B}_m(\zeta) > 0$ on $(0, \infty)$ for $m \in \{\parallel, \perp\}$. Thus $k_0 > 0$ immediately yields $\mathcal{M}^s_{\perp,\delta}(|\bm{\xi}|) > 0$ for all $\bm{\xi} \neq \bm{0}$.

Next, we verify that $\gamma_{\text{crit}}(d, s)$ in~\eqref{eq:gamma-crit-single-def} is finite and strictly positive by showing that $|\mathcal{R}_\parallel|$ is continuous on $(0, \infty)$ with a strictly positive finite limit as $\zeta \to 0^+$ and that $\lim_{\zeta \to \infty} |\mathcal{R}_\parallel(\zeta)| = 0$. Using $0 \le 1 - \cos(\zeta z_1) \le \frac{1}{2}\zeta^2|\bm{z}|^2$, $|\sin(\zeta w_1)| \le \zeta |\bm{w}|$, and $|\bm{z}|^{2-d-2s} \in L^1(B_1(\bm{0}))$, the Dominated Convergence Theorem implies that $\mathcal{B}_\parallel$ and $\mathcal{Q}_s$ are continuous on $[0, \infty)$, so $|\mathcal{R}_\parallel|$ is continuous on $(0, \infty)$. Applying Dominated Convergence again as $\zeta \to 0^+$ gives
\begin{equation}\label{eq:R-parallel-zero-limit}
\lim_{\zeta \to 0^+} |\mathcal{R}_\parallel(\zeta)|
= \frac{\frac{1}{2}\Big(\lim_{\zeta \to 0^+} \zeta^{-1}\mathcal{Q}_s(\zeta)\Big)^2}{\lim_{\zeta \to 0^+} \zeta^{-2}\mathcal{B}_\parallel(\zeta)}
= \frac{\Big(\int_{B_1(\bm{0})} |\bm{w}|^{2-d-2s}\hat{w}_1^2\,d\bm{w}\Big)^2}{\int_{B_1(\bm{0})} |\bm{z}|^{2-d-2s}\hat{z}_1^4\,d\bm{z}} 
\end{equation}
which is a positive number. Indeed, using the spherical averages $\int_{\mathbb{S}^{d-1}} \hat{w}_1^2\,d\sigma = |B_1|$ and $\int_{\mathbb{S}^{d-1}} \hat{z}_1^4\,d\sigma = \frac{3|B_1|}{d+2}$ together with $\int_{B_1(\bm{0})} |\bm{w}|^{2-d-2s}\,d\bm{w} = \frac{d|B_1|}{2(1-s)} = \frac{1}{C_{d,s}}$ from~\eqref{eq:influence-fn}, the limit~\eqref{eq:R-parallel-zero-limit} evaluates explicitly to
\[
\lim_{\zeta \to 0^+} |\mathcal{R}_\parallel(\zeta)|
= \frac{\frac{1}{2}\big(d\,C_{d,s}\big)^{-2}}{\frac{3}{2d(d+2)C_{d,s}}}
= \frac{d+2}{3 d C_{d,s}}.
\]
To find the limit of $|\mathcal{R}_\parallel(\zeta)|$ as $\zeta\to \infty$, we first bound $\mathcal{B}_\parallel(\zeta)$ from below for large $\zeta$. In fact, rescaling $\bm{y} = \zeta\bm{z}$ in $\mathcal{B}_\parallel(\zeta)$ and using $B_1(\bm{0}) \subset B_\zeta(\bm{0})$ for $\zeta \ge 1$ we have 
\[
\mathcal{B}_\parallel(\zeta) = \zeta^{2s} \int_{B_\zeta(\bm{0})} b_\parallel(\bm{y})\big(1 - \cos y_1\big)\,d\bm{y} \ge \mathcal{B}_\parallel(1)\,\zeta^{2s} \qquad \text{for all } \zeta \ge 1.
\]
On the other hand,  choosing any $\alpha \in (\max(0, 2s-1), s) \subset (0, 1)$
and using 
\[|\sin(\zeta w_1)| \le \min\{1, \zeta|w_1|\} \le \zeta^\alpha |w_1|^\alpha, 
\]
we obtain for all $\zeta > 0$, 
\begin{equation}\label{eq:A-parallel-high-freq}
|\mathcal{Q}_s(\zeta)| \le \zeta^{\alpha} \int_{B_1(\bm{0})} |\bm{w}|^{1+\alpha-d-2s}\,d\bm{w}
= \frac{\omega_{d-1}}{1+\alpha-2s}\,\zeta^{\alpha}.
\end{equation}
Now for such $\alpha$, and all $\zeta \geq 1$, we then have  
\[
|\mathcal{R}_\parallel(\zeta)| \le
\frac{(\mathcal{Q}_s(\zeta))^{2}}{2\mathcal{B}_\parallel(1)\,\zeta^{2s}} 
\le \frac{\omega_{d-1}^2}{2\mathcal{B}_\parallel(1)(1 + \alpha -
2s)^2}\,\zeta^{2(\alpha-s)}
\longrightarrow 0 \qquad \text{as } \zeta \to \infty.
\]
It follows that $\gamma_{\text{crit}}(d, s) = C_{d,s} \sup_{\zeta > 0}
|\mathcal{R}_\parallel(\zeta)|$
is finite and strictly positive.  
Finally, assume~\eqref{eq:stability-condition} holds. If $\lambda_0 \ge 0$, then $k_0 + \lambda_0 C_{d,s}|\mathcal{R}_\parallel(\zeta)| \ge k_0 > 0$ for every $\zeta > 0$. If $\lambda_0 < 0$, then $C_{d,s}|\mathcal{R}_\parallel(\zeta)| \le \gamma_{\text{crit}}(d, s)$ implies $\lambda_0 C_{d,s}|\mathcal{R}_\parallel(\zeta)| \ge \lambda_0 \gamma_{\text{crit}}(d, s)$, and hence
\[
k_0 + \lambda_0 C_{d,s}|\mathcal{R}_\parallel(\zeta)| \ge k_0 + \lambda_0 \gamma_{\text{crit}}(d, s) > 0 \qquad \text{for all } \zeta > 0.
\]
In either case, $\mathcal{M}^s_{\parallel,\delta}(|\bm{\xi}|) > 0$ for all $\bm{\xi} \neq \bm{0}$, which proves~\eqref{eq:eigenvalues-positive} and completes the proof.
\end{proof}

\begin{remark}
\label{rem:gamma-crit-bounds}
The critical stability constant $\gamma_{\text{crit}}(d, s)$ defined in~\eqref{eq:gamma-crit-single-def} satisfies the explicit, $s$-independent two-sided bounds
\begin{equation}\label{eq:gamma-crit-bounds}
\frac{d+2}{3d} \le \gamma_{\text{crit}}(d, s) \le 1.
\end{equation}
The lower bound follows from the explicit limit value of \eqref{eq:R-parallel-zero-limit} since 
\[
\gamma_{\text{crit}}(d, s) \geq \lim_{\zeta\to0^+} C_{d,s} |\mathcal{R}_{\parallel}(\zeta)|  = \frac{d+2}{3d}. 
\]
For the upper bound in~\eqref{eq:gamma-crit-bounds}, writing $\sin(\zeta w_1) = 2\sin\big(\frac{\zeta w_1}{2}\big)\cos\big(\frac{\zeta w_1}{2}\big)$ and $1 - \cos(\zeta w_1) = 2\sin^2\big(\frac{\zeta w_1}{2}\big)$ and applying the Cauchy--Schwarz inequality on $B_1(\bm{0})$ gives, for every $\zeta > 0$,
\begin{align*}
\big(\mathcal{Q}_s(\zeta)\big)^2
&= \left( \int_{B_1(\bm{0})} \frac{\Big(\hat{w}_1 \sqrt{2}\sin\tfrac{\zeta w_1}{2} \Big)}{ |\bm{w}|^{\frac{d+2s}{2}} } \frac{\Big(\sqrt{2}\cos\tfrac{\zeta w_1}{2} \Big) }{|\bm{w}|^{\frac{d+2s}{2}-1} }d\bm{w} \right)^2 \\
&\le \left( \int_{B_1(\bm{0})} \frac{\hat{w}_1^2 \big(1 - \cos(\zeta w_1)\big)}{|\bm{w}|^{d+2s}}\,d\bm{w} \right) \left( 2 \int_{B_1(\bm{0})} \frac{\cos^2\!\Big(\frac{\zeta w_1}{2}\Big)}{|\bm{w}|^{d+2s-2} }\,d\bm{w} \right) \\
&\le 2\,\mathcal{B}_\parallel(\zeta) \int_{B_1(\bm{0})} |\bm{w}|^{2-d-2s}\,d\bm{w}
= \frac{2\,\mathcal{B}_\parallel(\zeta)}{C_{d,s}},
\end{align*}
which implies $C_{d,s}|\mathcal{R}_\parallel(\zeta)| = C_{d,s}\frac{(\mathcal{Q}_s(\zeta))^2}{2\,\mathcal{B}_\parallel(\zeta)} \le 1$ for all $\zeta > 0$, and hence $\gamma_{\text{crit}}(d, s) \le 1$.

Moreover, the one-sided stability condition~\eqref{eq:stability-condition} is sharp and captures the full physical range of positive dilatational moduli: for any $k_0 > 0$,~\eqref{eq:stability-condition} holds unconditionally for all $\lambda_0 \ge 0$, whereas when $\lambda_0 < 0$ it requires $\lambda_0 > -k_0/\gamma_{\text{crit}}(d, s)$. Conversely, if $k_0 \le 0$, then $\mathcal{M}^s_{\perp,\delta}(|\bm{\xi}|) \le 0$ for all $\bm{\xi} \neq \bm{0}$. On the other hand, if $k_0 > 0$ and $k_0 + \lambda_0\gamma_{\text{crit}}(d, s) < 0$, then necessarily $\lambda_0 < 0$, so
\[
-\frac{k_0}{\lambda_0} < \gamma_{\text{crit}}(d, s) = \sup_{\zeta > 0} C_{d,s}|\mathcal{R}_\parallel(\zeta)|.
\]
By definition of the supremum, there exists $\zeta_* > 0$ such that $C_{d,s}|\mathcal{R}_\parallel(\zeta_*)| > -k_0/\lambda_0$. Multiplying by $\lambda_0 < 0$ gives $k_0 + \lambda_0 C_{d,s}|\mathcal{R}_\parallel(\zeta_*)| < 0$, and since $\mathcal{B}_\parallel(\zeta_*) > 0$,~\eqref{eq:simp-eigenvalues} implies that $\mathcal{M}^s_{\parallel,\delta}(|\bm{\xi}|) < 0$ for every $\bm{\xi} \in \mathbb{R}^d$ on the sphere $|\bm{\xi}| = \zeta_*/\delta$.
\end{remark}

\subsection{Asymptotic Properties of the Fourier Multiplier Matrix}
\label{sec:properties-multiplier}
Next, we establish the the low- and high- frequency limits of the Fourier multiplier matrix.

\begin{lemma}
\label{limits} 
For $d\geq 2$, $s\in (0, 1)$,  and $\delta>0$ given,  suppose $k_0>0$ and $\lambda_0\in \mathbb{R}$  satisfy the stability condition~\eqref{eq:stability-condition}. 
There exist symmetric, isotropic, and strictly positive definite matrices $\mathbb{G}(\hat{\bm{\xi}})$, and $\mathbb{J}(\hat{\bm{\xi}})$,  independent of the horizon $\delta$, such that 
\begin{equation}
\label{eq:limit-zero}
\lim_{\substack{|\bm{\xi}| \to 0 \\ \frac{\bm{\xi}}{|\bm{\xi}|} = \hat{\bm{\xi}}}} \frac{\sqrt{ \mathbb{M}^s_\delta(\bm{\xi})}}{|\bm{\xi}|} = \mathbb{G}(\hat{\bm{\xi}}), \qquad\hat{\bm{\xi}} = \frac{\bm{\xi}}{|\bm{\xi}|}.
\end{equation}
and 
\begin{equation}
\label{eq:limit-infinity}
\lim_{\substack{|\bm{\xi}| \to \infty \\ \frac{\bm{\xi}}{|\bm{\xi}|} = \hat{\bm{\xi}}}} \frac{\sqrt{ \mathbb{M}^s_\delta(\bm{\xi})}}{|\bm{\xi}|^s} = \delta^{s-1} \mathbb{J}(\hat{\bm{\xi}}). 
\end{equation}
Moreover, there exists a constant $C>0$ such that for $m\in \{\parallel, \perp\}$  and all $\delta\in (0, 1)$ 
\begin{equation}\label{high-freq-bound-forEV}
    \sup_{|\bm{\xi}|>1}\frac{(1 + |\bm{\xi}|)^{2s}}{\mathcal{M}^s_{m,\delta}(|\bm{\xi}|)} \leq C \quad \text{and} \quad   \sup_{|\bm{\xi}|>1}\frac{\mathcal{M}^s_{m,\delta}(|\bm{\xi}|)}{|\bm{\xi}|^{2}}\leq C, 
\end{equation}
and 
\begin{equation}\label{eq:quadgrowth}
\left|\sqrt{\mathcal{M}^s_{m,\delta}(|\bm{\xi}|)}- |\bm{\xi}|c_{m}\right| \leq C\delta |\bm{\xi}|^2 \quad \text{$\bm{\xi}\in \mathbb{R}^d$}. 
\end{equation}
\end{lemma}

\begin{proof}
We first establish the low-frequency limit~\eqref{eq:limit-zero}. From the definition of the Fourier multiplier matrix~\eqref{eq:fourier-multiplier-rel},
\begin{equation*}
\frac{\mathbb{M}^s_\delta(\bm{\xi})}{|\bm{\xi}|^2} = \int_{B_{2\delta}(\bm{0})} \mathbb{K}^s_\delta(\bm{y}) \frac{1 - \cos(|\bm{\xi}| \hat{\bm{\xi}} \cdot \bm{y})}{|\bm{\xi}|^2} \, d\bm{y}. 
\end{equation*}
{\emergencystretch=3em For all $\bm{\xi} \neq \bm{0}$ and $\bm{y} \in B_{2\delta}(\bm{0})$
$\Big| \mathbb{K}^s_\delta(\bm{y}) \frac{1 - \cos(|\bm{\xi}| \hat{\bm{\xi}} \cdot \bm{y})}{|\bm{\xi}|^2} \Big|
\le \frac{1}{2} |\bm{y}|^2 |\mathbb{K}^s_\delta(\bm{y})|
$
which is in $L^1(B_{2\delta}(\bm{0}))$  for all $s \in (0, 1)$ by~\eqref{eq:kernel-second-moment}. Since $\lim_{|\bm{\xi}| \to 0} \frac{1 - \cos(|\bm{\xi}|\hat{\bm{\xi}}\cdot\bm{y})}{|\bm{\xi}|^2} = \frac{1}{2}(\hat{\bm{\xi}}\cdot\bm{y})^2$, applying the Dominated Convergence Theorem we obtain \par}
\begin{equation*}
\widetilde{\mathbb{G}}(\delta, \hat{\bm{\xi}}) := \lim_{\substack{|\bm{\xi}| \to 0 \\ \frac{\bm{\xi}}{|\bm{\xi}|} = \hat{\bm{\xi}}}} \frac{\mathbb{M}^s_\delta(\bm{\xi})}{|\bm{\xi}|^2} = \frac{1}{2} \int_{B_{2\delta}(\bm{0})} \mathbb{K}^s_\delta(\bm{y}) (\hat{\bm{\xi}}\cdot\bm{y})^2 \, d\bm{y}.
\end{equation*}
To verify that $\widetilde{\mathbb{G}}(\delta, \hat{\bm{\xi}})$ is independent of the horizon $\delta$, we substitute the canonical kernel decomposition~\eqref{eq:total-kernel-decomposed} of $\mathbb{K}^s_\delta$ to write 
\begin{align*}
\widetilde{\mathbb{G}}(\delta, \hat{\bm{\xi}}) &= \frac{1}{2} \int_{B_{2\delta}(\bm{0})} (\hat{\bm{\xi}}\cdot\bm{y})^2 \Big[ \phi^s_\delta(|\bm{y}|) \mathbb{P}_\parallel(\hat{\bm{y}}) + \psi^s_\delta(|\bm{y}|) \mathbb{P}_\perp(\hat{\bm{y}}) \Big] \, d\bm{y}, 
\end{align*}
where $\phi^s_\delta$ and $\psi^s_\delta$ are given in \eqref{eq:phi-def} and \eqref{eq:psi-def}, respectively. 
Applying the change of variables $\bm{z} = \bm{y}/\delta$ yields a $\delta$-independent matrix-valued function (for $\bm{\xi} \neq \bm{0}$), which we denote by
\begin{equation*}
\widetilde{\mathbb{G}}(\hat{\bm{\xi}}) = \frac{1}{2} \int_{B_2(\bm{0})} (\hat{\bm{\xi}}\cdot\bm{z})^2 \Big[ \phi_1^s(|\bm{z}|) \mathbb{P}_\parallel(\hat{\bm{z}}) + \psi_1^s(|\bm{z}|) \mathbb{P}_\perp(\hat{\bm{z}}) \Big] \, d\bm{z},
\end{equation*}
where $\phi_1^s(|\bm{z}|)$ and $\psi_1^s(|\bm{z}|)$ are given by~\eqref{eq:psi-def}--\eqref{eq:phi-def} with $\delta = 1$. Since $\widetilde{\mathbb{G}}(\hat{\bm{\xi}})$ is symmetric and isotropic, it admits the spectral decomposition
\[
\widetilde{\mathbb{G}}(\hat{\bm{\xi}}) = c_{\parallel}^2 \mathbb{P}_\parallel(\hat{\bm{\xi}}) + c_{\perp}^2 \mathbb{P}_\perp(\hat{\bm{\xi}}),
\]
with eigenvalues $c_{\parallel}^2$ and $c_{\perp}^2$. Under the stability condition~\eqref{eq:stability-condition}, this calculation also shows that the limits are independent of $\delta > 0$ and strictly positive:
\begin{equation}\label{lims-eigenvalues}
c_{m}^2 = \lim_{|\bm{\xi}| \to 0} \frac{\mathcal{M}^s_{m,\delta}(|\bm{\xi}|)}{|\bm{\xi}|^2} > 0,\quad m\in \{\parallel, \perp\}.
\end{equation}
Taking the unique symmetric positive definite square root gives $\mathbb{G}(\hat{\bm{\xi}}) = c_{\parallel} \mathbb{P}_\parallel(\hat{\bm{\xi}}) + c_{\perp} \mathbb{P}_\perp(\hat{\bm{\xi}})$, establishing~\eqref{eq:limit-zero}.

To establish the high-frequency limit~\eqref{eq:limit-infinity}, we decompose the Fourier multiplier into its bond-based and state-based parts, $\mathbb{M}^s_\delta(\bm{\xi}) = \mathbb{M}^s_{b,\delta}(\bm{\xi}) + \mathbb{M}^s_{a,\delta}(\bm{\xi})$. Making the change of variable $\bm{z} = |\bm{\xi}|\bm{y}$, the bond-based contribution $\mathbb{M}^s_{b,\delta}(\bm{\xi})$ satisfies
\[
\frac{\mathbb{M}^s_{b,\delta}(\bm{\xi})}{|\bm{\xi}|^{2s}} = 2k_0 C_{d,s} \delta^{2s-2} \int_{B_{\delta|\bm{\xi}|}(\bm{0})} \frac{1 - \cos(\hat{\bm{\xi}}\cdot\bm{z})}{|\bm{z}|^{d+2s}} (\hat{\bm{z}}\otimes\hat{\bm{z}}) \, d\bm{z}.
\]
As $|\bm{\xi}| \to \infty$, the integration domain expands to the entire space $\mathbb{R}^d$. Since 
\[
\frac{|1 - \cos(\hat{\bm{\xi}}\cdot\bm{z})|}{|\bm{z}|^{d+2s}} \leq \frac{1}{2} \chi_{B_{1}(\bm{0})}(\bm{z})|\bm{z}|^{2-d-2s} +2\chi_{\mathbb{R}^d\setminus B_1(\bm{0})}|\bm{z}|^{-d-2s}
\]is in $L^{1}(\mathbb{R}^d)$, 
by the Lebesgue Dominated Convergence Theorem, this term converges to
\[
\widetilde{\mathbb{J}}(\delta, \hat{\bm{\xi}}) := \lim_{|\bm{\xi}| \to \infty} \frac{\mathbb{M}^s_{b,\delta}(\bm{\xi})}{|\bm{\xi}|^{2s}} =  \delta^{2s-2} \mathbb{J}_1(\hat{\bm{\xi}}) 
\]
where 
\[\mathbb{J}_1(\hat{\bm{\xi}})=2k_0 C_{d,s} \int_{\mathbb{R}^d} \frac{1 - \cos(\hat{\bm{\xi}}\cdot\bm{z})}{|\bm{z}|^{d+2s}} (\hat{\bm{z}}\otimes\hat{\bm{z}}) \, d\bm{z}.\]
As before, the map $\bm{\xi} \mapsto \mathbb{J}_1(\hat{\bm{\xi}})$ takes values in the space of symmetric matrices. Moreover, a simple change of variable shows that the map is isotropic and thus, for any $\bm{\xi}\neq \bm{0}$, 
has the spectral decomposition, 
\[{\mathbb{J}}_1( \hat{\bm{\xi}}) = \kappa_\parallel(d, s) (\hat{\bm{\xi}}\otimes\hat{\bm{\xi}}) + \kappa_\perp(d, s) (\mathbb{I} - \hat{\bm{\xi}}\otimes\hat{\bm{\xi}}), \] where the eigenvalues given by
\begin{equation}
\begin{aligned}
\kappa_\parallel(d, s) &:= 2k_0 C_{d,s} \int_{\mathbb{R}^d} \frac{1 - \cos(\hat{\bm{\xi}}\cdot\bm{z})}{|\bm{z}|^{d+2s}} (\hat{\bm{z}}\cdot\hat{\bm{\xi}})^2 \, d\bm{z}, \\
\kappa_\perp(d, s) &:= 2k_0 C_{d,s}  \frac{1}{d-1} \int_{\mathbb{R}^d} \frac{1 - \cos(\hat{\bm{\xi}}\cdot\bm{z})}{|\bm{z}|^{d+2s}} [1 - (\hat{\bm{z}}\cdot\hat{\bm{\xi}})^2] \, d\bm{z} 
\end{aligned}
\end{equation} are strictly positive and are independent of the choice of unit direction $\hat{\bm{\xi}}$ by spherical symmetry.   

Meanwhile, by  
Lemma~ \ref{lem:A-perp-zero}, and \eqref{eq:forAandB}--\eqref{eq:simp-eigenvalues},  
$\mathbb{M}^s_{a,\delta}(\bm{\xi}) = -\frac{2\lambda_0 C_{d,s}^2}{\delta^2}
\mathcal{A}_\parallel(\delta|\bm{\xi}|)\mathbb{P}_\parallel(\hat{\bm{\xi}})$.
By \eqref{eq:A-parallel-high-freq} for $\alpha \in (\max(0, 2s-1), s)$  we have the estimate 
$|\mathcal{A}_\parallel(\zeta)| = \frac{1}{2}\big(\mathcal{Q}_s(\zeta)\big)^2
\le \frac{\omega_{d-1}^2}{2(1+\alpha-2s)^2}\zeta^{2\alpha}$, and therefore
\[
    \frac{|\mathbb{M}^s_{a,\delta}(\bm{\xi})|}{|\bm{\xi}|^{2s}}
    \le \frac{|\lambda_0| C_{d,s}^2 \omega_{d-1}^2}{(1+\alpha-2s)^2}\,\delta^{2(\alpha - 1)}|\bm{\xi}|^{2(\alpha-s)}
    \longrightarrow 0 \qquad \text{as } |\bm{\xi}| \to \infty.
\]    Combining both limits and taking the unique symmetric positive-definite square root $\mathbb{J}(\hat{\bm{\xi}}) := [\mathbb{J}_1(\hat{\bm{\xi}})]^{1/2} = \sqrt{\kappa_\parallel}\,\mathbb{P}_\parallel(\hat{\bm{\xi}}) + \sqrt{\kappa_\perp}\,\mathbb{P}_\perp(\hat{\bm{\xi}})$ establishes~\eqref{eq:limit-infinity}.

Finally, from the scaling relation \eqref{scaling-eigenvalues}, $\mathbb{M}^s_{\delta}(\bm{\xi}) = \delta^{-2} \mathbb{M}^s_{1}(\delta\bm{\xi})$, and the above limits, taking $\rho = \delta |\bm{\xi}|$
\begin{equation}\label{scaled-ev-near0andATinfinity}
\lim_{\rho\to 0^{+}} \frac{\mathcal{M}^s_{m, 1}(\rho)}{\rho^2} = c_m^{2}>0 \qquad \text{and}\quad \lim_{\rho\to \infty} \frac{\mathcal{M}^s_{m, 1}(\rho)}{\rho^{2s}} = \kappa_m>0. 
\end{equation}
By  the continuity and positivity of $\mathcal{M}^s_{m, 1}$ on $(0, \infty)$, there exist $\rho_0 > 0$ and $a_0 > 0$ such that $\mathcal{M}^s_{m, 1}(\rho) \ge a_0 \rho^2$ for all $\rho \in (0, \rho_0]$. Likewise, by the limit at $\rho \to +\infty$ and positivity of $\mathcal{M}^s_{m, 1}$ on $[\rho_0, \infty)$, there exists $a_1 > 0$ such that $\mathcal{M}^s_{m, 1}(\rho) \ge a_1 \rho^{2s}$ for all $\rho \ge \rho_0$.

Let $\delta \in (0, 1)$, and set $\rho = \delta|\bm{\xi}| > 0$. For $|\bm{\xi}| \ge 1$, we have $\frac{1 + |\bm{\xi}|}{|\bm{\xi}|} \le 2$. Thus, on the one hand, if $\rho \le \rho_0$,  then 
    using $\mathcal{M}^s_{m, 1}(\delta|\bm{\xi}|) \ge a_0 \delta^2 |\bm{\xi}|^2$ and $|\bm{\xi}|^{2(s-1)} \le 1$ (as $s < 1$ and $|\bm{\xi}| \ge 1$), we obtain
    \[
    \frac{(1 + |\bm{\xi}|)^{2s}}{\mathcal{M}^s_{m, \delta}(|\bm{\xi}|)} = \frac{(1 + |\bm{\xi}|)^{2s}}{\delta^{-2} \mathcal{M}^s_{m, 1}(\delta|\bm{\xi}|)}
    = \frac{\delta^2 (1 + |\bm{\xi}|)^{2s}}{\mathcal{M}^s_{m, 1}(\delta|\bm{\xi}|)}
    \le \frac{1}{a_0} \left(\frac{1 + |\bm{\xi}|}{|\bm{\xi}|}\right)^{2s} |\bm{\xi}|^{2(s-1)}
    \le \frac{2^{2s}}{a_0}.
    \]
    On the other hand, 
    using $\mathcal{M}^s_{m, 1}(\delta|\bm{\xi}|) \ge a_1 \delta^{2s} |\bm{\xi}|^{2s}$ and $\delta^{2(1-s)} < 1$ (as $\delta \in (0, 1)$ and $s < 1$), we obtain
    \[
    \frac{(1 + |\bm{\xi}|)^{2s}}{\mathcal{M}^s_{m, \delta}(|\bm{\xi}|)} =\frac{(1 + |\bm{\xi}|)^{2s}}{\delta^{-2} \mathcal{M}^s_{m, 1}(\delta|\bm{\xi}|)}
    = \frac{\delta^2 (1 + |\bm{\xi}|)^{2s}}{\mathcal{M}^s_{m, 1}(\delta|\bm{\xi}|)}
    \le \frac{\delta^{2(1-s)}}{a_1} \left(\frac{1 + |\bm{\xi}|}{|\bm{\xi}|}\right)^{2s}
    \le \frac{2^{2s}}{a_1}.
    \]
Taking $C := \max\big\{2^{2s}a_0^{-1},\, 2^{2s}a_1^{-1}\big\}$ yields the first part of ~\eqref{high-freq-bound-forEV}.  The second part of \eqref{high-freq-bound-forEV} follows from \eqref{scaled-ev-near0andATinfinity} since $
g(\rho) = \frac{\mathcal{M}^s_{m, 1}(\rho)}{\rho^2}
$ is continuous on $(0, \infty)$ and bounded at both endpoints of $(0, \infty)$ as 
\[
\lim_{\rho \to \infty} g(\rho) =\lim_{\rho \to \infty} \rho^{2s-2}\frac{\mathcal{M}^s_{m, 1}(\rho)}{\rho^{2s}} = 0.  
\]
The estimate \eqref{eq:quadgrowth} follows from the spectral decomposition and the Taylor expansion of the cosine function since 
\begin{align}
|\mathbb{M}^s_\delta(\bm{\xi}) - |\bm{\xi}|^2\widetilde{\mathbb{G}}(\hat{\bm{\xi}})|&=\left|\int_{B_{2\delta}(0)}\mathbb{K}^s_\delta(\bm{y})\left(1 - \cos(\bm{\xi}\cdot\bm{y})- \frac{1}{2}(\bm{\xi}\cdot\bm{y})^2\right) d\bm{y}\right|\nonumber\\
&\leq \frac{1}{24}|\bm{\xi}|^4\int_{B_{2\delta}(\bm{0})}|\mathbb{K}^s_\delta(\bm{y})||\bm{y}|^4 d\bm{y} \nonumber\\
&\leq C \delta^2 |\bm{\xi}|^4, \nonumber
\end{align}
  where we used $|\bm{y}|^4 \le 4\delta^2|\bm{y}|^2$ on $B_{2\delta}(\bm{0})$ to get 
  \[
  \int_{B_{2\delta}(\bm{0})} |\mathbb{K}^s_\delta(\bm{y})||\bm{y}|^4\,d\bm{y}  \leq  4\delta^2 \int_{B_2(\bm{0})} |\mathbb{K}^s_1(\bm{z})||\bm{z}|^2\,d\bm{z},  
  \] and the latter integral in turn is bounded by $C$ via $\bm{y} = \delta\bm{z}$ and \eqref{eq:kernel-second-moment}. 

Now working with the eigenvalues, dividing  $|\mathcal{M}^s_{m,\delta}(|\bm{\xi}|) - c_m^2|\bm{\xi}|^2| \le C\delta^2|\bm{\xi}|^4$ by $\sqrt{\mathcal{M}^s_{m,\delta}(|\bm{\xi}|)} + c_m|\bm{\xi}| \ge c_m|\bm{\xi}|$ gives, for $\delta |\bm{\xi}|\leq 1$, 
    \[
        \left|\sqrt{\mathcal{M}^s_{m,\delta}(|\bm{\xi}|)} - c_m|\bm{\xi}|\right| \le \frac{C}{c_m}\,\delta^2|\bm{\xi}|^3 \leq C \delta|\bm{\xi}|^2. 
    \]
For $\delta |\bm{\xi}|> 1$, and therefore $|\bm{\xi}| > 1/\delta >1$, for $\delta \in (0, 1)$,  we use the second part of \eqref{high-freq-bound-forEV} to estimate that 
$
\sqrt{\mathcal{M}^s_{m,\delta}(|\bm{\xi}|)} \leq C' |\bm{\xi}| 
$
and 
\[
 \left|\sqrt{\mathcal{M}^s_{m,\delta}(|\bm{\xi}|)} - c_m|\bm{\xi}|\right| \leq (C' + c_{m})|\bm{\xi}|\leq C \delta |\bm{\xi}|^2, \quad \text{ for $\delta |\bm{\xi}|> 1$.}
\]
Combining these regimes, we get \eqref{eq:quadgrowth}. 
\end{proof}
Thus, as a corollary of the above and the continuity of the eigenvalues of $\mathbb{M}^s_\delta(\bm{\xi})$ in the frequency space,  we obtain frequency-dependent bounds for the eigenvalues the multiplier matrix $\mathbb{M}^s_\delta(\bm{\xi})$. 
\begin{corollary}
\label{cor:eigenvalue-bounds}
Assume that the stability condition~\eqref{eq:stability-condition} holds. 
There exist positive constants $c_1, C_1 > 0$ and $c_2, C_2 > 0$ (depending on $d, s, \delta, k_0, \lambda_0$) such that 
in the sense of quadratic forms on $\mathbb{R}^d$,
\begin{align}\label{eq:matrix-bounds-piecewise}
c_1 |\bm{\xi}|^2 \mathbb{I} &\le \mathbb{M}^s_\delta(\bm{\xi}) \le C_1 |\bm{\xi}|^2 \mathbb{I}
\quad \text{for } |\bm{\xi}| \le 1, \quad \nonumber \text{and}\\
c_2 |\bm{\xi}|^{2s} \mathbb{I} &\le \mathbb{M}^s_\delta(\bm{\xi}) \le C_2 |\bm{\xi}|^{2s} \mathbb{I} \quad \text{for } |\bm{\xi}| > 1.
\end{align}
\end{corollary}

\begin{remark}
\label{rem:sobolev-boundedness}
As a consequence of Corollary~\ref{cor:eigenvalue-bounds}, for every $s \in (0, 1)$, $\mathbb{L}^s_\delta$ extends to a bounded linear operator from the fractional Sobolev space $H^{2s}(\mathbb{R}^d; \mathbb{R}^d)$ to $L^2(\mathbb{R}^d; \mathbb{R}^d)$, satisfying
\begin{equation}\label{eq:H2s-bound-operator}
\|\mathbb{L}^s_\delta \bm{u}\|_{L^2(\mathbb{R}^d)} \le C_\delta \|\bm{u}\|_{H^{2s}(\mathbb{R}^d)}
\end{equation}
for a positive constant $C_\delta = C(d, s, \delta, k_0, \lambda_0) > 0$. In particular, for every $\bm{u} \in H^{2s}(\mathbb{R}^d; \mathbb{R}^d)$, $\mathbb{L}^s_\delta \bm{u} \in L^2(\mathbb{R}^d; \mathbb{R}^d) \subset \mathcal{S}'(\mathbb{R}^d; \mathbb{R}^d)$ defines a regular tempered distribution. 
 Indeed, working in Fourier space and using the multiplier identity $\widehat{\mathbb{L}^s_\delta \bm{u}}(\bm{\xi}) = -\mathbb{M}^s_\delta(\bm{\xi}) \widehat{\bm{u}}(\bm{\xi})$ from~\eqref{eq:fourier-multiplier-rel}, by Corollary \ref{cor:eigenvalue-bounds},  
there exists a positive constant $C_\delta := \max(C_1, C_2) > 0$ such that
\[
|\mathbb{M}^s_\delta(\bm{\xi})| \le C_\delta (1 + |\bm{\xi}|^2)^s = C_\delta \langle \bm{\xi} \rangle^{2s} \qquad \text{for all } \bm{\xi} \in \mathbb{R}^d.
\]
Applying Plancherel's identity, for any $\bm{u} \in \mathcal{S}(\mathbb{R}^d; \mathbb{R}^d)$,
\begin{align*}
\|\mathbb{L}^s_\delta \bm{u}\|_{L^2(\mathbb{R}^d)}^2 &= \int_{\mathbb{R}^d} |\widehat{\mathbb{L}^s_\delta \bm{u}}(\bm{\xi})|^2 \, d\bm{\xi} = \int_{\mathbb{R}^d} |\mathbb{M}^s_\delta(\bm{\xi}) \widehat{\bm{u}}(\bm{\xi})|^2 \, d\bm{\xi} \\
&\le C_\delta^2 \int_{\mathbb{R}^d} \langle \bm{\xi} \rangle^{4s} |\widehat{\bm{u}}(\bm{\xi})|^2 \, d\bm{\xi} = C_\delta^2 \|\bm{u}\|_{H^{2s}(\mathbb{R}^d)}^2.
\end{align*}
By density of $\mathcal{S}(\mathbb{R}^d; \mathbb{R}^d)$ in $H^{2s}(\mathbb{R}^d; \mathbb{R}^d)$, the operator $\mathbb{L}^s_\delta$ extends uniquely to a bounded linear operator from $H^{2s}(\mathbb{R}^d; \mathbb{R}^d)$ to $L^2(\mathbb{R}^d; \mathbb{R}^d)$ satisfying~\eqref{eq:H2s-bound-operator}.

More generally, a similar argument shows that $\mathbb{L}^s_\delta$ extends to a bounded linear operator from $H^{-r+2s}(\mathbb{R}^d; \mathbb{R}^d)$ to $H^{-r}(\mathbb{R}^d; \mathbb{R}^d)$ for any $r\in \mathbb{R}$. 
\end{remark}

We close this subsection by establishing the pointwise limit of the Fourier multiplier matrix as the horizon $\delta \to 0$. Recall that for the classical Navier--Lam\'e elasticity operator $\mathbb{L} \bm{u} = \mu \Delta \bm{u} + (\lambda + \mu)\nabla(\operatorname{div}\bm{u})$, the corresponding classical Fourier multiplier matrix $\mathbb{C}(\bm{\xi})$ is given, for any $\bm{\xi} \neq \bm{0}$ with unit direction $\hat{\bm{\xi}} = \bm{\xi}/|\bm{\xi}|$, by
\begin{equation}\label{eq:classical-C-symbol}
\mathbb{C}(\bm{\xi}) = |\bm{\xi}|^2 \left[ \mu \mathbb{P}_\perp(\hat{\bm{\xi}}) + (2\mu + \lambda)  \mathbb{P}_\parallel(\hat{\bm{\xi}}) \right],
\end{equation}
where $\lambda$ and $\mu$ denote the classical Lam\'e parameters.
\begin{proposition}
\label{prop:vanishing-horizon-limit}
Let $d\geq 2$,  $s \in (0, 1)$, $k_0, \lambda_0\in \mathbb{R}$,  and let $\bm{\xi} \in \mathbb{R}^d \setminus \{\bm{0}\}$. The transverse and longitudinal eigenvalues $\mathcal{M}^s_{\perp, \delta}(|\bm{\xi}|)$ and $\mathcal{M}^s_{\parallel, \delta}(|\bm{\xi}|)$ of the nonlocal Fourier multiplier matrix $\mathbb{M}^s_{\delta}(\bm{\xi})$ converge pointwise as the horizon $\delta \to 0$ to the eigenvalues of the classical Navier--Lam\'{e} symbol $\mathbb{C}(\bm{\xi})$. Specifically,
\begin{equation}\label{eq:eigenvalues-delta-zero-limit}
\lim_{\delta \to 0} \mathcal{M}^s_{\perp, \delta}(|\bm{\xi}|) = \mu |\bm{\xi}|^2  \quad \text{and} \quad \lim_{\delta \to 0} \mathcal{M}^s_{\parallel, \delta}(|\bm{\xi}|) = (2\mu + \lambda) |\bm{\xi}|^2,
\end{equation}
with the parameter identifications\footnote{Since $C_{d, s} = \frac{2(1-s)}{d|B_1|}$, one can compute the exact closed-form Lam\'e parameters in \eqref{eq:lame-parameter-integrals} as \[
        \mu = \frac{k_0}{d(d+2)}, \qquad
        2\mu + \lambda = \frac{3k_0}{d(d+2)} + \frac{\lambda_0}{d^2}, \qquad
        \lambda = \frac{k_0}{d(d+2)} + \frac{\lambda_0}{d^2},
    \]
}
\begin{align}\label{eq:lame-parameter-integrals}
\mu &= \frac{1}{2d(d+2)} \int_{B_2(\bm{0})} \left( (d+1) \, \psi_1^s(|\bm{z}|)+ \phi_1^s(|\bm{z}|) \right) |\bm{z}|^2 \, d\bm{z}, \nonumber\\
2\mu + \lambda &= \frac{1}{2d(d+2)} \int_{B_2(\bm{0})} \left( (d-1) {\psi_1}^s(|\bm{z}|) + 3\phi_1^s(|\bm{z}|) \right) |\bm{z}|^2 \, d\bm{z},
\end{align}
where 
$\psi_1^s(|\bm{z}|)$ and 
$\phi_1^s(|\bm{z}|)$ are as defined in \eqref{eq:psi-def}-\eqref{eq:phi-def} for $\delta=1$.
Moreover, there exists a universal constant $C= C(d,s,k_0,\lambda_0) >0$, independent of $\delta$, such that for all $\bm{\xi}\in \mathbb{R}^d$, 
\begin{equation}\label{bd-perp-parallel}
|\mathcal{M}^s_{\perp, \delta}(|\bm{\xi}|) - \mu |\bm{\xi}|^2| \leq C \delta^2 |\bm{\xi}|^4\quad \text{and}\quad |\mathcal{M}^s_{\parallel, \delta}(|\bm{\xi}|) - (2\mu + \lambda) |\bm{\xi}|^2| \leq C \delta^2 |\bm{\xi}|^4. 
\end{equation}
\end{proposition}

\begin{proof}
Recall from \eqref{scaling-eigenvalues} that the eigenvalues satisfy \[\mathcal{M}^s_{m,\delta}(|\bm{\xi}|) = \delta^{-2} \mathcal{M}^s_{m, 1}(\delta |\bm{\xi}|),\quad m\in \{\parallel, \perp\}, 
\]
and, therefore, $\mathbb{M}^s_\delta(\bm{\xi}) = \delta^{-2} \mathbb{M}^s_1(\delta \bm{\xi})$. 
Consequently, for any fixed $\bm{\xi} \neq \bm{0}$, the limit as the horizon $\delta \to 0$ corresponds to taking the dimensionless frequency parameter $\zeta = \delta |\bm{\xi}| \to 0$, which is mathematically equivalent to the low-frequency limit $|\bm{\zeta}| \to 0$ of the unscaled multiplier $\mathbb{M}^s_1(\bm{\zeta})$.  
Thus, denoting $\bm{\zeta} = \delta \bm{\xi}$, we apply  Lemma~\ref{limits} to obtain,
\[
\lim_{\delta\to 0} \frac{\mathbb{M}^s_\delta(\bm{\xi})}{|\bm{\xi}|^2} =\lim_{\delta\to 0} \frac{\mathbb{M}^s_1(\delta\bm{\xi})}{|\delta \bm{\xi}|^2}=\lim_{|\bm{\zeta}| \to 0} \frac{\mathbb{M}^s_1(\bm{\zeta})}{|\bm{\zeta}|^2}= c_{\parallel}^2 \mathbb{P}_\parallel(\hat{\bm{\xi}}) + c_{\perp}^2 \mathbb{P}_\perp(\hat{\bm{\xi}})
\]
where $c_{m}^2 = \lim_{|\bm{\zeta}| \to 0} \frac{\mathcal{M}^s_{m,1}(|\bm{\zeta}|)}{|\bm{\zeta}|^2}$. 
Therefore, for any fixed $\bm{\xi} \neq \bm{0}$,
\begin{equation}\label{eq:def-cL-cT}
\lim_{\delta \to 0} \frac{\mathcal{M}^s_{m,\delta}(|\bm{\xi}|)}{|\bm{\xi}|^2} = \lim_{\zeta \to 0} \frac{\mathcal{M}^s_{m,1}(\zeta)}{\zeta^2} = c_{m}^2,\quad m\in \{\parallel, \perp\}. 
\end{equation}
Taking $
\mu = c_{\perp}^2$  and $2\mu + \lambda = c_{\parallel}^2,$ 
 as the eigenvalues of the classical Navier--Lam\'e symbol $\mathbb{C}(\bm{\xi})$ in~\eqref{eq:classical-C-symbol} establishes the convergence.  The formulas for $\mu$  and $2\mu + \lambda$ given in \eqref{eq:lame-parameter-integrals} are derived from that of $c^2_\parallel$ and $c^{2}_\perp$. Finally, we note that~\eqref{bd-perp-parallel} follows directly from $|\mathbb{M}^s_\delta(\bm{\xi}) - |\bm{\xi}|^2\widetilde{\mathbb{G}}(\hat{\bm{\xi}})| \le C\delta^2|\bm{\xi}|^4$ established in Lemma~\ref{limits}.  
\end{proof}

\subsection{Smoothness Properties of the Fourier Multiplier Matrix}
To analyze the solution operators of the state-based peridynamic wave equation in Fourier space, we examine the regularity and high-frequency behavior of $\mathbb{M}^s_\delta(\bm{\xi})$ and its derivatives as well as the matrix-valued cosine and sine symbols generated by $\mathbb{M}^s_\delta(\bm{\xi})$. We begin with the following. 
\begin{lemma}
\label{smoothness}
Let $d \ge 2$, $s \in (0, 1)$, and $\delta > 0$. The Fourier multiplier matrix $\bm{\xi} \mapsto \mathbb{M}^s_\delta(\bm{\xi})$ is smooth ($C^\infty$) on $\mathbb{R}^d$. For any multi-index $\bm{\kappa} = (\kappa_1, \dots, \kappa_d) \in \mathbb{N}_0^d$ with $|\bm{\kappa}| \ge 2$, its derivatives are uniformly bounded on the entire space:
\begin{equation}\label{eq:deriv-higher-bound}
\sup_{\bm{\xi} \in \mathbb{R}^d} \left| \frac{\partial^{\bm{\kappa}}}{\partial \bm{\xi}^{\bm{\kappa}}} \mathbb{M}^s_\delta(\bm{\xi}) \right| \le C_{\bm{\kappa}} < \infty,
\end{equation}
where $C_{\bm{\kappa}} > 0$ depends only on $d, s, \delta, k_0, \lambda_0$, and $\bm{\kappa}$. Moreover, the first-order derivatives satisfy the global estimate\footnote{An analogous derivative estimate for the Fourier symbol of a scalar peridynamic operator was stated in~\cite[Lemma~3.16]{coclite2026comparison}. While the proof is correct, the statement asserting uniform boundedness even for $|\bm{\kappa}| =1$ is incorrect.}
\begin{equation}\label{eq:deriv-first-bound}
\left| \nabla_{\bm{\xi}} \mathbb{M}^s_\delta(\bm{\xi}) \right| \le C_1 \min\big( |\bm{\xi}|, \, 1 + |\bm{\xi}|^{\max(0, 2s-1)} \big) \qquad \text{for every } \bm{\xi} \in \mathbb{R}^d.
\end{equation}
In particular, $\nabla_{\bm{\xi}} \mathbb{M}^s_\delta(\bm{0}) = \bm{0}$. Consequently, the gradient is uniformly bounded on all of $\mathbb{R}^d$ when $s \in (0, 1/2]$, whereas for $s \in (1/2, 1)$ it exhibits the sublinear growth $\mathcal{O}(|\bm{\xi}|^{2s-1})$ as $|\bm{\xi}| \to \infty$. \end{lemma}

\begin{proof}
Recall from~\eqref{eq:fourier-multiplier-rel} that $\mathbb{M}^s_\delta(\bm{\xi}) = \int_{\mathbb{R}^d} \mathbb{K}^s_\delta(\bm{y}) \big(1 - \cos(\bm{\xi}\cdot\bm{y})\big) \, d\bm{y}$, where $\operatorname{supp}(\mathbb{K}^s_\delta) \subset \overline{B_{2\delta}(\bm{0})}$ and the singularity profile of $\mathbb{K}^s_\delta$ is  established in Proposition~\ref{prop:kernel-bound}.

To establish smoothness on $\mathbb{R}^d$, it suffices to verify that differentiation inside the integral is justified to all orders. For every fixed $\bm{y} \in B_{2\delta}(\bm{0})$, the function $\bm{\xi} \mapsto 1 - \cos(\bm{\xi}\cdot\bm{y})$ is smooth on $\mathbb{R}^d$. Differentiating under the integral sign produces the integrand
\[
\mathbb{K}^s_\delta(\bm{y}) \frac{\partial^{\bm{\kappa}}}{\partial \bm{\xi}^{\bm{\kappa}}} \big(1 - \cos(\bm{\xi}\cdot\bm{y})\big) = \mathbb{K}^s_\delta(\bm{y}) \bm{y}^{\bm{\kappa}} \times \begin{cases}
(-1)^{\frac{|\bm{\kappa}|-1}{2}} \sin(\bm{\xi}\cdot\bm{y}), & |\bm{\kappa}| \text{ odd}, \\
(-1)^{\frac{|\bm{\kappa}|}{2}+1} \cos(\bm{\xi}\cdot\bm{y}), & |\bm{\kappa}| \text{ even}.
\end{cases}
\]
For a given $R>0$ and $\bm{\xi}\in B_R(\bm{0})$, using 
$|\sin(\bm{\xi}\cdot\bm{y})| \le |\bm{\xi}| |\bm{y}| \le R |\bm{y}|$ and $|\cos(\bm{\xi}\cdot\bm{y})| \le 1$, we obtain for all $|\bm{\kappa}| \ge 1$:
\[
\sup_{\bm{\xi} \in B_R(\bm{0})} \left| \mathbb{K}^s_\delta(\bm{y}) \frac{\partial^{\bm{\kappa}}}{\partial \bm{\xi}^{\bm{\kappa}}} \big(1 - \cos(\bm{\xi}\cdot\bm{y})\big) \right| \le (1 + R) (2\delta)^{\max(0, |\bm{\kappa}|-2)} |\bm{y}|^2 |\mathbb{K}^s_\delta(\bm{y})|
\]
which is in  $L^1(B_{2\delta}(\bm{0}))$ by the finiteness of the second moment in Proposition~\ref{prop:kernel-bound}. Differentiation under the integral sign is justified to all orders by applying Dominated Convergence Theorem, proving that $\bm{\xi} \mapsto \mathbb{M}^s_\delta(\bm{\xi})$ is $C^\infty$ on $\mathbb{R}^d$.

Next, we establish the uniform derivative bounds. For any multi-index $\bm{\kappa}$ with $|\bm{\kappa}| \ge 2$, whether $|\bm{\kappa}|$ is even or odd, we use the simple bound $|\sin(\bm{\xi}\cdot\bm{y})| \le 1$ and $|\cos(\bm{\xi}\cdot\bm{y})| \le 1$
and $|\bm{y}^{\bm{\kappa}}| \le (2\delta)^{|\bm{\kappa}|-2} |\bm{y}|^2$ to obtain 
\[
\left| \frac{\partial^{\bm{\kappa}}}{\partial \bm{\xi}^{\bm{\kappa}}} \mathbb{M}^s_\delta(\bm{\xi}) \right| \le \int_{B_{2\delta}(\bm{0})} |\mathbb{K}^s_\delta(\bm{y})| \, |\bm{y}^{\bm{\kappa}}| \, d\bm{y} \le (2\delta)^{|\bm{\kappa}|-2} \int_{B_{2\delta}(\bm{0})} |\bm{y}|^2 |\mathbb{K}^s_\delta(\bm{y})| \, d\bm{y} =: C_{\bm{\kappa}} < \infty,
\]
which is strictly finite by~\eqref{eq:kernel-second-moment} for all $s \in (0, 1)$. 

To estimate the first-order derivatives ($|\bm{\kappa}| = 1$), first note that the gradient is given by the third-order tensor $\nabla_{\bm{\xi}} \mathbb{M}^s_\delta(\bm{\xi}) = \int_{B_{2\delta}(\bm{0})} \mathbb{K}^s_\delta(\bm{y}) \otimes \bm{y} \sin(\bm{\xi}\cdot\bm{y}) \, d\bm{y}$.  Using $|\sin(\bm{\xi}\cdot\bm{y})| \le |\bm{\xi}|\,|\bm{y}|$ and~\eqref{eq:kernel-second-moment}, we obtain for all $\bm{\xi} \in \mathbb{R}^d$:
\[
\left| \nabla_{\bm{\xi}} \mathbb{M}^s_\delta(\bm{\xi}) \right| \le |\bm{\xi}| \int_{B_{2\delta}(\bm{0})} |\bm{y}|^2 |\mathbb{K}^s_\delta(\bm{y})| \, d\bm{y} =: C_0 |\bm{\xi}|,
\]
which shows that $\nabla_{\bm{\xi}} \mathbb{M}^s_\delta(\bm{0}) = \bm{0}$ and proves~\eqref{eq:deriv-first-bound} on $\{|\bm{\xi}| \le 1\}$.

In the high-frequency region where $|\bm{\xi}| > 1$, we split $\mathbb{K}^s_\delta = \mathbb{K}^s_{b,\delta} + \mathbb{K}^s_{a,\delta}$, so that $\nabla_{\bm{\xi}} \mathbb{M}^s_\delta(\bm{\xi}) = \nabla_{\bm{\xi}} \mathbb{M}^s_{b,\delta}(\bm{\xi}) + \nabla_{\bm{\xi}} \mathbb{M}^s_{a,\delta}(\bm{\xi})$.

For the direct bond-based term, recall from~\eqref{eq:influence-fn} and~\eqref{eq:bond-kernel-matrix} that $\mathbb{K}^s_{b,\delta}(\bm{y}) = 2k_0 \mathfrak{w}_{\delta}^{s}(|\bm{y}|)(\hat{\bm{y}}\otimes\hat{\bm{y}})\chi_{B_\delta}(\bm{y})$.  

If $s \in (0, 1/2)$, then  $|\mathbb{K}^s_{b,\delta}(\bm{y})|\,|\bm{y}| \in L^1(B_\delta(\bm{0}))$, giving the uniform bound on $\mathbb{R}^d$,  
\[|\nabla_{\bm{\xi}} \mathbb{M}^s_{b,\delta}(\bm{\xi})| \le \int_{B_\delta(\bm{0})} |\mathbb{K}^s_{b,\delta}(\bm{y})|\,|\bm{y}|\,d\bm{y}. \]

     If $s = 1/2$, rescaling $\bm{z} = |\bm{\xi}|\bm{y}$  and passing to spherical coordinates $\bm{z} = r\bm{\omega}$ ($r \in (0, \delta|\bm{\xi}|)$, $\bm{\omega} \in \mathbb{S}^{d-1}$) before taking absolute values yields
    \[
    \nabla_{\bm{\xi}} \mathbb{M}^{1/2}_{b,\delta}(\bm{\xi}) = 2k_0 C_{d,1/2}\delta^{-1} \int_{\mathbb{S}^{d-1}} (\bm{\omega}\otimes\bm{\omega}\otimes\bm{\omega}) \Big( \int_0^{\delta|\bm{\xi}|} \frac{\sin\big(r(\hat{\bm{\xi}}\cdot\bm{\omega})\big)}{r} \, dr \Big) d\sigma(\bm{\omega}).
    \]
   It then suffices to estimate $\Big|  \int_0^{\delta|\bm{\xi}|} \frac{\sin\big(r(\hat{\bm{\xi}}\cdot\bm{\omega})\big)}{r} \, dr \Big|$. To that end,  
make the change of variables $t = r|\hat{\bm{\xi}}\cdot\bm{\omega}|$ to obtain that 
\[
\Big|  \int_0^{\delta|\bm{\xi}|} \frac{\sin\big(r(\hat{\bm{\xi}}\cdot\bm{\omega})\big)}{r} \, dr \Big| = \Big|  \int_0^{R} \frac{\sin t }{t} \, dt \Big|\quad R = \delta |\bm{\xi}\cdot \bm{\omega}|. 
\]
Since $\big|\int_0^R \frac{\sin t}{t}\,dt\big| \le 1$ for $R \in [0, 1]$, and integrating by parts on $[1, R]$ for $R > 1$ gives
    \[
    \left|\int_0^R \frac{\sin t}{t}\,dt\right| \le \int_0^1 \frac{|\sin t|}{t}\,dt + \left|\cos 1 - \frac{\cos R}{R}\right| + \int_1^R \frac{|\cos t|}{t^2}\,dt \le 4. 
    \]
It follows that $|\nabla_{\bm{\xi}} \mathbb{M}^{1/2}_{b,\delta}(\bm{\xi})| \le 8k_0 C_{d,1/2}\omega_{d-1}\delta^{-1}$ uniformly for all $\bm{\xi} \in \mathbb{R}^d \setminus \{\bm{0}\}$. 
    
    If $s \in (1/2, 1)$, rescaling $\bm{z} = |\bm{\xi}|\bm{y}$ and using $|\sin(\hat{\bm{\xi}}\cdot\bm{z})| \le \min(1, |\bm{z}|)$ gives
    \begin{align*}
    \left| \nabla_{\bm{\xi}} \mathbb{M}^s_{b,\delta}(\bm{\xi}) \right|
    &\le 2k_0 C_{d,s}\delta^{2s-2} |\bm{\xi}|^{2s-1} \int_{\mathbb{R}^d} |\bm{z}|^{1-d-2s}\min(1, |\bm{z}|)\,d\bm{z} =: C|\bm{\xi}|^{2s-1}.
    \end{align*}
for some constant $C = C(d,s, \delta, k_0)$. 

For the indirect state-based term $\nabla_{\bm{\xi}} \mathbb{M}^s_{a,\delta}(\bm{\xi}) = \int_{B_{2\delta}(\bm{0})} \mathbb{K}^s_{a,\delta}(\bm{y}) \otimes \bm{y} \sin(\bm{\xi}\cdot\bm{y}) \, d\bm{y}$, we partition $B_{2\delta}(\bm{0}) = B_{\delta/2}(\bm{0}) \cup \big(B_{2\delta}(\bm{0}) \setminus B_{\delta/2}(\bm{0})\big)$. 

On the outer annulus $B_{2\delta}(\bm{0}) \setminus B_{\delta/2}(\bm{0})$, we have $|\bm{y}| \ge \delta/2$, so by~\eqref{eq:psi-def}--\eqref{eq:phi-def}, Lemma~\ref{lem:shape-function-properties}, and Remark~\ref{rem:sing-prof},
\[
|\mathbb{K}^s_{a,\delta}(\bm{y})|\,|\bm{y}| \le C_\delta \left(1 + \mathcal{S}_s\!\left(\frac{|\bm{y}|}{\delta}\right)\right), 
\]
where we take $\mathcal{S}_s \equiv 0$ for $s \in (0, 1/2)$, which lies in $L^1\big(B_{2\delta}(\bm{0}) \setminus B_{\delta/2}(\bm{0})\big)$ for all $s \in (0, 1)$, since the singularity of $\mathcal{S}_s(\eta)$ is of order $|1 - \eta|^{1-2s}$ (for $s\in (1/2, 1)$) and is of order $-\ln(|1 - \eta|)$ (for $s=1/2$) around $1$. Thus the outer integral is uniformly bounded on $\mathbb{R}^d$ for every $s \in (0, 1)$. 

On the inner ball $B_{\delta/2}(\bm{0})$, we have $|1 - |\bm{y}|/\delta| > 1/2$, so $\mathcal{S}_s(|\bm{y}|/\delta)$ is bounded and $|\mathbb{K}^s_{a,\delta}(\bm{y})| \le C_\delta |\bm{y}|^{2-d-4s}$.  For $s \in (0, 1/2]$, since $|\mathbb{K}^s_{a,\delta}(\bm{y})|\,|\bm{y}| \le C_\delta |\bm{y}|^{3-d-4s}$  which is in $ L^1(B_{\delta/2}(\bm{0}))$, yielding a uniform bound on $\mathbb{R}^d$. When $s \in (1/2, 1)$, since $2 - 2s > 0$, we have $|\bm{y}|^{2-d-4s} \le (\delta/2)^{2-2s}|\bm{y}|^{-d-2s}$ on $B_{\delta/2}(\bm{0})$, which reduces the integral over $B_{\delta/2}(\bm{0})$ to the same $\mathcal{O}(|\bm{\xi}|^{2s-1})$ bound obtained above for $\nabla_{\bm{\xi}} \mathbb{M}^s_{b,\delta}(\bm{\xi})$.

Combining the low- and high-frequency estimates establishes~\eqref{eq:deriv-first-bound} and completes the proof.
\end{proof}

Next, we establish the smoothness and high-frequency derivative estimates of the matrix-valued cosine and sine symbols generated by $\mathbb{M}^s_\delta(\bm{\xi})$. Because $\cos(z)$ is an even entire function, $\cos\big(t\sqrt{\mathbb{M}^s_\delta(\bm{\xi})}\big)$ depends only on non-negative integer powers of $\mathbb{M}^s_\delta(\bm{\xi})$, thereby avoiding branch-point singularities of the square root at the origin. Likewise, the operators $\sqrt{\mathbb{M}^s_\delta(\bm{\xi})}^{-1}\sin\big(t\sqrt{\mathbb{M}^s_\delta(\bm{\xi})}\big)$ and $\sqrt{\mathbb{M}^s_\delta(\bm{\xi})}\sin\big(t\sqrt{\mathbb{M}^s_\delta(\bm{\xi})}\big)$ are governed by entire power series in $\mathbb{M}^s_\delta(\bm{\xi})$, which removes the apparent degeneracy as $\bm{\xi} \to \bm{0}$.

\begin{lemma}
\label{boundedd}
Let $d \ge 2$, $s \in (0,1)$, $\delta > 0$, set $\sigma := \min(s, \, 1-s) > 0$, and fix $t \ge 0$. Assume that the stability condition~\eqref{eq:stability-condition} holds. Then the matrix-valued maps
\begin{align}
&\bm{\xi} \longmapsto \cos\!\left( t \sqrt{\mathbb{M}^s_\delta(\bm{\xi})} \right), \qquad
\bm{\xi} \longmapsto \sqrt{\mathbb{M}^s_\delta(\bm{\xi})}^{-1} \sin\!\left( t \sqrt{\mathbb{M}^s_\delta(\bm{\xi})} \right), \qquad \text{and} \nonumber\\
&\bm{\xi} \longmapsto \sqrt{\mathbb{M}^s_\delta(\bm{\xi})} \sin\!\left( t \sqrt{\mathbb{M}^s_\delta(\bm{\xi})} \right) \nonumber 
\end{align}
(with the second map defined at $\bm{\xi} = \bm{0}$ by continuity as $t\mathbb{I}$) all belong to $C^\infty(\mathbb{R}^d; \mathbb{R}^{d \times d})$. Moreover, they satisfy the pointwise bounds, for all $\bm{\xi} \in \mathbb{R}^d$,
\begin{align}\label{eq:prop-cos-bound}
\left| \cos\!\left( t \sqrt{\mathbb{M}^s_\delta(\bm{\xi})} \right) \right| &\le \sqrt{d},\\
\left| \sqrt{\mathbb{M}^s_\delta(\bm{\xi})}^{-1} \sin\!\left( t \sqrt{\mathbb{M}^s_\delta(\bm{\xi})} \right) \right| &\le C(1+t)(1+|\bm{\xi}|)^{-s}, \qquad\nonumber\\
\left| \sqrt{\mathbb{M}^s_\delta(\bm{\xi})} \sin\!\left( t \sqrt{\mathbb{M}^s_\delta(\bm{\xi})} \right) \right| &\le C(1+|\bm{\xi}|)^s,\nonumber
\end{align}
and, for every multi-index $\bm{\kappa} \in \mathbb{N}_0^d$ with $|\bm{\kappa}| \ge 1$ and all $\bm{\xi} \in \mathbb{R}^d$, the partial-derivative estimates
\begin{align}
\left| \frac{\partial^{\bm{\kappa}}}{\partial \bm{\xi}^{\bm{\kappa}}} \cos\!\left( t \sqrt{\mathbb{M}^s_\delta(\bm{\xi})} \right) \right|
&\le C_{\bm{\kappa}}(t) (1 + |\bm{\xi}|)^{-\sigma}, \label{eq:prop-cos-decay} \\
\left| \frac{\partial^{\bm{\kappa}}}{\partial \bm{\xi}^{\bm{\kappa}}} \left[ \sqrt{\mathbb{M}^s_\delta(\bm{\xi})}^{-1} \sin\!\left( t \sqrt{\mathbb{M}^s_\delta(\bm{\xi})} \right) \right] \right|
&\le C_{\bm{\kappa}}(t) (1 + |\bm{\xi}|)^{-s-\sigma}, \label{eq:prop-sinc-decay} \\
\left| \frac{\partial^{\bm{\kappa}}}{\partial \bm{\xi}^{\bm{\kappa}}} \left[ \sqrt{\mathbb{M}^s_\delta(\bm{\xi})} \sin\!\left( t \sqrt{\mathbb{M}^s_\delta(\bm{\xi})} \right) \right] \right|
&\le C_{\bm{\kappa}}(t) (1 + |\bm{\xi}|)^{s-\sigma}. \label{eq:prop-wsin-growth}
\end{align}
\end{lemma}

\begin{proof}
To treat all three matrix symbols in a unified way, consider the three scalar functions defined for $x \ge 0$ by
\[
\phi_0(x) := \cos(t\sqrt{x}), \qquad
\phi_{-1}(x) := \frac{\sin(t\sqrt{x})}{\sqrt{x}}, \qquad
\phi_{+1}(x) := \sqrt{x}\sin(t\sqrt{x}),
\]
with $\phi_{-1}(0) := t$. Each $\phi_\ell$ ($\ell \in \{0, -1, +1\}$) extends to an entire analytic function on $\mathbb{C}$ via the convergent power series
\begin{align}
&\phi_0(x) = \sum_{n=0}^\infty \frac{(-1)^n t^{2n}}{(2n)!} x^n, \qquad
\phi_{-1}(x) = \sum_{n=0}^\infty \frac{(-1)^n t^{2n+1}}{(2n+1)!} x^n, \qquad \nonumber\\
&\phi_{+1}(x) = \sum_{n=0}^\infty \frac{(-1)^n t^{2n+1}}{(2n+1)!} x^{n+1}. \nonumber 
\end{align}
Substituting the symmetric positive-semidefinite matrix $x = \mathbb{M}^s_\delta(\bm{\xi})$ produces matrix power series in non-negative integer powers $[\mathbb{M}^s_\delta(\bm{\xi})]^n$ with infinite radius of convergence. Because $\bm{\xi} \mapsto \mathbb{M}^s_\delta(\bm{\xi})$ belongs to $C^\infty(\mathbb{R}^d; \mathbb{R}^{d\times d})$ by Lemma~\ref{smoothness} and each series converges uniformly together with all term-by-term derivatives on compact subsets of $\mathbb{R}^d$, all three maps $\bm{\xi} \mapsto \phi_\ell(\mathbb{M}^s_\delta(\bm{\xi}))$ belong to $C^\infty(\mathbb{R}^d; \mathbb{R}^{d\times d})$.

{\emergencystretch=3em
For the zero-th order bounds, diagonalizing
$\mathbb{M}^s_\delta(\bm{\xi}) =\allowbreak
\mathbb{Q}(\bm{\xi})\operatorname{diag}(\allowbreak
\lambda_1(\bm{\xi}),\allowbreak \dots,\allowbreak \lambda_d(\bm{\xi}))\mathbb{Q}^\top(\bm{\xi})$
with $\lambda_j(\bm{\xi}) > 0$ for $\bm{\xi} \neq \bm{0}$ (by Proposition~\ref{prop:positive-definiteness})
gives $|\phi_\ell(\mathbb{M}^s_\delta(\bm{\xi}))|^2 = \sum_{j=1}^d |\phi_\ell(\lambda_j(\bm{\xi}))|^2$. Since $|\phi_0(x)| \le 1$,~\eqref{eq:prop-cos-bound} holds on $\mathbb{R}^d$ (and at $\bm{\xi} = \bm{0}$ by continuity). Likewise, using $|\phi_{-1}(x)| \le \min(t, x^{-1/2})$, $|\phi_{+1}(x)| \le x^{1/2}$, and the eigenvalue bounds $c_2|\bm{\xi}|^{2s} \le \lambda_j(\bm{\xi}) \le C_2|\bm{\xi}|^{2s}$ on $\{|\bm{\xi}| > 1\}$ together with $\lambda_j(\bm{\xi}) \le C_1|\bm{\xi}|^2$ on $\{|\bm{\xi}| \le 1\}$ from Corollary~\ref{cor:eigenvalue-bounds}, the bounds for $\phi_{-1}(\mathbb{M}^s_\delta(\bm{\xi}))$ and $\phi_{+1}(\mathbb{M}^s_\delta(\bm{\xi}))$ follow immediately.\par}

We now prove the derivative estimates~\eqref{eq:prop-cos-decay}--\eqref{eq:prop-wsin-growth} for any multi-index $\bm{\kappa} \in \mathbb{N}_0^d$ with $|\bm{\kappa}| \ge 1$ and $\ell \in \{0, -1, +1\}$. On the compact unit ball $\{|\bm{\xi}| \le 1\}$, smoothness of $\phi_\ell(\mathbb{M}^s_\delta(\bm{\xi}))$ implies $\sup_{|\bm{\xi}| \le 1} |\partial^{\bm{\kappa}}_{\bm{\xi}} \phi_\ell(\mathbb{M}^s_\delta(\bm{\xi}))| < \infty$, which is absorbed by $(1 + |\bm{\xi}|)^{\ell s - \sigma}$ since $2^{\ell s - \sigma} > 0$.

In the outer region $\{|\bm{\xi}| > 1\}$, because $\mathbb{M}^s_\delta(\bm{\xi})$ and its partial derivatives do not commute in general, we avoid applying a scalar chain rule directly to the matrix $\mathbb{M}^s_\delta(\bm{\xi})$ and instead use the spectral decomposition~\eqref{eq:acoustic-spectral-rep} away from the origin:
\begin{equation}\label{eq:spectral-phi-decomp}
\phi_\ell\big(\mathbb{M}^s_\delta(\bm{\xi})\big)
= \sum_{m \in \{\parallel, \perp\}} \phi_\ell\big(\mu_m(\bm{\xi})\big)\,\mathbb{P}_m(\hat{\bm{\xi}}), \qquad |\bm{\xi}| > 1,
\end{equation}
where we set $\mu_m(\bm{\xi}) := \mathcal{M}^s_{m,\delta}(|\bm{\xi}|)$ for $m \in \{\parallel, \perp\}$. Since $\mathbb{P}_\parallel(\hat{\bm{\xi}}) = |\bm{\xi}|^{-2}(\bm{\xi}\otimes\bm{\xi})$ and $\mathbb{P}_\perp(\hat{\bm{\xi}}) = \mathbb{I} - \mathbb{P}_\parallel(\hat{\bm{\xi}})$ are smooth and homogeneous of degree $0$ on $\mathbb{R}^d \setminus \{\bm{0}\}$, their derivatives satisfy \footnote{If $f \in C^\infty(\mathbb{R}^d \setminus \{\bm{0}\})$ is homogeneous of degree $0$, i.e., $f(\lambda \bm{x}) = f(\bm{x})$ for all $\lambda > 0$ and $\bm{x} \neq \bm{0}$, then differentiating with respect to $\bm{x}$ for fixed $\lambda>0$ gives
$
\lambda (\nabla f)(\lambda \bm{x}) = \nabla f(\bm{x}). 
$
Taking $\lambda = |\bm{x}|^{-1}$,  we have 
\[
\nabla f(\bm{x}) = |\bm{x}|^{-1} (\nabla f)(\hat{\bm{x}}).\]}
\begin{equation}\label{eq:projector-deriv-decay}
\left| \partial^{\bm{\gamma}}_{\bm{\xi}} \mathbb{P}_m(\hat{\bm{\xi}}) \right| \le C_{\bm{\gamma}} |\bm{\xi}|^{-|\bm{\gamma}|} \qquad \text{for all } |\bm{\xi}| > 0 \text{ and } \bm{\gamma} \in \mathbb{N}_0^d.
\end{equation}
Next, we bound the partial derivatives of the scalar eigenvalues $\mu_m(\bm{\xi})$ on $\{|\bm{\xi}| > 1\}$. From~\eqref{eq:eigenvalues-proj}, we have $\mu_\parallel(\bm{\xi}) = \mathbb{M}^s_\delta(\bm{\xi}) : \mathbb{P}_\parallel(\hat{\bm{\xi}})$ and $\mu_\perp(\bm{\xi}) = \frac{1}{d-1}\big(\operatorname{Tr}\mathbb{M}^s_\delta(\bm{\xi}) - \mu_\parallel(\bm{\xi})\big)$. In the expression above, the colon (:) denotes the Frobenius inner product of two matrices.  Differentiating $\mu_\parallel = \mathbb{M}^s_\delta : \mathbb{P}_\parallel$ via Leibniz's rule on $\{|\bm{\xi}| > 1\}$ and combining the high-frequency bounds of $\mathbb{M}^s_\delta(\bm{\xi})$ given in Corollary~\ref{cor:eigenvalue-bounds}, the bounds of the derivatives of $\mathbb{M}^s_\delta(\bm{\xi})$ given in  Lemma~\ref{smoothness}, and~\eqref{eq:projector-deriv-decay} yields, for both $m \in \{\parallel, \perp\}$ and all $|\bm{\xi}| > 1$:
\begin{equation}\label{eq:scalar-eigenvalue-derivs}
\left| \nabla_{\bm{\xi}} \mu_m(\bm{\xi}) \right| \le \widetilde{C}_1 |\bm{\xi}|^{\max(0, 2s-1)}, \qquad
\left| \partial^{\bm{\beta}}_{\bm{\xi}} \mu_m(\bm{\xi}) \right| \le \widetilde{C}_{\bm{\beta}} \quad (|\bm{\beta}| \ge 2). 
\end{equation}
Applying Leibniz's rule to each summand in~\eqref{eq:spectral-phi-decomp} gives
\[
\frac{\partial^{\bm{\kappa}}}{\partial \bm{\xi}^{\bm{\kappa}}} \Big[ \phi_\ell\big(\mu_m(\bm{\xi})\big)\,\mathbb{P}_m(\hat{\bm{\xi}}) \Big]
= \sum_{\bm{\alpha} \le \bm{\kappa}} \binom{\bm{\kappa}}{\bm{\alpha}} \frac{\partial^{\bm{\alpha}}}{\partial \bm{\xi}^{\bm{\alpha}}} \Big[ \phi_\ell\big(\mu_m(\bm{\xi})\big) \Big] \, \frac{\partial^{\bm{\kappa}-\bm{\alpha}}}{\partial \bm{\xi}^{\bm{\kappa}-\bm{\alpha}}} \mathbb{P}_m(\hat{\bm{\xi}}).
\]
We use \eqref{eq:projector-deriv-decay} to bound the $\bm{\alpha} = \bm{0}$ term by $C_{\bm{\kappa}}(t)|\bm{\xi}|^{\ell s - |\bm{\kappa}|} \le C_{\bm{\kappa}}(t)|\bm{\xi}|^{\ell s - \sigma}$.

When $|\bm{\alpha}| \ge 1$, we apply the scalar multivariate Fa\`a di Bruno formula to the composition $\bm{\xi} \mapsto \phi_\ell(\mu_m(\bm{\xi}))$, which expresses $\partial^{\bm{\alpha}}_{\bm{\xi}}[\phi_\ell(\mu_m(\bm{\xi}))]$ as a finite linear combination of scalar products of the form
\begin{equation}\label{eq:faa}
\phi_\ell^{(k)}\big(\mu_m(\bm{\xi})\big) \prod_{j=1}^k \frac{\partial^{\bm{\beta}_j}}{\partial \bm{\xi}^{\bm{\beta}_j}} \mu_m(\bm{\xi}),
\end{equation}
with $1 \le k \le |\bm{\alpha}|$ and $\sum_{j=1}^k \bm{\beta}_j = \bm{\alpha}$, $|\bm{\beta}_j| \ge 1$. A straightforward induction on $k \ge 1$ shows that for each $\ell \in \{0, -1, +1\}$ and all $x \ge c_2 > 0$,
\[
\left| \phi_\ell^{(k)}(x) \right| \le \widehat{C}_{k,\ell}(t) \, x^{\frac{\ell - k}{2}}.
\]
Since $\mu_m(\bm{\xi}) \ge c_2 |\bm{\xi}|^{2s} \ge c_2$ on $\{|\bm{\xi}| > 1\}$ by Corollary~\ref{cor:eigenvalue-bounds}, 
it follows that
\[
\left| \phi_\ell^{(k)}\big(\mu_m(\bm{\xi})\big) \right| \le C_{k,\ell}(t) \, |\bm{\xi}|^{(\ell - k)s} \qquad \text{for all } |\bm{\xi}| > 1.
\]
Letting $J \in \{0, \dots, k\}$ denote the number of indices $j$ with $|\bm{\beta}_j| = 1$,~\eqref{eq:scalar-eigenvalue-derivs} implies that the product of derivatives in~\eqref{eq:faa} grows at most as $|\bm{\xi}|^{J \max(0, 2s-1)}$, while $|\partial^{\bm{\kappa}-\bm{\alpha}}_{\bm{\xi}}\mathbb{P}_m(\hat{\bm{\xi}})| \le C$ on $\{|\bm{\xi}| > 1\}$. \\
\noindent Thus each term is bounded by $C(t)|\bm{\xi}|^{\ell s  - ks + J\max(0,2s-1)}$.   
When $s \in (0, 1/2]$, we have $\max(0, 2s-1) = 0$ and $k \ge 1$, so
$-ks + J\max(0, 2s-1) = -ks \le -s = -\sigma$. When $s \in (1/2, 1)$,
we have $\max(0, 2s-1) = 2s - 1$; using $k \ge J$ when $J \ge 1$ and
$k \ge 1$ when $J = 0$ gives
\[
-ks + J(2s-1) \le
\begin{cases}
-Js + J(2s-1) = -J(1-s) \le -(1-s), & \text{if } J \ge 1, \\
-ks \le -s, & \text{if } J = 0,
\end{cases}
\quad \le -\sigma.
\]
Hence every term on $\{|\bm{\xi}| > 1\}$ is bounded by $C_{\bm{\kappa}}(t)|\bm{\xi}|^{\ell s - \sigma} \le 2^{|\ell s - \sigma|} C_{\bm{\kappa}}(t)(1 + |\bm{\xi}|)^{\ell s - \sigma}$. Combining the inner and outer regions establishes~\eqref{eq:prop-cos-decay}--\eqref{eq:prop-wsin-growth}.
\end{proof}

\section{Global Existence and Uniqueness of Distributional Solutions to the State-Based Model}
\label{sec:global-existence}

In this section, we formulate the global well-posedness theory for the Cauchy problem governing the linearized isotropic state-based peridynamic system~\eqref{eq:sbpd-system} on $\mathbb{R}^d$ ($d \ge 2$):
\begin{equation}\label{eq:sbpd-cauchy-detail}
\begin{cases}
\rho\, \partial_{tt}\bm{u}_\delta(t, \bm{x}) - \mathbb{L}^s_\delta[\bm{u}_\delta(t, \cdot)](\bm{x}) = \bm{b}(t, \bm{x}), &\qquad (t, \bm{x}) \in (0, \infty) \times \mathbb{R}^d, \\
\bm{u}_\delta(0, \bm{x}) = \bm{u}_0(\bm{x}), &\qquad \bm{x} \in \mathbb{R}^d, \\
\partial_t \bm{u}_\delta(0, \bm{x}) = \bm{v}_0(\bm{x}), &\qquad \bm{x} \in \mathbb{R}^d,
\end{cases}
\end{equation}
subject to initial data $\bm{u}_0 \in H^r(\mathbb{R}^d; \mathbb{R}^d)$, $\bm{v}_0 \in H^{r-s}(\mathbb{R}^d; \mathbb{R}^d)$ for arbitrary Sobolev regularity index $r \in \mathbb{R}$, and external body force $\bm{b} \in L^1_{\text{loc}}([0, \infty); H^{r-s}(\mathbb{R}^d; \mathbb{R}^d))$.

\subsection{Matrix Solution Operators and Fourier Representation}
\label{subsec:sbpd-solution-operators}

Applying the spatial Fourier transform to the evolution system~\eqref{eq:sbpd-cauchy-detail} reduces the nonlocal problem in $\bm{x}$ to a family of second-order matrix ordinary differential equations in time parameterized by $\bm{\xi} \in \mathbb{R}^d$:
\begin{equation}\label{eq:fourier-ode-sbpd}
\rho\, \partial_{tt}\widehat{\bm{u}}_\delta(t, \bm{\xi}) + \mathbb{M}^s_\delta(\bm{\xi})\widehat{\bm{u}}_\delta(t, \bm{\xi}) = \widehat{\bm{b}}(t, \bm{\xi}), \qquad t > 0,
\end{equation}
subject to the initial conditions $\widehat{\bm{u}}_\delta(0, \bm{\xi}) = \widehat{\bm{u}}_0(\bm{\xi})$ and $\partial_t \widehat{\bm{u}}_\delta(0, \bm{\xi}) = \widehat{\bm{v}}_0(\bm{\xi})$.

By the spectral representation~\eqref{eq:acoustic-spectral-rep}, the Fourier multiplier matrix $\mathbb{M}^s_\delta(\bm{\xi})$ is diagonalizable in the projector basis $\{\mathbb{P}_\parallel(\hat{\bm{\xi}}), \mathbb{P}_\perp(\hat{\bm{\xi}})\}$. Projecting~\eqref{eq:fourier-ode-sbpd} onto the longitudinal and transverse subspaces yields two uncoupled scalar differential equations:
\begin{align}
\rho\, \partial_{tt}\widehat{\bm{u}}_{\parallel,\delta}(t, \bm{\xi}) + \mathcal{M}^s_{\parallel,\delta}(|\bm{\xi}|) \widehat{\bm{u}}_{\parallel,\delta}(t, \bm{\xi}) &= \widehat{\bm{b}}_\parallel(t, \bm{\xi}), \label{eq:sbpd-ode-long} \\
\rho\, \partial_{tt}\widehat{\bm{u}}_{\perp,\delta}(t, \bm{\xi}) + \mathcal{M}^s_{\perp,\delta}(|\bm{\xi}|) \widehat{\bm{u}}_{\perp,\delta}(t, \bm{\xi}) &= \widehat{\bm{b}}_\perp(t, \bm{\xi}). \label{eq:sbpd-ode-trans}
\end{align}
Note that \eqref{eq:sbpd-ode-long} is a scalar equation, whereas \eqref{eq:sbpd-ode-trans} forms a system of $d-1$ decoupled scalar equations.
Under the stability condition~\eqref{eq:stability-condition}, both eigenvalues are strictly positive for all $\bm{\xi} \neq \bm{0}$ by Proposition~\ref{prop:positive-definiteness}. Defining the state-based dispersion frequencies:
\begin{equation}\label{eq:sbpd-frequencies}
\omega^s_{m,\delta}(|\bm{\xi}|) := \sqrt{\frac{\mathcal{M}^s_{m,\delta}(|\bm{\xi}|)}{\rho}},\quad m\in \{\parallel, \perp\}, 
\end{equation}
the solutions to~\eqref{eq:sbpd-ode-long} and~\eqref{eq:sbpd-ode-trans} are obtained by variation of parameters (Duhamel's formula). Reassembling the spectral components, the exact solution vector field in Fourier space is given by
\begin{equation}\label{eq:sol-sbpd-matrix-rep}
\widehat{\bm{u}}_\delta(t, \bm{\xi}) = \mathbb{C}^s_{os,\delta}(t, \bm{\xi}) \widehat{\bm{u}}_0(\bm{\xi}) + \mathbb{S}^{s}_{in, \delta}(t, \bm{\xi}) \widehat{\bm{v}}_0(\bm{\xi}) + \frac{1}{\rho} \int_0^t \mathbb{S}^{s}_{in, \delta}(t-\tau, \bm{\xi}) \widehat{\bm{b}}(\tau, \bm{\xi}) \, d\tau,
\end{equation}
where the fundamental cosine and sine matrix solution operators are defined by
\begin{align}
\mathbb{C}^s_{os,\delta}(t, \bm{\xi}) &:= \cos\Big( t \sqrt{\frac{\mathbb{M}^s_\delta(\bm{\xi})}{\rho}} \Big)= \cos\big( t \omega^s_{\parallel,\delta}(|\bm{\xi}|) \big) \mathbb{P}_\parallel(\hat{\bm{\xi}}) + \cos\big( t \omega^s_{\perp,\delta}(|\bm{\xi}|) \big) \mathbb{P}_\perp(\hat{\bm{\xi}}), \label{eq:E-cos-sbpd-prop} \end{align}
and 
\begin{align}
\mathbb{S}^{s}_{in, \delta}(t, \bm{\xi}) &:= \left(\frac{\mathbb{M}^s_\delta(\bm{\xi})}{\rho}\right)^{-1/2} \sin\left( t \sqrt{\frac{\mathbb{M}^s_\delta(\bm{\xi})}{\rho}} \right)\nonumber\\
&= \frac{\sin\big( t \omega^s_{\parallel,\delta}(|\bm{\xi}|) \big)}{\omega^s_{\parallel,\delta}(|\bm{\xi}|)} \mathbb{P}_\parallel(\hat{\bm{\xi}}) + \frac{\sin\big( t \omega^s_{\perp,\delta}(|\bm{\xi}|) \big)}{\omega^s_{\perp,\delta}(|\bm{\xi}|)} \mathbb{P}_\perp(\hat{\bm{\xi}}). \label{eq:E-sin-sbpd-prop}
\end{align}
Differentiating~\eqref{eq:sol-sbpd-matrix-rep} with respect to time yields the velocity vector field in Fourier space:
\begin{equation}\label{eq:sol-sbpd-velocity-rep}
\partial_t \widehat{\bm{u}}_\delta(t, \bm{\xi}) = \dot{\mathbb{C}}^s_{os,\delta}(t, \bm{\xi}) \widehat{\bm{u}}_0(\bm{\xi}) + \mathbb{C}^s_{os,\delta}(t, \bm{\xi}) \widehat{\bm{v}}_0(\bm{\xi}) + \frac{1}{\rho}\int_0^t \mathbb{C}^s_{os,\delta}(t-\tau, \bm{\xi}) \widehat{\bm{b}}(\tau, \bm{\xi}) \, d\tau,
\end{equation}
where $\dot{\mathbb{C}}^s_{os,\delta}(t, \bm{\xi}) = - \omega^s_{\parallel,\delta}(|\bm{\xi}|) \sin\big( t \omega^s_{\parallel,\delta}(|\bm{\xi}|) \big) \mathbb{P}_\parallel(\hat{\bm{\xi}}) - \omega^s_{\perp,\delta}(|\bm{\xi}|) \sin\big( t \omega^s_{\perp,\delta}(|\bm{\xi}|) \big) \mathbb{P}_\perp(\hat{\bm{\xi}})$.

\subsection{Well-Posedness of Distributional Solutions}
\label{subsec:sbpd-energy-estimates}
With these preliminary estimates in place, we establish global well-posedness and energy bounds for the state-based peridynamic system in our main result below.

\begin{theorem}\label{thm:sbpd-wellposedness}
Let $d \ge 2$, $s \in (0, 1)$, $\delta > 0$, $\rho>0$ and $r \in \mathbb{R}$. Assume that the stability condition~\eqref{eq:stability-condition} holds. For any initial data $\bm{u}_0 \in H^r(\mathbb{R}^d; \mathbb{R}^d)$, $\bm{v}_0 \in H^{r-s}(\mathbb{R}^d; \mathbb{R}^d)$, and body force $\bm{b} \in L^1_{\text{loc}}([0, \infty); H^{r-s}(\mathbb{R}^d; \mathbb{R}^d))$, there exists a unique distributional solution
\begin{equation}\label{eq:sbpd-sol-regularity}
\bm{u}_\delta \in C\big([0, \infty); H^r(\mathbb{R}^d; \mathbb{R}^d)\big) \cap C^1\big([0, \infty); H^{r-s}(\mathbb{R}^d; \mathbb{R}^d)\big)
\end{equation}
to the Cauchy problem~\eqref{eq:sbpd-cauchy-detail} in the sense of Definition~\ref{distrsol}. The Fourier transform of $\bm{u}_\delta$ is given explicitly by~\eqref{eq:sol-sbpd-matrix-rep}. 

Moreover, for every $T > 0$, there exists a constant $C_\delta(T) > 0$ independent of the data such that
\begin{align}\label{eq:sbpd-energy-ineq}
\sup_{0 \le t \le T} &\Big( \|\bm{u}_\delta(t)\|_{H^r} + \|\partial_t \bm{u}_\delta(t)\|_{H^{r-s}} \Big) \nonumber\\
&\le C_\delta(T) \Big( \|\bm{u}_0\|_{H^r} + \|\bm{v}_0\|_{H^{r-s}} + \frac{1}{\rho}\int_0^T \|\bm{b}(\tau)\|_{H^{r-s}} \, d\tau \Big).
\end{align}
\end{theorem}

\begin{proof}
Applying the projectors $\mathbb{P}_\parallel(\hat{\bm{\xi}}) $ and $\mathbb{P}_\perp(\hat{\bm{\xi}})$ to the system~\eqref{eq:fourier-ode-sbpd} in Fourier space, the coupled vector equation decouples into two independent ordinary differential equations for  $\widehat{\bm{u}}_{\parallel,\delta} = \mathbb{P}_\parallel \widehat{\bm{u}}_\delta$ and $\widehat{\bm{u}}_{\perp,\delta} = \mathbb{P}_\perp \widehat{\bm{u}}_\delta$, as given in~\eqref{eq:sbpd-ode-long}-\eqref{eq:sbpd-ode-trans}. 
Thanks to this decoupling and the eigenvalue bounds established in Corollary~\ref{cor:eigenvalue-bounds}, each equation possesses the exact mathematical structure analyzed by 
Coclite et al.~\cite{coclite2026comparison} for the uncoupled fractional peridynamic wave equation. Consequently, the existence and regularity analysis along each eigensubspace follows the approach of Coclite et al.~\cite{coclite2026comparison}. 

Let $\langle \bm{\xi} \rangle := (1 + |\bm{\xi}|^2)^{1/2}$. Recall that for each wave mode $m \in \{\parallel, \perp\}$, $\omega^s_{m,\delta}(|\bm{\xi}|) = \sqrt{\frac{\mathcal{M}^s_{m,\delta}(|\bm{\xi}|)}{\rho}}$. 
By Corollary~\ref{cor:eigenvalue-bounds}, $\mathcal{M}^s_{m,\delta}(|\bm{\xi}|)$ is comparable to $|\bm{\xi}|^2$ for $|\bm{\xi}| \le 1$ and to $|\bm{\xi}|^{2s}$ for $|\bm{\xi}| > 1$. 
For the scalar solution operators, the cosine bound $|\cos(t \omega^s_{m,\delta}(|\bm{\xi}|))| \le 1$ holds trivially for all $t \ge 0$ and $\bm{\xi} \in \mathbb{R}^d$. For the sine operator, on the one hand, using $|\sin\theta| \le \theta$, since $\langle\bm{\xi}\rangle^{-s} $ is comparable to $1$ on $|\bm{\xi}| \le 1$, we obtain  
\[ \frac{|\sin(t~ \omega^s_{m,\delta}(|\bm{\xi}|))|}{\omega^s_{m,\delta}(|\bm{\xi}|)}  \le t \le 1+t \leq  C (1+t) \langle\bm{\xi}\rangle^{-s}. 
\]
  On the other hand, using $|\sin\theta| \le 1$ and the lower bound $\omega^s_{m,\delta}(|\bm{\xi}|) \ge c_\delta |\bm{\xi}|^s$ for $|\bm{\xi}|\geq 1$,  we obtain 
  \[\frac{| \sin(t \omega^s_{m,\delta}(|\bm{\xi}|))|}{\omega^s_{m,\delta}(|\bm{\xi}|)}  \le \frac{1}{\omega^s_{m,\delta}(|\bm{\xi}|)} \le C_\delta |\bm{\xi}|^{-s} \le C_\delta\langle\bm{\xi}\rangle^{-s}.\]
Combining both regimes and noting that $\omega^s_{m,\delta}(|\bm{\xi}|) \le C'_\delta \langle\bm{\xi}\rangle^s$, there exist positive constants $C_\delta, C'_\delta > 0$ independent of $t$ and $\bm{\xi}$ such that for both modes $m \in \{\parallel, \perp\}$:
\begin{equation} \label{eq:scalar-op-bounds}
 \frac{|\sin(t \omega^s_{m,\delta}(|\bm{\xi}|))|}{\omega^s_{m,\delta}(|\bm{\xi}|)} \le C_\delta (1+t) \langle\bm{\xi}\rangle^{-s} \quad \text{and} \quad |\omega^s_{m,\delta}(|\bm{\xi}|) \sin(t \omega^s_{m,\delta}(|\bm{\xi}|))| \le C'_\delta \langle\bm{\xi}\rangle^s.
\end{equation} 
Using orthogonality of the projections $\mathbb{P}_\parallel(\hat{\bm{\xi}})$ and $\mathbb{P}_\perp(\hat{\bm{\xi}})$, the  bounds~\eqref{eq:scalar-op-bounds} yield the uniform matrix operator bounds
\begin{equation}\label{eq:matrix-prop-bounds}
\|\mathbb{C}^s_{os,\delta}(t, \bm{\xi})\| \le 1, \quad \|\mathbb{S}^{s}_{in, \delta}(t, \bm{\xi})\| \le C_\delta(1+t) \langle\bm{\xi}\rangle^{-s}, \quad \|\dot{\mathbb{C}}^s_{os,\delta}(t, \bm{\xi})\| \le C'_\delta \langle\bm{\xi}\rangle^s,
\end{equation}
uniformly for all $t \ge 0$ and $\bm{\xi} \in \mathbb{R}^d$. Defining $\bm{u}_\delta(t) := \mathcal{F}^{-1}[\widehat{\bm{u}}_\delta(t, \cdot)]$ via~\eqref{eq:sol-sbpd-matrix-rep} 
and using the operator bounds~\eqref{eq:matrix-prop-bounds}, we obtain
\begin{align*}
\|\bm{u}_\delta(t)\|_{H^r}
&\le \|\langle\cdot\rangle^r \mathbb{C}^s_{os,\delta}(t, \cdot)\widehat{\bm{u}}_0\|_{L^2} + \|\langle\cdot\rangle^r \mathbb{S}^{s}_{in, \delta}(t, \cdot)\widehat{\bm{v}}_0\|_{L^2} \\
&+ \frac{1}{\rho}\int_0^t \|\langle\cdot\rangle^r \mathbb{S}^{s}_{in, \delta}(t-\tau, \cdot)\widehat{\bm{b}}(\tau)\|_{L^2} \, d\tau \\
&\le \|\bm{u}_0\|_{H^r} + C_\delta(1+t)\|\bm{v}_0\|_{H^{r-s}} + \frac{C_\delta}{\rho}\int_0^t (1 + t - \tau) \|\bm{b}(\tau)\|_{H^{r-s}} \, d\tau.
\end{align*}
Similarly, differentiating in time via~\eqref{eq:sol-sbpd-velocity-rep}, the factor $\langle\bm{\xi}\rangle^s$ in $\|\dot{\mathbb{C}}^s_{os,\delta}(t, \bm{\xi})\|$ is absorbed by the $H^r$-norm of $\bm{u}_0$:
\begin{align*}
\|\partial_t \bm{u}_\delta(t)\|_{H^{r-s}}
&\le \|\langle\cdot\rangle^{r-s} \dot{\mathbb{C}}^s_{os,\delta}(t, \cdot)\widehat{\bm{u}}_0\|_{L^2}\\ &+ \|\langle\cdot\rangle^{r-s} \mathbb{C}^s_{os,\delta}(t, \cdot)\widehat{\bm{v}}_0\|_{L^2} + \frac{1}{\rho}\int_0^t \|\langle\cdot\rangle^{r-s} \mathbb{C}^s_{os,\delta}(t-\tau, \cdot)\widehat{\bm{b}}(\tau)\|_{L^2} \, d\tau \\
&\le C'_\delta \|\bm{u}_0\|_{H^r} + \|\bm{v}_0\|_{H^{r-s}} + \frac{1}{\rho}\int_0^t \|\bm{b}(\tau)\|_{H^{r-s}} \, d\tau.
\end{align*}
Summing these bounds and taking the supremum over $t \in [0, T]$ establishes the energy inequality~\eqref{eq:sbpd-energy-ineq} with $C_\delta(T) = \widetilde{C}_\delta(1+T)$.

To verify condition~(i) of Definition~\ref{distrsol}, let
$\bm{\phi} \in C_c^\infty((0, \infty) \times \mathbb{R}^d; \mathbb{R}^d)$ with
$\operatorname{supp}\bm{\phi} \subset [t_0, T] \times \mathbb{R}^d$ ($0 < t_0 < T$).
By Corollary~\ref{cor:operator-schwartz}(i) and~\eqref{eq:fourier-multiplier-rel},
$\mathbb{L}^s_\delta[\bm{\phi}(t, \cdot)] \in \mathcal{S}(\mathbb{R}^d; \mathbb{R}^d)$
with Fourier transform $-\mathbb{M}^s_\delta(\bm{\xi})\widehat{\bm{\phi}}(t, \bm{\xi})$.
By~\eqref{eq:sol-sbpd-matrix-rep}, for a.e.\ $\bm{\xi} \in \mathbb{R}^d$,
$\widehat{\bm{u}}_\delta(\cdot, \bm{\xi}) \in W^{2,1}_{\mathrm{loc}}(0, \infty; \mathbb{C}^d)$
satisfies the ODE~\eqref{eq:fourier-ode-sbpd}. Taking the inner product in ~\eqref{eq:fourier-ode-sbpd}
with $\overline{\widehat{\bm{\phi}}(t, \bm{\xi})}$ and integrating over
$(0, \infty) \times \mathbb{R}^d$, 
\[
\int_{0}^{\infty} \int_{ \mathbb{R}^d}  \Big(\rho\, \partial_{tt}\widehat{\bm{u}}_\delta(t, \bm{\xi}) + \mathbb{M}^s_\delta(\bm{\xi})\widehat{\bm{u}}_\delta(t, \bm{\xi})\Big)\cdot  \overline{\widehat{\bm{\phi}}(t, \bm{\xi})}  d\bm{\xi} dt =  \int_{0}^{\infty} \int_{ \mathbb{R}^d} \widehat{\bm{b}}(t, \bm{\xi})\cdot \overline{\widehat{\bm{\phi}}(t, \bm{\xi})} d\bm{\xi} dt. 
\]
Since  $\langle\cdot\rangle^r\widehat{\bm{u}}_\delta \in C([0,T]; L^2)$ and
$\langle\cdot\rangle^{-r}(1 + |\mathbb{M}^s_\delta|)(|\widehat{\bm{\phi}}|
+ |\partial_{tt}\widehat{\bm{\phi}}|) \in C_c((0,\infty); L^2)$, we may iterate the integrals and integrate 
by parts twice in $t$ to obtain~\eqref{eq:distrib-sbpd-pde} by Plancherel’s identity.

To verify time regularity, fix $T > 0$ and $0 \le t_1 \le t_2 \le T$. In Fourier space, $\widehat{\bm{u}}_\delta(t_2, \bm{\xi}) - \widehat{\bm{u}}_\delta(t_1, \bm{\xi})$ splits into $(\mathbb{C}^s_{os,\delta}(t_2, \bm{\xi}) - \mathbb{C}^s_{os,\delta}(t_1, \bm{\xi}))\widehat{\bm{u}}_0(\bm{\xi})$ and $(\mathbb{S}^s_{in,\delta}(t_2, \bm{\xi}) - \mathbb{S}^s_{in,\delta}(t_1, \bm{\xi}))\widehat{\bm{v}}_0(\bm{\xi})$, representing the initial-data differences, together with the Duhamel difference
\[
\frac{1}{\rho}\int_{t_1}^{t_2} \mathbb{S}^s_{in,\delta}(t_2-\tau, \bm{\xi})\widehat{\bm{b}}(\tau, \bm{\xi})\,d\tau
+ \frac{1}{\rho}\int_0^{t_1} \big(\mathbb{S}^s_{in,\delta}(t_2-\tau, \bm{\xi}) - \mathbb{S}^s_{in,\delta}(t_1-\tau, \bm{\xi})\big)\widehat{\bm{b}}(\tau, \bm{\xi})\,d\tau.
\]
By~\eqref{eq:matrix-prop-bounds} and $\|\bm{b}(\cdot)\|_{H^{r-s}} \in L^1(0, T)$, the first integral is bounded in $\langle\cdot\rangle^{-r}L^2$ by $\frac{C_\delta(1+T)}{\rho}\int_{t_1}^{t_2} \|\bm{b}(\tau)\|_{H^{r-s}}\,d\tau \to 0$ as $|t_2 - t_1| \to 0$, while pointwise continuity in $t$ of $\mathbb{C}^s_{os,\delta}(t, \bm{\xi})$ and $\mathbb{S}^s_{in,\delta}(t, \bm{\xi})$ together with the uniform bounds~\eqref{eq:matrix-prop-bounds} and the Dominated Convergence Theorem imply $\lim_{t_2 \to t_1} \|\bm{u}_\delta(t_2) - \bm{u}_\delta(t_1)\|_{H^r} = 0$. An identical argument applied to~\eqref{eq:sol-sbpd-velocity-rep} shows that $\partial_t\bm{u}_\delta \in C([0, \infty); H^{r-s}(\mathbb{R}^d; \mathbb{R}^d))$ with $\partial_t\bm{u}_\delta = \mathcal{F}^{-1}[\partial_t\widehat{\bm{u}}_\delta]$, so~\eqref{eq:sbpd-sol-regularity} holds. Since $\mathbb{C}^s_{os,\delta}(0, \bm{\xi}) = \mathbb{I}$, $\mathbb{S}^s_{in,\delta}(0, \bm{\xi}) = \mathbb{O}$, and $\dot{\mathbb{C}}^s_{os,\delta}(0, \bm{\xi}) = \mathbb{O}$, letting $t \to 0^+$ yields~\eqref{eq:sbpd-initial-limits}, verifying condition~(ii) of Definition~\ref{distrsol}.

Uniqueness of distributional solutions in the sense of Definition~\ref{distrsol} can be established in the same spirit as~\cite{coclite2026comparison} via a duality argument on appropriate  space-time test vector fields. If $\bm{u}^{(1)}_\delta, \bm{u}^{(2)}_\delta$ are two distributional solutions with identical initial data $\bm{u}_0, \bm{v}_0$ and body force $\bm{b}$, then 
$\bm{w}_\delta:= \bm{u}^{(1)}_\delta- \bm{u}^{(2)}_\delta \in C([0, \infty); H^r(\mathbb{R}^d; \mathbb{R}^d)) \cap C^1([0, \infty); H^{r-s}(\mathbb{R}^d; \mathbb{R}^d))$ is a distributional solution with zero initial data and zero body force. 
That is, 
\begin{equation}\label{eq:homog-weak-uniqueness}
\int_0^\infty \Big\langle \bm{w}_\delta(t, \cdot), \, \rho\,\partial_{tt}\bm{\phi}(t, \cdot) - \mathbb{L}^s_\delta[\bm{\phi}(t, \cdot)] \Big\rangle \, dt = 0
\end{equation}
for all $\bm{\phi} \in C_c^\infty([0, \infty) \times \mathbb{R}^d; \mathbb{R}^d)$. To show that the distribution $\bm{w}_\delta(t, \cdot) = 0$ for all $t\geq 0$, it suffices to show that 
\begin{equation}\label{etaVarphi}
\int_{0}^{\infty} \eta(t) \langle \bm{w}_\delta(t, \cdot), \bm{\varphi}\rangle dt = 0, \quad \text{for all $\eta\in C^{\infty}_c (0, \infty)$ and $\bm{\varphi}\in \mathcal{V},$}
\end{equation}
for any dense subset $\mathcal{V}$ of $H^{-r}(\mathbb{R}^d; \mathbb{R}^d).$
Indeed, for any $\bm{\varphi} \in \mathcal{V}$, and if we define the scalar function
\[g_{\bm{\varphi}}(t) := \langle \bm{w}_\delta(t, \cdot),\, \bm{\varphi} \rangle, \qquad t \in [0, \infty), \]
then since $\bm{w}_\delta \in C([0, \infty); H^r(\mathbb{R}^d; \mathbb{R}^d))$ and $\bm{\varphi} \in \mathcal{V}\subset H^{-r}(\mathbb{R}^d; \mathbb{R}^d)$, the map $g_{\bm{\varphi}} : [0, \infty) \to \mathbb{R}$ is continuous on $[0, \infty)$. Moreover, since 
\[\int_0^\infty \eta(t)\,g_{\bm{\varphi}}(t)\,dt = 0 \qquad \text{for all } \eta \in C_c^\infty(0, \infty),\]
the fundamental lemma of the calculus of variations gives $g_{\bm{\varphi}}(t) = 0$ for all $t \in (0, \infty)$. By continuity of $g_{\bm{\varphi}}$ up to $t = 0$, we obtain
\[\langle \bm{w}_\delta(t, \cdot),\, \bm{\varphi} \rangle = 0 \qquad \text{for all } t \in [0, \infty) \text{ and all } \bm{\varphi} \in \mathcal{V}.\]
We now use the density of $\mathcal{V}$ in  $H^{-r}(\mathbb{R}^d; \mathbb{R}^d)$, a dual of a reflexive space,  to conclude that $\bm{w}_\delta(t, \cdot) = \bm{0}$ in $H^r(\mathbb{R}^d; \mathbb{R}^d)$ for every $t \in [0, \infty)$. 

Next, we select one particular dense subset of $H^{-r}(\mathbb{R}^d; \mathbb{R}^d)$. Let 
\[\mathcal{V} := \{ \operatorname{Re}(\mathcal{F}^{-1}\bm{\psi})
: \bm{\psi} \in C_c^\infty(\mathbb{R}^d; \mathbb{C}^d) \}. \]
Then $\mathcal{V}\subset \mathcal{S}(\mathbb{R}^d; \mathbb{R}^d)$ and we show that it is dense directly in
$H^{-r}(\mathbb{R}^d; \mathbb{R}^d)$. Indeed, for any $\bm{\varphi} \in
H^{-r}(\mathbb{R}^d; \mathbb{R}^d)$, we have $\widehat{\bm{\varphi}}(-\bm{\xi}) =
\overline{\widehat{\bm{\varphi}}(\bm{\xi})}$ and
$\langle\cdot\rangle^{-r}\widehat{\bm{\varphi}} \in L^2(\mathbb{R}^d; \mathbb{C}^d)$.
By density of $C_c^\infty(\mathbb{R}^d; \mathbb{C}^d)$ in the weighted space
$L^2_{\langle\bm{\xi}\rangle^{-2r}}(\mathbb{R}^d; \mathbb{C}^d)$, for any
$\varepsilon > 0$ there exist $R > 0$ and $\bm{\psi} \in
C_c^\infty(B_R(\bm{0}); \mathbb{C}^d)$ such that
$\|\langle\cdot\rangle^{-r}(\widehat{\bm{\varphi}} - \bm{\psi})\|_{L^2} < \varepsilon$.
Setting $\bm{\psi}_{\mathrm{H}}(\bm{\xi}) := \frac{1}{2}(\bm{\psi}(\bm{\xi}) +
\overline{\bm{\psi}(-\bm{\xi})}) \in C_c^\infty(B_R(\bm{0}); \mathbb{C}^d)$, we have
$\operatorname{Re}(\mathcal{F}^{-1}\bm{\psi}) = \mathcal{F}^{-1}\bm{\psi}_{\mathrm{H}}
\in \mathcal{V}$ and
\[
\|\bm{\varphi} - \operatorname{Re}(\mathcal{F}^{-1}\bm{\psi})\|_{H^{-r}(\mathbb{R}^d)}
= \|\langle\cdot\rangle^{-r}(\widehat{\bm{\varphi}} - \bm{\psi}_{\mathrm{H}})\|_{L^2}
\le \|\langle\cdot\rangle^{-r}(\widehat{\bm{\varphi}} - \bm{\psi})\|_{L^2} < \varepsilon.
\]
Hence it suffices to verify~\eqref{etaVarphi} for $\bm{\varphi} \in \mathcal{V}$.

Now fix $R>0$ and $T>0$. Set $\bm{F}(t, \bm{x}) = \eta(t) \operatorname{Re}(\mathcal{F}^{-1}\bm{\psi})(\bm{x})$ for $\eta\in C^\infty_{c} (0 , \infty)$ with support in $(0, T)$  and $\bm{\psi} \in C_c^\infty(\mathbb{R}^d; \mathbb{C}^d) $ with support $\overline{B_{R}(\bm{0})}$. To use \eqref{eq:homog-weak-uniqueness} to prove \eqref{etaVarphi} for this specific test vector field, we find a vector field $\bm{\phi}$ that solves the backward in time nonlocal system 
\[
\rho\,\partial_{tt}\bm{\phi}(t, \cdot) - \mathbb{L}^s_\delta[\bm{\phi}(t, \cdot)] =  \bm{F}(t, \cdot), \quad \bm{\phi}(T, \cdot) = 0 = \bm{\phi}_t(T, \cdot). 
\]
The Fourier transform of a distributional solution to the system of equations is given by the backward
counterpart of \eqref{eq:sol-sbpd-matrix-rep}: 
\[ 
\widehat{\bm{\phi}}(t, \bm{\xi}) =  \frac{1}{\rho} \int_t^T \mathbb{S}^{s}_{in, \delta}(\tau-t, \bm{\xi}) \widehat{\bm{F}}(\tau, \bm{\xi}) \, d\tau. 
\]
Since $\widehat{\bm{F}}(\tau, \bm{\xi}) = \eta(\tau) \bm{\psi}_{\mathrm{H}} (\bm{\xi})$, we have 
\[ 
\widehat{\bm{\phi}}(t, \bm{\xi}) =  \frac{1}{\rho} \int_t^T \mathbb{S}^{s}_{in, \delta}(\tau-t, \bm{\xi})  \eta(\tau) \bm{\psi}_{\mathrm{H}} (\bm{\xi})\, d\tau. 
\] By Lemma~\ref{boundedd}, $(s', \bm{\xi}) \mapsto \mathbb{S}^s_{in,\delta}(s', \bm{\xi})$ is smooth ($C^\infty$) on $\mathbb{R} \times \mathbb{R}^d$, real-valued, and even in $\bm{\xi}$. Because $\eta \in C_c^\infty(0, \infty)$ and $\bm{\psi}_{\mathrm{H}} \in C_c^\infty(B_R(\bm{0}); \mathbb{C}^d)$, we have $\widehat{\bm{\phi}} \in C_c^\infty([0, \infty) \times B_R(\bm{0}); \mathbb{C}^d)$ with $\widehat{\bm{\phi}}(t, -\bm{\xi}) = \overline{\widehat{\bm{\phi}}(t, \bm{\xi})}$, so $\bm{\phi}(t, \bm{x}) := \mathcal{F}^{-1}[\widehat{\bm{\phi}}(t, \cdot)](\bm{x})$ is real-valued, belongs to $C^\infty([0, \infty); \mathcal{S}(\mathbb{R}^d; \mathbb{R}^d))$, and vanishes identically for $t \ge T$.

To test~\eqref{eq:homog-weak-uniqueness} against $\bm{\phi}$, choose $\zeta_1 \in C_c^\infty(B_2(\bm{0}); [0, 1])$ with $\zeta_1 \equiv 1$ on $B_1(\bm{0})$ and set $\bm{\phi}_k(t, \bm{x}) := \zeta_1(\bm{x}/k)\bm{\phi}(t, \bm{x}) \in C_c^\infty([0, \infty) \times \mathbb{R}^d; \mathbb{R}^d)$ for $k \in \mathbb{N}$. Since $\bm{\phi} \in C_c^\infty([0, \infty); \mathcal{S}(\mathbb{R}^d; \mathbb{R}^d))$, we have $\bm{\phi}_k \to \bm{\phi}$ in $C^2([0, T]; H^{-r+2s}(\mathbb{R}^d; \mathbb{R}^d))$, and since $|\mathbb{M}^s_\delta(\bm{\xi})| \le C_\delta(1 + |\bm{\xi}|^2)^s$ by Corollary~\ref{cor:eigenvalue-bounds}, $\mathbb{L}^s_\delta$ is bounded from $H^{-r+2s}(\mathbb{R}^d; \mathbb{R}^d)$ to $H^{-r}(\mathbb{R}^d; \mathbb{R}^d)$. Substituting $\bm{\phi}_k$ into~\eqref{eq:homog-weak-uniqueness} and letting $k \to \infty$ gives, by linearity,
\begin{equation}\label{eq:V-orthogonality}
\int_0^\infty \big\langle \bm{w}_\delta(t, \cdot), \, \bm{F}(t, \cdot) \big\rangle \, dt = 0. 
\end{equation}
That concludes the proof of uniqueness, and therefore the proof of the theorem. 
\end{proof}

\section{Convergence of State-Based Solutions to the Navier--Lam\'e Elastodynamic Model}
\label{sec:convergence-lame}
\subsection{Linearized Elasticity System}
In linear isotropic continuum elastodynamics~\cite{gurtin1973linear}, the dynamic displacement field $\bm{u}: [0, \infty) \times \mathbb{R}^d \to \mathbb{R}^d$ of a homogeneous, isotropic elastic body occupying $\mathbb{R}^d$ ($d \ge 2$) with mass density $\rho > 0$ and Lam\'e constants $\lambda, \mu \in \mathbb{R}$,  is governed by the  Navier--Lam\'e system:
\begin{equation}\label{eq:lame-navier-system}
\rho\, \partial_{tt}\bm{u}(t, \bm{x}) - \mu \Delta \bm{u}(t, \bm{x}) - (\lambda + \mu) \nabla (\operatorname{div} \bm{u}(t, \bm{x})) = \bm{b}(t, \bm{x}), 
\end{equation}
for  $t>0$, $ \bm{x} \in \mathbb{R}^d$ with initial displacement 
$\bm{u}(0, \bm{x}) = \bm{u}_0(\bm{x})$ and initial velocity
$\partial_t \bm{u}(0, \bm{x}) = \bm{v}_0(\bm{x})$. The right hand side $\bm{b}: [0, \infty) \times \mathbb{R}^d \to \mathbb{R}^d$ represents an external body force density. We assume the standard Legendre--Hadamard ellipticity (strong convexity) conditions on the constitutive elasticity parameters:
\begin{equation}\label{eq:constitutive-bounds}
\mu > 0 \quad \text{and} \quad \lambda + 2\mu > 0.
\end{equation}
Let $r \in \mathbb{R}$, $\bm{u}_0 \in H^r(\mathbb{R}^d; \mathbb{R}^d)$, $\bm{v}_0 \in H^{r-1}(\mathbb{R}^d; \mathbb{R}^d)$, and $\bm{b} \in L^1_{\text{loc}}([0, \infty); H^{r-1}(\mathbb{R}^d; \mathbb{R}^d))$. A vector field
\begin{equation}\label{eq:sol-space}
\bm{u} \in C\big([0, \infty); H^r(\mathbb{R}^d; \mathbb{R}^d)\big) \cap C^1\big([0, \infty); H^{r-1}(\mathbb{R}^d; \mathbb{R}^d)\big)
\end{equation}
is called a \emph{distributional solution} to the Navier--Lam\'e Cauchy problem~\eqref{eq:lame-navier-system} if for every test vector field $\bm{\phi} \in C_c^\infty((0, \infty) \times \mathbb{R}^d; \mathbb{R}^d)$,
    \begin{align}\label{eq:distrib-pde}
    &\int_0^\infty \Big\langle\bm{u}(t, \cdot) , \, \Big[ \rho\, \partial_{tt}\bm{\phi}(t, \cdot) - \mu \Delta \bm{\phi}(t, \cdot) - (\lambda + \mu) \nabla (\operatorname{div} \bm{\phi}(t, \cdot)) \Big] \Big\rangle dt \nonumber \\
    &\qquad\qquad = \int_0^\infty \Big\langle \bm{b}(t, \cdot), \,\bm{\phi}(t, \cdot) \Big\rangle dt, 
    \end{align}
 and  the initial conditions are attained in the strong Sobolev topology:
    \begin{equation}\label{eq:initial-limits}
    \lim_{t \to 0^+} \|\bm{u}(t, \cdot) - \bm{u}_0\|_{H^r(\mathbb{R}^d)} = 0, \qquad \lim_{t \to 0^+} \|\partial_t \bm{u}(t, \cdot) - \bm{v}_0\|_{H^{r-1}(\mathbb{R}^d)} = 0.
    \end{equation}

The global existence, uniqueness, and Sobolev regularity of distributional solutions to the classical Navier--Lam\'e system follow by decoupling the system into uncoupled scalar wave equations via projectors $\mathbb{P}_\parallel$ and $\mathbb{P}_\perp$ and applying the classical Cauchy theory for wave equations (see Sogge~\cite[Theorem~2.1]{sogge2008lectures}; see also Taylor~\cite[Chaps.~6--7]{taylor2011pde1}, Marsden and Hughes~\cite[Chap.~6]{marsden1994mathematical}, and Achenbach~\cite[Chap.~2]{achenbach1973wave}):

\begin{theorem}\label{thm:main-wellposedness}
{\emergencystretch=3em Let $d \ge 2$, $\rho>0$,  $r \in \mathbb{R}$, and suppose the elasticity constants satisfy the Legendre--Hadamard condition~\eqref{eq:constitutive-bounds}. Let $\bm{u}_0 \in H^r(\mathbb{R}^d; \mathbb{R}^d)$, $\bm{v}_0 \in H^{r-1}(\mathbb{R}^d; \mathbb{R}^d)$, and $\bm{b} \in L^1_{\text{loc}}([0, \infty); H^{r-1}(\mathbb{R}^d; \mathbb{R}^d))$. \par}
Then there exists a unique distributional solution 
\begin{equation*}
\bm{u} \in C\big([0, \infty); H^r(\mathbb{R}^d; \mathbb{R}^d)\big) \cap C^1\big([0, \infty); H^{r-1}(\mathbb{R}^d; \mathbb{R}^d)\big)
\end{equation*}
to the Navier--Lam\'e system~\eqref{eq:lame-navier-system}. 

Moreover, for every $t \ge 0$, the spatial Fourier transform of the solution vector field is given compactly by
\begin{equation}\label{eq:fourier-sol-rep}
\widehat{\bm{u}}(t, \bm{\xi}) = \mathbb{C}_{os}(t, \bm{\xi}) \widehat{\bm{u}}_0(\bm{\xi}) + \mathbb{S}_{in}(t, \bm{\xi}) \widehat{\bm{v}}_0(\bm{\xi}) + \frac{1}{\rho} \int_0^t \mathbb{S}_{in}(t-\tau, \bm{\xi}) \widehat{\bm{b}}(\tau, \bm{\xi}) \, d\tau,
\end{equation}
where the fundamental classical cosine and sine matrix solution operators are defined by
\begin{align}
\mathbb{C}_{os}(t, \bm{\xi}) &:= \cos(\tilde{c}_{\parallel} t |\bm{\xi}|) \mathbb{P}_{\parallel}(\hat{\bm{\xi}}) + \cos(\tilde{c}_{\perp} t |\bm{\xi}|) \mathbb{P}_{\perp}(\hat{\bm{\xi}}), \label{eq:classical-E-cos} \\
\mathbb{S}_{in}(t, \bm{\xi}) &:= \frac{\sin(\tilde{c}_{\parallel} t |\bm{\xi}|)}{\tilde{c}_{\parallel} |\bm{\xi}|} \mathbb{P}_{\parallel}(\hat{\bm{\xi}}) + \frac{\sin(\tilde{c}_{\perp} t |\bm{\xi}|)}{\tilde{c}_{\perp} |\bm{\xi}|} \mathbb{P}_{\perp}(\hat{\bm{\xi}}), \label{eq:classical-E-sin}
\end{align}
where $\tilde{c}_{\parallel} = \sqrt{(\lambda+2\mu)/\rho}$ and $\tilde{c}_{\perp} = \sqrt{\mu/\rho}$.

Furthermore, for every $T > 0$, the solution satisfies the estimate:
\begin{align}\label{eq:energy-inequality-main}
\sup_{0 \le t \le T} &\Big( \|\bm{u}(t)\|_{H^r} + \|\partial_t \bm{u}(t)\|_{H^{r-1}} \Big)\nonumber\\
&\le C(T) \Big( \|\bm{u}_0\|_{H^r} + \|\bm{v}_0\|_{H^{r-1}} + \frac{1}{\rho} \int_0^T \|\bm{b}(\tau)\|_{H^{r-1}} \, d\tau \Big),
\end{align}
where $C(T)= C_0 (1 + \tilde{c}_{\parallel} T)$ and $C_0 = C_0(d, \lambda, \mu, \rho) > 0$ is a positive constant independent of $T$ and the data.
\end{theorem}
\subsection{Asymptotic Convergence of Nonlocal Solutions as \texorpdfstring{$\delta \to 0$}{delta -> 0}}
\label{subsec:convergence-horizon}
Our principal goal in this section is to prove that the solution $\bm{u}_\delta$ to the state-based peridynamic system~\eqref{eq:sbpd-cauchy-detail} converges, as the horizon parameter $\delta \to 0$, to the solution $\bm{u}$ of the classical Navier--Lam\'e system~\eqref{eq:lame-navier-system} that uses the effective Lam\'e constants $\mu, \lambda$ given by \eqref{eq:lame-parameter-integrals}.

\begin{theorem}
\label{thm:convergence-delta}
Let $d \ge 2$, $s \in (0, 1)$, $\rho>0$, and $r \in \mathbb{R}$, and suppose that the stability condition~\eqref{eq:stability-condition} holds. Given $\bm{u}_0 \in H^r(\mathbb{R}^d; \mathbb{R}^d)$, $\bm{v}_0 \in H^{r-s}(\mathbb{R}^d; \mathbb{R}^d)$, and $\bm{b} \in L^1([0, T]; H^{r-s}(\mathbb{R}^d; \mathbb{R}^d))$ for any $T > 0$, let $\bm{u}_\delta$ and $\bm{u}$ denote the distributional solutions to the state-based peridynamic system and the Navier--Lam\'e system, respectively, with the same initial data and forcing term. Then
\begin{equation}\label{eq:sobolev-convergence-claim}
\begin{aligned}
&\lim_{\delta \to 0} \sup_{0 \le t \le T} \|\bm{u}_\delta(t) - \bm{u}(t)\|_{H^r(\mathbb{R}^d)} = 0\quad \text{and}\\
& \lim_{\delta \to 0}\sup_{0\le t\le T}\|\partial_t\bm{u}_\delta(t) - \partial_t\bm{u}(t)\|_{H^{r-1}(\mathbb{R}^d)}=0.
\end{aligned}
\end{equation}
\end{theorem}
\begin{proof}
The proof uses similar procedures as in \cite[Theorem 1.3]{coclite2026comparison}. We present it here for completeness. 
Let $T > 0$ and $t \in [0, T]$. From the explicit Fourier representations~\eqref{eq:sol-sbpd-matrix-rep} for the state-based solution $\bm{u}_\delta$ and~\eqref{eq:fourier-sol-rep} for the classical Navier--Lam\'e solution $\bm{u}$, the difference field $\widehat{\bm{u}}_\delta(t, \bm{\xi}) - \widehat{\bm{u}}(t, \bm{\xi})$ decomposes in frequency space into three contributions:
\begin{align}\label{eq:app-diff-decomp}
\widehat{\bm{u}}_\delta(t, \bm{\xi}) - \widehat{\bm{u}}(t, \bm{\xi}) &= \Delta\mathbb{C}_{os,\delta}(t, \bm{\xi}) \widehat{\bm{u}}_0(\bm{\xi}) + \Delta\mathbb{S}_{in,\delta}(t, \bm{\xi}) \widehat{\bm{v}}_0(\bm{\xi}) \nonumber \\
&\quad + \frac{1}{\rho} \int_0^t \Delta\mathbb{S}_{in,\delta}(t-\tau, \bm{\xi}) \widehat{\bm{b}}(\tau, \bm{\xi}) \, d\tau,
\end{align}
where the difference solution operators $\Delta\mathbb{C}_{os,\delta}(t, \bm{\xi})$ and $\Delta\mathbb{S}_{in,\delta}(t, \bm{\xi})$ are defined by
\begin{align}
\Delta\mathbb{C}_{os,\delta}(t, \bm{\xi}) &:= \mathbb{C}^s_{os,\delta}(t, \bm{\xi}) - \mathbb{C}_{os}(t, \bm{\xi}), \label{eq:app-delta-cos} \\
\Delta\mathbb{S}_{in,\delta}(t, \bm{\xi}) &:= \mathbb{S}^s_{in,\delta}(t, \bm{\xi}) - \mathbb{S}_{in}(t, \bm{\xi}). \label{eq:app-delta-sin}
\end{align}
We use the decomposition~\eqref{eq:app-diff-decomp}, to estimate the $H^r(\mathbb{R}^d;\mathbb{R}^d)$ norm of $\bm{u}_\delta(t, \cdot) - \bm{u}(t, \cdot)$ as 
\begin{equation}\label{eq:app-three-term-bound}
\sup_{0 \le t \le T} \|\bm{u}_\delta(t) - \bm{u}(t)\|_{H^r(\mathbb{R}^d)} \le I_1(\delta) + I_2(\delta) + I_3(\delta),
\end{equation}
where after taking supremum over $t \in [0, T]$, and applying Minkowski's integral inequality, we obtain
\begin{align}
I_1(\delta) &:= \Big( \int_{\mathbb{R}^d} (1 + |\bm{\xi}|^2)^r \sup_{0 \le t \le T} \left| \Delta\mathbb{C}_{os,\delta}(t, \bm{\xi}) \widehat{\bm{u}}_0(\bm{\xi}) \right|^2 d\bm{\xi} \Big)^{1/2}, \label{eq:app-I1-def} \\
I_2(\delta) &:= \Big( \int_{\mathbb{R}^d} (1 + |\bm{\xi}|^2)^r  \sup_{0 \le t \le T}\left| \Delta\mathbb{S}_{in,\delta}(t, \bm{\xi}) \widehat{\bm{v}}_0(\bm{\xi}) \right|^2 d\bm{\xi} \Big)^{1/2}, \label{eq:app-I2-def} \\
I_3(\delta) &:= \frac{1}{\rho} \int_0^T \Big(  \int_{\mathbb{R}^d} (1 + |\bm{\xi}|^2)^r \sup_{\tau \le t \le T}\left| \Delta\mathbb{S}_{in,\delta}(t-\tau, \bm{\xi}) \widehat{\bm{b}}(\tau, \bm{\xi}) \right|^2 d\bm{\xi} \Big)^{1/2} d\tau. \label{eq:app-I3-def}
\end{align}
We show that each of these terms approaches $0$ as $\delta\to 0$. 

Recall that both the nonlocal solution operators~\eqref{eq:E-cos-sbpd-prop}--\eqref{eq:E-sin-sbpd-prop} and the classical solution operators~\eqref{eq:classical-E-cos}--\eqref{eq:classical-E-sin} are simultaneously diagonalized by the orthogonal projections $\mathbb{P}_\parallel(\hat{\bm{\xi}})$ and $\mathbb{P}_\perp(\hat{\bm{\xi}}) $. Consequently, the operator differences expand as
\begin{align}
\Delta\mathbb{C}_{os,\delta}(t, \bm{\xi}) &= \Big[ \cos\big(t \omega^s_{\parallel,\delta}(|\bm{\xi}|)\big) - \cos(\tilde{c}_{\parallel} t |\bm{\xi}|) \Big] \mathbb{P}_\parallel(\hat{\bm{\xi}}) \nonumber \\
&\quad + \left[ \cos\big(t \omega^s_{\perp,\delta}(|\bm{\xi}|)\big) - \cos(\tilde{c}_{\perp} t |\bm{\xi}|) \right] \mathbb{P}_\perp(\hat{\bm{\xi}}), \label{eq:app-delta-cos-proj} \\
\Delta\mathbb{S}_{in,\delta}(t, \bm{\xi}) &= \left[ \frac{\sin\big(t \omega^s_{\parallel,\delta}(|\bm{\xi}|)\big)}{\omega^s_{\parallel,\delta}(|\bm{\xi}|)} - \frac{\sin(\tilde{c}_{\parallel} t |\bm{\xi}|)}{\tilde{c}_{\parallel} |\bm{\xi}|} \right] \mathbb{P}_\parallel(\hat{\bm{\xi}}) \nonumber \\
&\quad + \left[ \frac{\sin\big(t \omega^s_{\perp,\delta}(|\bm{\xi}|)\big)}{\omega^s_{\perp,\delta}(|\bm{\xi}|)} - \frac{\sin(\tilde{c}_{\perp} t |\bm{\xi}|)}{\tilde{c}_{\perp} |\bm{\xi}|} \right] \mathbb{P}_\perp(\hat{\bm{\xi}}). \label{eq:app-delta-sin-proj}
\end{align}
 Now, since $\omega^s_{\parallel,\delta}(|\bm{\xi}|) = \sqrt{\mathcal{M}^s_{\parallel,\delta}(|\bm{\xi}|)/\rho}$ and $\omega^s_{\perp,\delta}(|\bm{\xi}|) = \sqrt{\mathcal{M}^s_{\perp,\delta}(|\bm{\xi}|)/\rho}$ for every fixed $\bm{\xi} \in \mathbb{R}^d \setminus \{\bm{0}\}$,  the eigenvalues of $\Delta\mathbb{C}_{os,\delta}(t, \bm{\xi})$ are bounded by 
\begin{align}
\sup_{0\le t\le T}|\cos\big(t \omega^s_{m,\delta}(|\bm{\xi}|)\big) - \cos(\tilde{c}_{m} t |\bm{\xi}|)| &\leq T|\omega^s_{m,\delta}(|\bm{\xi}|) - \tilde{c}_{m}  |\bm{\xi}||, \quad m\in \{\parallel, \perp\}. 
\end{align}
By Proposition~\ref{prop:vanishing-horizon-limit}, for every fixed $\bm{\xi} \in \mathbb{R}^d \setminus \{\bm{0}\}$, the right hand side quantities converge to $0$ as $\delta\to 0$. 
Thus, 
\[
\lim_{\delta\to 0}\sup_{0\le t\le T}\left| \Delta\mathbb{C}_{os,\delta}(t, \bm{\xi}) \widehat{\bm{u}}_0(\bm{\xi}) \right|^2 =0. 
\]
Since $(1 + |\bm{\xi}|^2)^r \sup_{0\le t\le T} \left| \Delta\mathbb{C}_{os,\delta}(t, \bm{\xi}) \widehat{\bm{u}}_0(\bm{\xi}) \right|^2 \leq 4 (1 + |\bm{\xi}|^2)^r\left|\widehat{\bm{u}}_0(\bm{\xi}) \right|^2 \in L^{1}(\mathbb{R}^{d}), $ we apply the Dominated Convergence Theorem to conclude that $I_1(\delta)\to 0$ as $\delta\to 0$.  
Similarly, using the global boundedness and Lipschitz continuity of $x\mapsto \frac{\sin x}{x}$, we can bound the eigenvalues of $\Delta\mathbb{S}_{in,\delta}(t, \bm{\xi})$ as 
\begin{align}
\sup_{0\le t\le T}\left|\frac{\sin\big(t \omega^s_{m,\delta}(|\bm{\xi}|)\big)}{\omega^s_{m,\delta}(|\bm{\xi}|)} - \frac{\sin(\tilde{c}_{m} t |\bm{\xi}|)}{\tilde{c}_{m} |\bm{\xi}|} \right| &\leq  2T\min\{1, T|\omega^s_{m,\delta}(|\bm{\xi}|) - \tilde{c}_{m}  |\bm{\xi}||\},   
\label{eq:eigen-sincparellel}
\end{align}
where, again, by Proposition~\ref{prop:vanishing-horizon-limit}
$
\lim_{\delta\to 0} \sup_{0\le t\le T}|\Delta\mathbb{S}_{in,\delta}(t, \bm{\xi})\widehat{\bm{v}}_0(\bm{\xi})|^2=0$, for every fixed $\bm{\xi} \in \mathbb{R}^d \setminus \{\bm{0}\}$. To pass to the limit in $I_2(\delta)$, we divide the integral into two regions as 
\[
I_2(\delta) \leq I_2^{low}(\delta) + I^{high}_2(\delta)
\]
where 
\[
I^{low}_2(\delta) =\Big( \int_{|\bm{\xi}|\leq 1} (1 + |\bm{\xi}|^2)^r  \sup_{0 \le t \le T} \left| \Delta\mathbb{S}_{in,\delta}(t, \bm{\xi}) \widehat{\bm{v}}_0(\bm{\xi}) \right|^2 d\bm{\xi} \Big)^{1/2}, 
\] and 
\[
I^{high}_2(\delta) =\Big( \int_{|\bm{\xi}|> 1} (1 + |\bm{\xi}|^2)^r  \sup_{0 \le t \le T} \left| \Delta\mathbb{S}_{in,\delta}(t, \bm{\xi}) \widehat{\bm{v}}_0(\bm{\xi}) \right|^2 d\bm{\xi} \Big)^{1/2}, 
\]
and find integrable bounds (independent of $\delta$) for the respective integrands. 

Using \eqref{eq:eigen-sincparellel}, we can bound the integrand for $I^{low}_2$  by 
$C(r)T^2\chi_{\{|\bm{\xi}|\leq 1\}}|\widehat{\bm{v}}_0(\bm{\xi})|^2, $ uniformly in $\delta$, 
which is in $L^{1}(\mathbb{R}^d)$.  Thus, by the Dominated Convergence Theorem, $I^{low}_2(\delta) \to 0$ as $\delta\to 0$. 

Also, to bound the integrand for $I_2^{high}(\delta)$, since $|\bm{\xi}|>1$, we use \eqref{high-freq-bound-forEV} for $\delta\in (0, 1)$ to obtain 
\begin{equation}
    \begin{aligned}
        &(1 + |\bm{\xi}|^2)^r \left| \Delta\mathbb{S}_{in,\delta}(t, \bm{\xi}) \widehat{\bm{v}}_0(\bm{\xi}) \right|^2\\
        &\leq \max_{m\in \{\parallel, \perp\}}\left( \frac{(1 + |\bm{\xi}|^2)^r}{(\omega^s_{m,\delta}(|\bm{\xi}|))^2} \left|\sin(t \omega^s_{m,\delta}(|\bm{\xi}|)) - \sin(t\tilde{c}_m|\bm{\xi}|)\frac{\omega^s_{m,\delta}(|\bm{\xi}|)}{\tilde{c}_m |\bm{\xi}|} \right|^2\left|\widehat{\bm{v}}_0(\bm{\xi}) \right|^2\right)\\
        &\leq 2\max_{m\in \{\parallel, \perp\}}\left( \frac{(1 + |\bm{\xi}|^2)^{s}}{(\omega^s_{m,\delta}(|\bm{\xi}|))^2} \left(1+\frac{|\omega^s_{m,\delta}(|\bm{\xi}|)|^2}{\tilde{c}_m^2 |\bm{\xi}|^2} \right)(1 + |\bm{\xi}|^2)^{r-s}\left|\widehat{\bm{v}}_0(\bm{\xi}) \right|^2\right)\\
        & \leq C  (1 + |\bm{\xi}|^2)^{r-s}\left|\widehat{\bm{v}}_0(\bm{\xi}) \right|^2, 
    \end{aligned} 
\end{equation}
 where the latter is in $L^{1}(\mathbb{R}^d)$, since $\bm{v}_0\in H^{r-s}(\mathbb{R}^d; \mathbb{R}^d)$. 
The proof of the convergence of $I_3(\delta)$ follows an identical procedure as that of $I_2(\delta)$. 

Similarly, differentiating~\eqref{eq:sol-sbpd-matrix-rep} and~\eqref{eq:fourier-sol-rep} in time replaces $(\Delta\mathbb{C}_{os,\delta}, \Delta\mathbb{S}_{in,\delta})$ in~\eqref{eq:app-diff-decomp} by $(\Delta\dot{\mathbb{C}}_{os,\delta}, \Delta\mathbb{C}_{os,\delta})$, where 
\[
\Delta\dot{\mathbb{C}}_{os,\delta}(t, \bm{\xi}) := -\sum_{m \in \{\parallel, \perp\}} \big[\omega^s_{m,\delta}(|\bm{\xi}|)\sin(t\omega^s_{m,\delta}(|\bm{\xi}|)) - \tilde{c}_m|\bm{\xi}|\sin(\tilde{c}_m t|\bm{\xi}|)\big]\mathbb{P}_m(\hat{\bm{\xi}}).
\] 
For each $\bm{\xi} \neq \bm{0}$, Proposition~\ref{prop:vanishing-horizon-limit} gives 
\[
\sup_{0 \le t \le T}|\Delta\dot{\mathbb{C}}_{os,\delta}(t, \bm{\xi})| \le \max_m(1 + \tilde{c}_m T|\bm{\xi}|)|\omega^s_{m,\delta}(|\bm{\xi}|) - \tilde{c}_m|\bm{\xi}|| \to 0
\] 
and $\sup_{0 \le t \le T}|\Delta\mathbb{C}_{os,\delta}(t, \bm{\xi})| \to 0$ as $\delta \to 0$. Moreover, for $\delta \in (0, 1)$,~\eqref{high-freq-bound-forEV}--\eqref{eq:quadgrowth} yield $(\omega^s_{m,\delta}(|\bm{\xi}|))^2 \le C(1 + |\bm{\xi}|^2)$ on $\mathbb{R}^d$, giving $L^1(\mathbb{R}^d)$-bound 
\[
\sup_{0 \le t \le T}(1 + |\bm{\xi}|^2)^{r-1}|\Delta\dot{\mathbb{C}}_{os,\delta}(t, \bm{\xi})\widehat{\bm{u}}_0(\bm{\xi})|^2 \le \widetilde{C}(1 + |\bm{\xi}|^2)^r|\widehat{\bm{u}}_0(\bm{\xi})|^2
\] 
for the $\widehat{\bm{u}}_0$ term, while $\|\Delta\mathbb{C}_{os,\delta}\| \le 2$ and $(1 + |\bm{\xi}|^2)^{r-1} \le (1 + |\bm{\xi}|^2)^{r-s}$ provide $L^1(\mathbb{R}^d)$-bounds for the $\widehat{\bm{v}}_0$ and $\widehat{\bm{b}}$ terms; the Dominated Convergence Theorem then yields $\sup_{0 \le t \le T}\|\partial_t\bm{u}_\delta(t) - \partial_t\bm{u}(t)\|_{H^{r-1}(\mathbb{R}^d)} \to 0$.
\end{proof}

\appendix
\section{Properties of the Shape Functions} \label{sec:appendix-shape-functions}
In this appendix, we establish analytical and  asymptotic properties of the dimensionless shape functions $\mathcal{I}_A(\eta)$ and $\mathcal{I}_B(\eta)$ defined in~\eqref{eq:IA-def}--\eqref{eq:IB-def}. 

Recall from~\eqref{eq:IA-def}--\eqref{eq:IB-def} that for a dimensionless bond ratio $\eta = |\bm{y}|/\delta \in (0, 2)$, the shape functions $\mathcal{I}_A(\eta)$ and $\mathcal{I}_B(\eta)$ are defined over the scaled lens-shaped domain $\tilde{\Omega}_\eta(\hat{\bm{y}}) := B_{1/\eta}(\bm{0}) \cap B_{1/\eta}(-\hat{\bm{y}})$. We used the affine shift 
\begin{equation}\label{eq:app-affine-shift}
\bm{u} = \bm{v} + \frac{1}{2}\hat{\bm{y}}, 
\end{equation}
to transform the integration domain into a lens $D_\eta$ strictly symmetric about the origin:
\begin{equation}\label{eq:app-lens-domain-def}
D_\eta := B_{1/\eta}\left(\tfrac{1}{2}\hat{\bm{y}}\right) \cap B_{1/\eta}\left(-\tfrac{1}{2}\hat{\bm{y}}\right) = \left\{ \bm{u} \in \mathbb{R}^d : \left| \bm{u} \pm \frac{1}{2}\hat{\bm{y}} \right| < \frac{1}{\eta} \right\}.
\end{equation}
The lens $D_\eta$ is non-empty if and only if $2/\eta > 1 \iff \eta < 2$; for $\eta \ge 2$, $D_\eta = \emptyset$, establishing the compact support of $\mathcal{I}_A$ and $\mathcal{I}_B$ on $[0, 2]$.

The coordinates are also transformed to  $u_\parallel := \bm{u} \cdot \hat{\bm{y}} = v_\parallel + 1/2$, while the transverse coordinate field remains unchanged: $\bm{u}_\perp = \bm{v}_\perp$. Defining the centered, even kernel
\begin{equation}\label{eq:app-H-kernel-def}
H(\bm{u}) := \left( \left( |\bm{u}|^2 + \frac{1}{4} \right)^2 - u_\parallel^2 \right)^{-\frac{d+2s}{2}},
\end{equation}
and the numerator polynomials $g_A(\bm{u}) := \frac{|\bm{u}_\perp|^2}{d-1}$ and $g_B(\bm{u}) := u_\parallel^2 - \frac{1}{4} - \frac{|\bm{u}_\perp|^2}{d-1}$, the shape functions simplify directly to the centered representations
\begin{equation}\label{eq:app-IA-IB-centered}
\mathcal{I}_A(\eta) = \int_{D_\eta} g_A(\bm{u}) H(\bm{u}) \, d\bm{u}, \qquad \mathcal{I}_B(\eta) = \int_{D_\eta} g_B(\bm{u}) H(\bm{u}) \, d\bm{u}.
\end{equation}
Because $g_A(\bm{u}) > 0$ almost everywhere, $\mathcal{I}_A(\eta) > 0$ for all $\eta \in (0, 2)$.

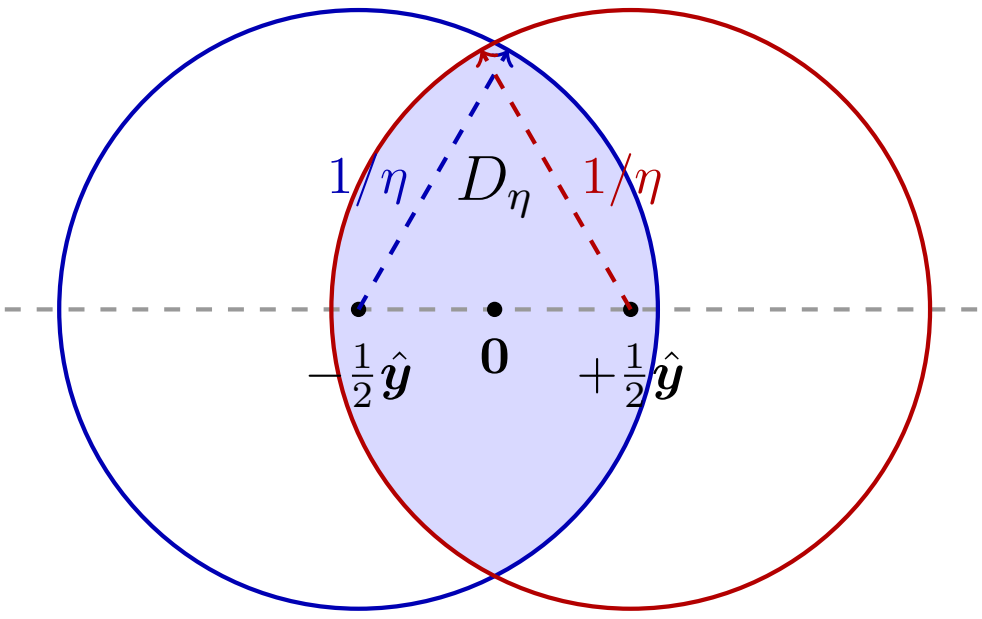
\begin{figure}[htbp]
  \centering
  \begin{tikzpicture}[scale=1.8]
    \coordinate (Origin) at (0,0);
    \coordinate (PoleLeft) at (-0.5,0);
    \coordinate (PoleRight) at (0.5,0);
    \def\R{1.1}

    \begin{scope}
      \clip (PoleLeft) circle (\R);
      \fill[blue!15] (PoleRight) circle (\R);
    \end{scope}

    \draw[dashed, gray!80, thick] (-1.8,0) -- (1.8,0);

    \draw[blue!70!black, thick] (PoleLeft) circle (\R);
    \draw[red!70!black, thick] (PoleRight) circle (\R);

    \fill (Origin) circle (0.8pt) node[below=2pt] {\textbf{0}};
    \fill (PoleLeft) circle (0.8pt) node[below=3pt] {$-\frac{1}{2}\hat{\bm{y}}$};
    \fill (PoleRight) circle (0.8pt) node[below=3pt] {$+\frac{1}{2}\hat{\bm{y}}$};
    
    \node at (0,0.45) {\large $D_{\eta}$};

    \draw[->, dashed, blue!70!black, thick] (PoleLeft) -- ++(60:\R) 
      node[midway, left=1pt] {$1/\eta$};
    
    \draw[->, dashed, red!70!black, thick] (PoleRight) -- ++(120:\R) 
      node[midway, right=1pt] {$1/\eta$};
  \end{tikzpicture}
  \caption{Planar cross-section of the symmetric lens domain $D_{\eta}$ in the centered coordinate frame $\bm{u}$. The domain is formed by the intersection of two balls of radius $1/\eta$ centered at the singular poles $\pm\frac{1}{2}\hat{\bm{y}}$. At the critical transition $\eta = 1$, the boundary $\partial D_\eta$ touches the poles.}
  \label{fig:lens_domain}
\end{figure}

The qualitative behavior of $\mathcal{I}_A(\eta)$ and $\mathcal{I}_B(\eta)$ depends fundamentally on the relative position of the singular poles $\pm \frac{1}{2}\hat{\bm{y}}$ and the lens boundary $\partial D_\eta$. When $\eta < 1$, the radius $1/\eta > 1$, and both poles lie strictly inside $D_\eta$. As $\eta \to 1$, the boundary $\partial D_\eta$ passes through the singular poles. When $\eta > 1$, the radius $1/\eta < 1$, and both poles lie strictly outside $D_\eta$ (see Figure~\ref{fig:lens_domain}).

For $s \in [1/2, 1)$, the integrand $g_B(\bm{u})H(\bm{u})$ possesses non-integrable local singularities at the poles $\pm \frac{1}{2}\hat{\bm{y}}$. The following theorem, which is Lemma \ref{lem:shape-function-properties} item \text{(iii)},  provides a complete characterization of $\mathcal{I}_B(\eta)$ on both sides of the critical transition $\eta = 1$.
We begin with the following lemma. 
\begin{lemma}\label{spherical-cap-computation}
    For any $\mu\in \mathbb{R}$, the spherical cap integral of the first coordinate $\omega_1 = \bm{\omega}\cdot\bm{e}_1$ is given in closed form by
\begin{equation}\label{eq:alt-Phi-cap}
\Phi(\mu) := \int_{\{\bm{\omega} \in \mathbb{S}^{d-1} : \, \omega_1 < \mu\}} \omega_1 \, d\sigma(\bm{\omega}) = 
\begin{cases}
-|B_1^{d-1}|\big(1 - \mu^2\big)^{\frac{d-1}{2}} & \text{if } |\mu| < 1, \\[4pt]
0 & \text{if } |\mu| \ge 1.
\end{cases}
\end{equation}
\end{lemma}
\begin{proof}
  If $\mu \le -1$ the cap is empty, so $\Phi(\mu) = 0$; if $\mu \ge 1$ the cap is the full sphere $\mathbb{S}^{d-1}$, so $\Phi(\mu) = \int_{\mathbb{S}^{d-1}} \omega_1\,d\sigma(\bm{\omega}) = 0$ by odd symmetry $\bm{\omega} \mapsto -\bm{\omega}$. For $|\mu| < 1$ and $d = 1$, $\mathbb{S}^0 = \{-1, 1\}$ with counting measure, so $\{\omega_1 < \mu\} = \{-1\}$ and $\Phi(\mu) = -1$.
 For $|\mu| < 1$, $d \geq 2$, we parametrize the spherical cap $\{\bm{\omega} \in \mathbb{S}^{d-1} : \omega_1 < \mu\}$ via
\[
\bm{\Psi}(t, \bm{\eta}) = \Big(t,\, \sqrt{1 - t^2}\,\bm{\eta}\Big), \qquad (t, \bm{\eta}) \in (-1, \mu) \times \mathbb{S}^{d-2}. 
\]
Then  the induced surface measure is 
\[
d\sigma\big(\bm{\Psi}(t, \bm{\eta})\big) = \sqrt{\det\!\big((D\bm{\Psi})^{\mathsf{T}} D\bm{\Psi}\big)}\,dt\,d\sigma_{\mathbb{S}^{d-2}}(\bm{\eta}) = (1 - t^2)^{\frac{d-3}{2}}\,dt\,d\sigma_{\mathbb{S}^{d-2}}(\bm{\eta}).
\]
Integrating over $(-1, \mu) \times \mathbb{S}^{d-2}$ and using $|\mathbb{S}^{d-2}| = (d - 1)|B_1^{d-1}|$ together with the change of variables $u = 1 - t^2$ yields
\begin{equation*}
\begin{aligned}
\Phi(\mu)
&= \int_{-1}^{\mu} \int_{\mathbb{S}^{d-2}} t\,(1 - t^2)^{\frac{d-3}{2}}\,d\sigma_{\mathbb{S}^{d-2}}(\bm{\eta})\,dt\\
&= -\frac{|\mathbb{S}^{d-2}|}{2} \int_{0}^{1 - \mu^2} u^{\frac{d-3}{2}}\,du
= -|B_1^{d-1}|\big(1 - \mu^2\big)^{\frac{d-1}{2}},
\end{aligned}
\end{equation*}
which proves~\eqref{eq:alt-Phi-cap}.
\end{proof}
\begin{theorem}\label{IB behavior}
Let $d \ge 2$ and $s \in [1/2, 1)$. For $\eta \in (0, 2) \setminus \{1\}$, the integral $\mathcal{I}_B(\eta)$ exists, in the {\it p.v.} sense for $\eta \in (0,1)$, as an $L^1$ integral for $\eta \in (1,2)$. As $\eta \to 1$, it diverges to $-\infty$ with the asymptotic expansion:
\begin{equation}\label{eq:IB-asymp-unified}
\mathcal{I}_B(\eta) = 
\begin{cases}
-C(d,s) \, |1-\eta|^{1-2s} + r_{B}(\eta) & \text{if } s \in (1/2, 1), \\[4pt]
C(d,s) \, \ln\!\left(|1-\eta|\right) + r_{B}(\eta) & \text{if } s = 1/2,
\end{cases}
\end{equation}
where $\displaystyle \sup_{\eta \in (2/3, 4/3) \setminus \{1\}} |r_B(\eta)| < \infty$. 
\end{theorem}
\begin{proof}
By making the change of variables, $\bm{u} \mapsto -\bm{u}$, the contributions from both poles ($\pm \frac{1}{2}\hat{\bm{y}}$) of the integrand $g_B(\bm{u}) H(\bm{u})$ to $\mathcal{I}_B(\eta)$ are identical. Thus it suffices to evaluate the singular contribution in a neighborhood of $\bm{u}_0 = \frac{1}{2}\hat{\bm{y}}$, say over a ball of radius $1/2$. By a simple rotational change of variables, we may assume without loss of generality that $\hat{\bm{y}} = \bm{e}_1 = (1, 0, \dots, 0)^\top$, the unit vector in the $x_1$-direction, so that $\bm{u}_0 := \frac{1}{2}\bm{e}_1$ and any vector $\bm{u} \in \mathbb{R}^d$ writes as $\bm{u} = (u_1, \bm{u}')^\top$ with $u_1 = \bm{u}\cdot\bm{e}_1 \in \mathbb{R}$ and $\bm{u}' = (u_2, \dots, u_d)^\top \in \mathbb{R}^{d-1}$

On $B_{1/2}(\bm{u}_0) \setminus \{\bm{u}_0\}$, set $\bm{\rho} := \bm{u} - \bm{u}_0 = (\rho_1, \bm{\rho}')^\top = r\bm{\omega}$ with $r := |\bm{\rho}| \in (0, 1/2)$, $\bm{\omega} = (\omega_1, \bm{\omega}')^\top \in \mathbb{S}^{d-1}$, and $\rho_1 = \bm{\rho}\cdot\bm{e}_1 = r\omega_1$. For all $\bm{\rho} \in B_{1/2}(\bm{0})$, the distance to the opposite pole satisfies $|\bm{\rho} + \hat{\bm{y}}| \ge 1 - r \ge 1/2 > 0$. It then follows that  the function  $\bm{\rho}\mapsto |\bm{\rho} + \hat{\bm{y}}|^{-(d+2s)}$ is smooth on $B_{1/2}(\bm{0})$ and satisfies $|\bm{\rho} + \hat{\bm{y}}|^{-(d+2s)} = 1 + \tilde{h}(\bm{\rho})$ with $|\tilde{h}(\bm{\rho})| \le C_0 r$.   Meanwhile, expanding $u_1^2 - \frac{1}{4} = (\frac{1}{2} + \rho_1)^2 - \frac{1}{4} = \rho_1 + \rho_1^2$ gives $g_B(\bm{u}_0 + \bm{\rho}) = \rho_1 + q(\bm{\rho})r^2$, where $q(\bm{\rho}) := \frac{\rho_1^2}{r^2} - \frac{|\bm{\rho}'|^2}{(d-1)r^2}$ satisfies $|q(\bm{\rho})| \le 2$ (using the convention $|\bm{u}'|^2/(d-1) = 0$ for $d = 1$). Multiplying the two expansions yields
\[
g_B(\bm{u}_0 + \bm{\rho}) H(\bm{u}_0 + \bm{\rho}) = \rho_1 r^{-(d+2s)} + R_B(\bm{\rho}), 
\]
where, since $|\rho_1| \le r$ and $|\tilde{h}(\bm{\rho})| \le C_0 r$, the combined remaining term satisfies  
\[
|R_B(\bm{\rho})| :=| \Big(\rho_1\tilde{h}(\bm{\rho}) + q(\bm{\rho})r^2\big(1 + \tilde{h}(\bm{\rho})\big)\Big)r^{-(d+2s)}| \leq C_B' r^{2-d-2s},
\]
for  $\bm{\rho}\in B_{1/2}(\bm{0}) \setminus \{\bm{0}\}$. 
Since $s < 1$, the integral $\int_{B_{1/2}(\bm{0})} |R_B(\bm{\rho})|\,d\bm{\rho} < \infty$, and the integral over $D_\eta\cap B_{1/2}(\bm{u}_0)$ is bounded uniformly for all $\eta \in (0, 2)$. 
What remains is to analyze the singularity of the integral of the leading term $\rho_1 r^{-(d+2s)} $ over $D_\eta\cap B_{1/2}(\bm{u}_0)$ as $\eta\to 1.$  We first find a parametrization of $D_\eta\cap B_{1/2}(\bm{u}_0)$. 

Our interest is when $\eta$ is close to 1. Fix $\eta \in (2/3, 4/3)\setminus\{1\}$. 
For any radius $r \in (0, 1/2)$, a point $\bm{u} = \bm{u}_0 + r\bm{\omega}$ automatically satisfies $|\bm{u} - \bm{u}_0| = r < 1/2 < 1/\eta$, so it belongs to $D_\eta$ if and only if
\[
|\bm{u} + \bm{u}_0|^2 = |r\bm{\omega} + \bm{e}_1|^2 = r^2 + 2r\omega_1 + 1 < 1/{\eta^2}. 
\]
The latter, in turn, is satisfied if and only if
$\omega_1 < \mu_\eta(r) := \frac{\eta^{-2} - 1 - r^2}{2r}.$ That is, 
\[
D_\eta \cap B_{1/2}(\bm{u}_0) = \{r \bm{\omega} + \bm{u}_0: r\in (0, 1/2) \text{ and } \omega_1 < \mu_\eta(r) \}. 
\]
Now by direct calculation we have factorization
\begin{equation}\label{eq:alt-mu-factor}
1 - \mu_\eta(r)^2 = \frac{4r^2 - (r^2 + 1 - \eta^{-2})^2}{4r^2} 
= \left(1 - \frac{\tau_\eta^2}{r^2}\right)\left(\frac{M_\eta^2 - r^2}{4}\right),
\end{equation}
where 
$
\tau_\eta :=  \frac{|1-\eta|}{\eta} > 0$ and  $M_\eta := 1/\eta + 1.$ 
Since $M_\eta > 1 > 1/2 > r$, the second factor is always positive on $(0, 1/2)$. Hence $|\mu_\eta(r)| \ge 1$ for $0 < r \le \tau_\eta$, whereas $|\mu_\eta(r)| < 1$ for $\tau_\eta < r < 1/2$.

Passing to spherical coordinates $\rho_1 r^{-(d+2s)}\,d\bm{\rho} = \omega_1 r^{-2s}\,d\sigma(\bm{\omega})\,dr$ to integrate over $\bm{\omega} \in \mathbb{S}^{d-1}$ first, we obtain for any $\varepsilon \in (0, \min\{1/2, \tau_\eta\})$:
\begin{equation}\label{eq:alt-shell-int}
\int_{((D_\eta-\bm{u}_0) \cap B_{1/2}(\bm{0})) \setminus B_\varepsilon(\bm{0})} \rho_1 r^{-(d+2s)} \, d\bm{\rho} = \int_\varepsilon^{1/2} r^{-2s} \Phi\big(\mu_\eta(r)\big) \, dr, 
\end{equation}
where $\Phi$ is as given in Lemma~\ref{spherical-cap-computation} in \eqref{eq:alt-Phi-cap}. Now by Lemma \ref{spherical-cap-computation} $\Phi(\mu_\eta(r)) = 0$ for all $r \in (0, \tau_\eta]$ since $|\mu_\eta(r)|\geq 1$ ($\mu_\eta(r) \geq 1$, if $\eta\in (0, 1)$ and $\mu_\eta(r)\leq -1$, if $\eta\in (1, 2)$). 
Consequently, for \emph{both} $\eta \in (2/3, 1)$ and $\eta\in (1, 4/3)$ (where $0 < \tau_\eta < 1/2$), letting $\varepsilon \to 0^+$ in~\eqref{eq:alt-shell-int} and substituting~\eqref{eq:alt-Phi-cap}--\eqref{eq:alt-mu-factor} reduces the leading integral to the identical 1D formula
\begin{equation}\label{eq:alt-1D-master}
\text{I}^{\mathrm{lead}}(\eta) := -|B_1^{d-1}| \int_{\tau_\eta}^{1/2} r^{-2s} \left(1 - \frac{\tau_\eta^2}{r^2}\right)^{\frac{d-1}{2}} \psi_\eta(r) \, dr, 
\end{equation}
where $\psi_\eta(r) := \big(\frac{M_\eta^2 - r^2}{4}\big)^{\frac{d-1}{2}}$.
Note also that on the outer region $D_\eta \setminus (B_{1/2}(\bm{u}_0)
\cup B_{1/2}(-\bm{u}_0))$, the distances to both poles are at least $1/2$,
so $|g_B H|$ is bounded (uniformly in  $\eta$) by an $L^1(\mathbb{R}^d)$ function
and its integral is $O(1)$ uniformly for $\eta \in (0, 2)$. Since $\psi_\eta(r)$
is smooth on $[2/3, 4/3] \times [0, 1/2]$ with $\psi_1(0) = 1$, Taylor’s theorem
gives $|\psi_\eta(r) - 1| \le C(|1-\eta| + r^2)$. Now, since  
\[
\int_{\tau_\eta}^{1/2} r^{-2s}\big(|1-\eta| + r^2\big)\,dr
\le C|1-\eta|\tau_\eta^{1-2s} + C\int_0^{1/2} r^{2-2s}\,dr = \mathcal{O}(1)
\]
uniformly on $(2/3, 4/3)\setminus\{1\}$ for all $s \in [1/2, 1)$ (using
$|1-\eta|\ln(1/\tau_\eta) = \mathcal{O}(1)$ when $s = 1/2$), replacing
$\psi_\eta(r)$ by $1$ in~\eqref{eq:alt-1D-master} changes $\text{I}^{\mathrm{lead}}(\eta)$
by $\mathcal{O}(1)$. Substituting $t = \tau_\eta / r$ then gives
\begin{equation}\label{eq:alt-t-sub}
\int_{\tau_\eta}^{1/2} r^{-2s} \left(1 - \frac{\tau_\eta^2}{r^2}\right)^{\frac{d-
1}{2}} dr
= \tau_\eta^{1-2s} \int_{2\tau_\eta}^1 t^{2s-2} (1 - t^2)^{\frac{d-1}{2}} \, dt.
\end{equation}
If $s \in (1/2, 1)$, then $I_0 := \int_0^1 t^{2s-2}(1-t^2)^{\frac{d-1}{2}}\,dt < \infty$,
the tail $\tau_\eta^{1-2s}\int_0^{2\tau_\eta} t^{2s-2}(1-t^2)^{\frac{d-
1}{2}}\,dt$ is $O(1)$,
and 
\[\tau_\eta^{1-2s} = \eta^{2s-1}|1-\eta|^{1-2s} = |1-\eta|^{1-2s} + \mathcal{O}(|1-
\eta|^{2-2s}).\]
Substituting this into~\eqref{eq:alt-1D-master} and multiplying by $2$ to account for
both symmetric poles $\pm\bm{u}_0$ yields~\eqref{eq:IB-asymp-unified} with
$C(d, s) = 2|B_1^{d-1}| I_0 > 0$.

If $s = 1/2$, then~\eqref{eq:alt-t-sub} gives \[
\int_{2\tau_\eta}^1 \frac{(1 - t^2)^{\frac{d-1}{2}}}{t} \, dt
= \int_{2\tau_\eta}^1 \frac{dt}{t} - \int_{2\tau_\eta}^1 \frac{1 - (1 - t^2)^{\frac{d-
1}{2}}}{t} \, dt
= -\ln|1-\eta| + \mathcal{O}(1),
\]
since $\ln\tau_\eta = \ln|1-\eta| - \ln\eta = \ln|1-\eta| + \mathcal{O}(|1-\eta|)$. Substituting this into~\eqref{eq:alt-1D-master} and multiplying by $2$ for the two
poles $\pm\bm{u}_0$ yields~\eqref{eq:IB-asymp-unified} with $C(d, 1/2) = 2|B_1^{d-1}| > 0$.  
\end{proof}

\begin{remark}
For $\eta \in (0, 2/3]$, we have $1/\eta \ge 3/2$, so $B_{1/4}(\pm\bm{u}_0) \subset D_\eta$;
on $B_{1/4}(\bm{u}_0)$, the odd leading term $\rho_1 r^{-(d+2s)}$ integrates to $0$ in
the principal value sense  while $R_B \in L^1(B_{1/4}(\bm{0}))$, and on
$D_\eta \setminus (B_{1/4}(\bm{u}_0) \cup B_{1/4}(-\bm{u}_0))$ we have $|g_B H| \in L^1$
globally. This proves that  $\sup_{\eta \in (0, 2/3]} |\mathcal{I}_B(\eta)| < \infty$ and existence of
$\lim_{\eta \to 0^+} \mathcal{I}_B(\eta)$ for all $s \in (0, 1)$. For $\eta \in [4/3, 2)$,
the parallelogram identity $|\bm{u}|^2 + \frac{1}{4} = \frac{1}{2}(|\bm{u}+\bm{u}_0|^2
+ |\bm{u}-\bm{u}_0|^2) < \eta^{-2}$ implies $D_\eta \subset B_{\sqrt{\eta^{-2}-
1/4}}(\bm{0})$,
so $|D_\eta| \to 0$ as $\eta \to 2^-$. Moreover, every $\bm{u} \in D_\eta$ satisfies
$|\bm{u} \mp \bm{u}_0| \ge 1 - |\bm{u} \pm \bm{u}_0| > 1/4$, so $|g_A H|$ and $|g_B H|$ are
uniformly bounded on $D_{4/3}$, confirming $\sup_{\eta \in [4/3, 2)} |\mathcal{I}_B(\eta)| < \infty$
and $\lim_{\eta \to 2^-} \mathcal{I}_A(\eta) = \lim_{\eta \to 2^-} \mathcal{I}_B(\eta) = 0$.
\end{remark} 

\begin{lemma}\label{lem:A-perp-zero}
Let $d \ge 2$ and $s \in (0, 1)$. For every $\zeta \geq 0$, the dimensionless state-based integrals in~\eqref{eq:forAandB} satisfy
\begin{equation}\label{eq:A-perp-identically-zero}
\mathcal{A}_\perp(\zeta) = \int_{B_2(\bm{0})} a_\perp(\bm{z}) \big(1 - \cos(\zeta z_1)\big) \, d\bm{z} = 0,
\end{equation}
and
\begin{equation}\label{eq:A-parallel-nonpositive}
\mathcal{A}_\parallel(\zeta) = -\frac{1}{2}\left( \int_{B_1(\bm{0})} |\bm{w}|^{-d-2s} w_1 \sin(\zeta w_1) \, d\bm{w} \right)^2 \le 0.
\end{equation}
In particular, $\mathcal{R}_\parallel(\zeta) \le 0$ for all $\zeta > 0$.
\end{lemma}

\begin{proof}
Recall from \eqref{eq:forAandB} that $\mathcal{A}_\perp(\zeta)$ and $\mathcal{A}_\parallel(\zeta)$ are defined in terms of $a_\perp$ and $a_\parallel$, respectively, which in turn uses $\mathcal{I}_A$ and $\mathcal{I}_B$ which are defined in the principal value sense. 
To treat the integrable ($s \in (0, 1/2)$) and principal-value ($s \in [1/2, 1)$) regimes simultaneously, fix $\varepsilon \in (0, 1/8)$ and define the punctured unit ball $A_\varepsilon := B_1(\bm{0}) \setminus \overline{B_\varepsilon(\bm{0})}$. For $\bm{z} \in B_2(\bm{0}) \setminus \{\bm{0}\}$, set $\Omega_{1,\varepsilon}(\bm{z}) := A_\varepsilon \cap (A_\varepsilon - \bm{z}) = \{\bm{w} \in \mathbb{R}^d : \bm{w} \in A_\varepsilon \text{ and } \bm{w}+\bm{z} \in A_\varepsilon\}$. Under the rescaling $\bm{w} = |\bm{z}|\bm{v}$ with $\eta := |\bm{z}| \in (0, 2)$ and $\tilde{\varepsilon} := \varepsilon/\eta$, the domain $\Omega_{1,\varepsilon}(\bm{z})$ corresponds to the symmetrically punctured lens $\tilde{\Omega}_{\eta,\tilde{\varepsilon}}(\hat{\bm{z}}) := \tilde{\Omega}_\eta(\hat{\bm{z}}) \setminus \big(\overline{B_{\tilde{\varepsilon}}(\bm{0})} \cup \overline{B_{\tilde{\varepsilon}}(-\hat{\bm{z}})}\big)$.

Completing $\bm{n}_1 := \hat{\bm{z}}$ to an orthonormal basis $\{\bm{n}_1, \bm{n}_2, \dots, \bm{n}_d\}$ of $\mathbb{R}^d$ and writing $\bm{v} = v_\parallel \hat{\bm{z}} + \sum_{k=2}^d \tilde{v}_k \bm{n}_k$ (so $|\bm{v}_\perp|^2 = \sum_{k=2}^d \tilde{v}_k^2$), by appropriate change of variables (which involves reflection and rotation) on  $\tilde{\Omega}_{\eta,\tilde{\varepsilon}}(\hat{\bm{z}})$ in $(\tilde{v}_2, \dots, \tilde{v}_d)$ we obtain 
\[
\int_{\tilde{\Omega}_{\eta,\tilde{\varepsilon}}(\hat{\bm{z}})} \frac{\bm{v} \otimes (\bm{v}+\hat{\bm{z}})}{|\bm{v}|^{d+2s}|\bm{v}+\hat{\bm{z}}|^{d+2s}} \, d\bm{v}
= \mathcal{I}_{A,\tilde{\varepsilon}}(\eta) \mathbb{I} + \mathcal{I}_{B,\tilde{\varepsilon}}(\eta) (\hat{\bm{z}}\otimes\hat{\bm{z}}),
\]
where $\mathcal{I}_{A,\tilde{\varepsilon}}(\eta)$ and $\mathcal{I}_{B,\tilde{\varepsilon}}(\eta)$ are defined by the integrals in~\eqref{eq:IA-def}--\eqref{eq:IB-def} over $\tilde{\Omega}_{\eta,\tilde{\varepsilon}}(\hat{\bm{z}})$. In the above the cross terms vanish since we are integrating an odd function over the symmetric domain $\tilde{\Omega}_{\eta,\tilde{\varepsilon}}(\hat{\bm{z}})$ in $(\tilde{v}_2, \dots, \tilde{v}_d)$. 
Taking the Frobenius inner product of both sides with $\frac{1}{2(d-1)}|\bm{z}|^{2-d-4s}(\mathbb{I} - \bm{e}_1\otimes\bm{e}_1)$ and rescaling $\bm{w} = |\bm{z}|\bm{v}$, we obtain
\begin{equation}\label{eq:a-perp-eps-rep}
a_{\perp,\varepsilon}(\bm{z}) = \frac{1}{2(d-1)} \sum_{j=2}^d \int_{\Omega_{1,\varepsilon}(\bm{z})} \frac{w_j (w_j + z_j)}{|\bm{w}|^{d+2s}|\bm{w}+\bm{z}|^{d+2s}} \, d\bm{w},
\end{equation}
where
\[
a_{\perp,\varepsilon}(\bm{z}) := \frac{1}{2}|\bm{z}|^{2-d-4s}\left( \mathcal{I}_{A,\varepsilon/|\bm{z}|}(|\bm{z}|) + \frac{1 - \hat{z}_1^2}{d-1}\mathcal{I}_{B,\varepsilon/|\bm{z}|}(|\bm{z}|) \right).
\]
By definition of the principal value, $\lim_{\varepsilon \to 0^+} a_{\perp,\varepsilon}(\bm{z}) = a_\perp(\bm{z})$ for all $\bm{z} \in B_2(\bm{0}) \setminus \big(\{\bm{0}\} \cup \partial B_1(\bm{0})\big)$. Moreover, $a_{\perp,\varepsilon}$ admits an $\varepsilon$-independent majorant. On the one hand, applying Cauchy--Schwarz to each term in~\eqref{eq:a-perp-eps-rep} and using $\Omega_{1,\varepsilon}(\bm{z}) \subset A_\varepsilon$ together with the translation $\bm{u} = \bm{w}+\bm{z} \in A_\varepsilon$ gives, whenever $|\bm{z}| \le 4\varepsilon$,
\[
|a_{\perp,\varepsilon}(\bm{z})| \le \frac{1}{2(d-1)}\int_{A_\varepsilon} |\bm{w}|^{2-2d-4s}\,d\bm{w} \le C \varepsilon^{2-d-4s} \le C' |\bm{z}|^{2-d-4s},
\]
since $2 - d - 4s < 0$ for $d \ge 2$ and $s > 0$. On the other hand, if $|\bm{z}| > 4\varepsilon$ (so $\tilde{\varepsilon} = \varepsilon/|\bm{z}| < 1/4$), we have $0 \le \mathcal{I}_{A,\tilde{\varepsilon}}(|\bm{z}|) \le \mathcal{I}_A(|\bm{z}|) \le C_A$ and $|\mathcal{I}_{B,\tilde{\varepsilon}}(|\bm{z}|)| \le C\big(1 + \mathcal{S}_s(|\bm{z}|)\big)$ uniformly in $\varepsilon$ because the spherical-cap factor $\Phi$ in~\eqref{eq:alt-Phi-cap} and~\eqref{eq:alt-shell-int} has constant nonpositive sign. Since $1 - \cos(\zeta z_1) \le \frac{1}{2}\zeta^2 |\bm{z}|^2$ and $|\bm{z}|^{4-d-4s}\big(1 + \mathcal{S}_s(|\bm{z}|)\big) \in L^1(B_2(\bm{0}))$, the Dominated Convergence Theorem yields
\begin{equation}\label{eq:A-perp-dct}
\mathcal{A}_\perp(\zeta) = \lim_{\varepsilon \to 0^+} \int_{B_2(\bm{0})} a_{\perp,\varepsilon}(\bm{z}) \big(1 - \cos(\zeta z_1)\big) \, d\bm{z}.
\end{equation}

Now fix $\varepsilon \in (0, 1/8)$. Observe that $(\bm{z}, \bm{w})$ satisfies $\bm{z} \in B_2(\bm{0})$ and $\bm{w} \in \Omega_{1,\varepsilon}(\bm{z})$ if and only if $\bm{w} \in A_\varepsilon$ and $\bm{u} := \bm{w} + \bm{z} \in A_\varepsilon$. Because $|\bm{w}|^{-d-2s}|\bm{u}|^{-d-2s}$ is bounded on $A_\varepsilon \times A_\varepsilon$, we may substitute $\bm{z} = \bm{u} - \bm{w}$ ($d\bm{z} = d\bm{u}$) and apply Fubini's theorem to obtain
\begin{align*}
&\int_{B_2(\bm{0})} a_{\perp,\varepsilon}(\bm{z}) \big(1 - \cos(\zeta z_1)\big) \, d\bm{z} \\
&= \frac{1}{2(d-1)} \sum_{j=2}^d \int_{A_\varepsilon}\int_{A_\varepsilon} \frac{w_j u_j}{|\bm{w}|^{d+2s}|\bm{u}|^{d+2s}} \Big[ 1 - \cos\big(\zeta (u_1 - w_1)\big) \Big] d\bm{u}\,d\bm{w}.
\end{align*}
Expanding $\cos\big(\zeta(u_1 - w_1)\big) = \cos(\zeta u_1)\cos(\zeta w_1) + \sin(\zeta u_1)\sin(\zeta w_1)$ splits the right-hand side into three factorized integrals, all of which vanish. Indeed, for each $j \in \{2, \dots, d\}$,
\[
\int_{A_\varepsilon}\int_{A_\varepsilon} \frac{w_j u_j}{|\bm{w}|^{d+2s}|\bm{u}|^{d+2s}} \, d\bm{u}\,d\bm{w} = \left(\int_{A_\varepsilon} \frac{w_j}{|\bm{w}|^{d+2s}}\,d\bm{w}\right)^2 = 0,
\]
\[
\int_{A_\varepsilon}\int_{A_\varepsilon} \frac{w_j u_j\cos(\zeta u_1)\cos(\zeta w_1)}{|\bm{w}|^{d+2s}|\bm{u}|^{d+2s}} \, d\bm{u}\,d\bm{w} = \left(\int_{A_\varepsilon} \frac{w_j \cos(\zeta w_1)}{|\bm{w}|^{d+2s}}\,d\bm{w}\right)^2 = 0,
\]
and
\[
\int_{A_\varepsilon}\int_{A_\varepsilon} \frac{w_j u_j\sin(\zeta u_1)\sin(\zeta w_1)}{|\bm{w}|^{d+2s}|\bm{u}|^{d+2s}} \, d\bm{u}\,d\bm{w} = \left(\int_{A_\varepsilon} \frac{w_j \sin(\zeta w_1)}{|\bm{w}|^{d+2s}}\,d\bm{w}\right)^2 = 0,
\]
because the reflection $w_j \mapsto -w_j$ maps the radially symmetric annulus $A_\varepsilon$ onto itself while leaving $|\bm{w}|$ and $w_1$ unchanged, making all three integrands odd in $w_j$. Hence $\int_{B_2(\bm{0})} a_{\perp,\varepsilon}(\bm{z})\big(1 - \cos(\zeta z_1)\big)\,d\bm{z} = 0$ for every $\varepsilon \in (0, 1/8)$, and passing to the limit $\varepsilon \to 0^+$ in~\eqref{eq:A-perp-dct} proves~\eqref{eq:A-perp-identically-zero}.

Similarly, taking the Frobenius inner product with $\frac{1}{2}|\bm{z}|^{2-d-4s}(\bm{e}_1\otimes\bm{e}_1)$ replaces $\frac{1}{d-1}\sum_{j=2}^d w_j u_j$ by $w_1 u_1$. Under $w_1 \mapsto -w_1$, the first two integrals (involving $w_1$ and $w_1\cos(\zeta w_1)$) are odd and vanish, whereas $w_1\sin(\zeta w_1)$ is even and satisfies \[|w_1\sin(\zeta w_1)|\,|\bm{w}|^{-d-2s} \le \zeta |\bm{w}|^{2-d-2s} \in L^1(B_1(\bm{0}))\] for all $s \in (0, 1)$. Passing to the limit $\varepsilon \to 0^+$ by the same dominated-convergence argument yields~\eqref{eq:A-parallel-nonpositive}.
\end{proof}

\section*{Declaration of Generative AI use} 

The authors acknowledge the use of generative AI tools during the preparation of this manuscript. Specifically, the authors used Google DeepMind's Gemini to brainstorm ideas, check routine algebraic manipulations in technical estimates, and improve the clarity and readability of the prose.

All mathematical statements, proofs, derivations, and calculations were independently reviewed and verified by the authors. The authors assume full and sole responsibility for the accuracy, completeness, and conclusions of this work.

\bibliographystyle{siamplain}
\bibliography{ref}
\end{document}